\documentclass[11pt,a4paper,fleqn,final]{article}

\usepackage{preprint-modern}

\Crefname{appsec}{Appendix}{Appendices}

\usepackage[
backend=biber,
bibencoding=utf8,
giveninits=true,
style=alphabetic,
maxnames=4,
isbn=false,
doi=true,
eprint=false,
url=false,
date=year
]{biblatex}
\AtEveryBibitem{%
  \ifentrytype{online}{}{%
    \clearfield{url}%
    \clearfield{urldate}%
  }%
}

\AtEveryBibitem{\clearfield{pubstate}}
\DeclareFieldFormat{doi}{%
  \href{https://doi.org/#1}{doi.org/#1}}

\DeclareFieldFormat{eprint:arxiv}{%
   \href{https://arxiv.org/abs/#1}{arXiv:#1}}

\DeclareFieldFormat{eprint:hal}{%
    \href{https://hal.science/#1}{#1}}

\renewbibmacro*{doi+eprint+url}{%
  \ifentrytype{online}{%
    \iffieldundef{eprinttype}{%
      \usebibmacro{url+urldate}%
    }{%
      \usebibmacro{eprint}%
    }%
  }{%
    \iftoggle{bbx:eprint}{%
      \iffieldundef{eprint}{%
        \iftoggle{bbx:doi}{\printfield{doi}}{}%
      }{%
        \usebibmacro{eprint}%
      }%
    }{%
      \iftoggle{bbx:doi}{\printfield{doi}}{}%
    }%
  }%
}

\begin{document}

\title{Finite-time rupture for the thin-film equation for $0<n<1$}

\author[0000-0002-0329-9402]{Bastian Hilder}{Department of Mathematics, Technische Universität München, Boltzmannstraße 3, 85748 Garching b.\ München, Germany}{bastian.hilder@tum.de}
\author[0009-0008-0258-5459]{Jonas Jansen}{Institute of Applied Mathematics and Statistics, University of Hohenheim, Schloss Hohenheim 1, 70599 Stuttgart, Germany \\ Computational Science Hub, University of Hohenheim, Steckfeldstr. 2, 70599 Stuttgart, Germany}{jonas.jansen@uni-hohenheim.de}

\msc{35K65; 35K35; 35B44; 35B40; 35C06; 76A20; 33C90}
\keywords{thin-film equation, film rupture, finite-time singularity, modulational stability, renormalisation groups}

\maketitle

\begin{abstract}
    We consider the thin-film equation $\partial_t h + \partial_x \bigl(h^n \partial_x^3 h\bigr) = 0$ on the torus with  mobility exponent $0 < n <1$. We prove that solutions can rupture in finite time. More precisely, there is an open class of even, positive and smooth initial data for which the solution ruptures in finite time $T$. The minimum decreases linearly and the profile at the rupture time is $a_\infty x^2$ to leading order, in agreement with formal asymptotics. The proof is based on a modulational-stability approach to a remainder equation in self-similar variables, which we write as a continuous renormalisation-group flow.
\end{abstract}

\setcounter{tocdepth}{1}
\tableofcontents

\section{Introduction}

We consider the classical thin-film equation
\begin{equation}\label{eq:thin-film-equation}
    \partial_t h + \partial_x \bigl(h^n\partial_x^3 h\bigr) = 0, \quad t > 0, \ x \in \Tbb = \R/2\pi\Z
\end{equation}
with mobility exponent $0 < n <1$. Equation \Cref{eq:thin-film-equation} describes the height $h=h(t,x)$ of a thin viscous film on a solid substrate which is driven by surface tension. The exponent $n$ is determined by the condition at the liquid-solid interface, with $n=3$ for no slip, $n=2$ for Navier slip and $n=1$ for a flow in a Hele-Shaw cell \cite{oron1997-07RevModPhys}. The equation is of fourth order and degenerates where $h$ vanishes. In particular, there is no comparison principle and it is an important question whether a positive film can rupture, that is, whether its minimum can reach zero in finite time. The answer depends on $n$: positive initial data imply global positive solutions to \Cref{eq:thin-film-equation} if $n\geq\tfrac{7}{2}$ \cite{bernis1990-01JournalofDifferentialEquations,beretta1995-06ArchRationalMechAnal,bertozzi1996CommunicationsonPureandAppliedMathematics}, whereas numerical simulations \cite{bertozzi1994TrendsandPerspectivesinAppliedMathematics} and formal asymptotics \cite{king2025-05PhilosophicalTransactionsoftheRoyalSocietyA:MathematicalPhysicalandEngineeringSciences} predict finite-time rupture for $n<2$. Rigorous proofs of rupture have so far required that the film is forced towards the substrate, either through the boundary conditions or through lower-order terms creating instabilities \cite{beretta1995-06ArchRationalMechAnal,bertozzi2000IndianaUnivMathJ,slepcev2005IndianaUnivMathJ,chou2007-01Nonlinearity,chou2008-01SIAMJMathAnal,bian2026-05preprint}. For the thin-film equation on the torus or with no-flux boundary conditions on a bounded interval, the problem has remained open.

In this paper, we prove that solutions to \Cref{eq:thin-film-equation} can rupture in finite time for every $0<n<1$. For a class of even, positive, and smooth initial data, we show that the solution touches down at a finite time $T>0$ and only at the point $x=0$. We describe the touchdown in detail: the minimum decreases linearly as $h(t,0)\approx \omega_{\infty}(T-t)$ for some $\omega_{\infty} > 0$, and the touchdown profile looks like the parabola $h_*(x) \approx a_{\infty}x^2$ as $x\to 0$. The touchdown is stable: it occurs for all even initial data which are close to a parabolic profile with an explicit correction. 

We consider the solution on the torus $\Tbb = [-\pi,\pi]$ to avoid discussing any boundary effects. However, the results and methods of this paper are not restricted to the torus: first, by rescaling the results hold on a periodic domain of any length. Second, even and $2\pi$-periodic functions $h$ satisfy $\partial_x h = \partial_x^3 h = 0$ at $x = \pm \pi$. Even solutions on $\Tbb$ are therefore solutions of the thin-film equation on $(-\pi,\pi)$ with no-flux boundary conditions. More generally, the proof is local. Apart from the reflection symmetry about the touchdown point, the domain enters only through the local well-posedness for positive initial data and through the positivity and regularity for solutions away from the touchdown point for a short time. We therefore expect \Cref{thm:main-result} to hold as well for other boundary conditions which respect the symmetry and on the real line, but we do not pursue this here.

The symmetry itself is used since it excludes odd perturbations, which could lead to a translation of the touchdown point and a flux through it.

\subsection{Strategy of the proof}

We look for a positive solution to \Cref{eq:thin-film-equation} that is even about $x=0$, has its minimum at $x=0$, and whose minimum reaches zero at a finite time $T>0$. Following \cite{king2025-05PhilosophicalTransactionsoftheRoyalSocietyA:MathematicalPhysicalandEngineeringSciences}, we build an ansatz for such a solution consisting of three pieces: a parabola, a corrector to the parabola which enforces the descent of the parabola, and a remainder.

\paragraph{The parabola} Assuming $h$ is even about $x=0$, up to higher-order terms we find that
\begin{equation*}
    h(t,x) = m(t) + a(t)x^2 + \Ocal(x^4),
\end{equation*}
where $m$ is the minimal height of the film and $2a$ is the curvature. The parabola $m(t) + a(t)x^2$ alone is a steady state of \Cref{eq:thin-film-equation}. Any motion of the height must therefore come from higher-order corrections, which we denote by $\Psi \sim \Ocal(x^4)$ at $x=0$.

\paragraph{The corrector} Suppose that the film descends near the minimum with speed $\omega >0$, that is $\partial_t h(t,x) \sim - \omega$ close to $x=0$. Since $\partial_x^3(m+ax^2) = 0$, the thin-film equation then requires
\begin{equation*}
    \partial_x\bigl(h^n \partial_x^3 \Psi\bigr) \sim \omega \quad \text{close to } x = 0.
\end{equation*}
Since the flux $h^n\partial_x^3 \Psi$ is an odd function, we get $h^n\partial_x^3 \Psi = \omega x + \mathrm{h.o.t.}$. As the corrector is much smaller than the parabola close to $x=0$, we may replace $h$ by $m+ax^2$ in the mobility and define the corrector $\Psi$ as the solution to
\begin{equation}\label{eq:def-corrector}
    (m+ax^2)^n \partial_x^3 \Psi = \omega x, \quad \Psi(0) = \partial_x \Psi(0) = \partial_x^2\Psi(0) = 0.
\end{equation}
$\Psi$ depends on $m,a, \omega$, which are modulated by the remainder, and we will write $\Psi = \Psi(x;m,a,\omega)$. We note that \Cref{eq:def-corrector} can be integrated once and we obtain
\begin{equation}\label{eq:integrated-corrector-equation}
    \partial_x^2 \Psi = \frac{\omega}{2a(1-n)} \bigl((m+ax^2)^{1-n} - m^{1-n}\bigr).
\end{equation}
In particular, the corrector satisfies $0\leq \Psi(x;m,a,\omega) \leq \Psi(x;0,a,\omega)$ and
\begin{equation*}
    \Psi(x;0,a,\omega) = \frac{\omega}{C_na^n}|x|^{4-2n},\qquad C_n = (4-2n)(3-2n)(2-2n),
\end{equation*}
so the corrector is of order $|x|^{4-2n}$ away from the minimum.

\paragraph{The remainder} Since the corrector is designed to control the descent of the film to zero, we need an additional remainder term to obtain solutions. Therefore, we look for a solution of \Cref{eq:thin-film-equation} of the form
\begin{equation}\label{eq:ansatz}
    h(t,x) = m(t) + a(t) x^2 + \Psi(x;m(t),a(t),\omega(t)) + R(t,x),
\end{equation}
for time-dependent functions $m(t)$, $a(t)$, $\omega(t)$, and the remainder $R(t,x)$. We will show that, for suitable initial data and a suitable choice of $m(t)$, $a(t)$, and $\omega(t)$, the remainder stays small compared with the touchdown profile until $m$ reaches zero.

\paragraph{Scales} The ansatz \Cref{eq:ansatz} contains two length scales: the parabola $m+ax^2$ is comparable to $m$ for $|x|\lesssim (m/a)^{1/2}$. We call this region the touchdown region. Then, the corrector becomes comparable to $m$ at the length $\ell$ defined by
\begin{equation}\label{eq:def-ell}
    \ell^{4-2n} = \frac{a^nm}{\omega}.
\end{equation}
The ratio of the two length scales is
\begin{equation*}
    \eps := \frac{(m/a)^{1/2}}{\ell},
\end{equation*}
which gives
\begin{equation*}
    \eps^{2(2-n)} = \frac{\omega m^{1-n}}{a^2}.
\end{equation*}
Since $0<n<1$, we have $\eps \to 0$ as $m\to 0$ and the touchdown region is much smaller than the region $|x|\sim \ell$ in which the corrector acts, and both regions shrink as $m\to 0$ to the point $x=0$. This separation of scales is the reason we restrict this paper to the case $0<n<1$. For $n=1$, the two scales coincide.

The time scale of the touchdown is the remaining time $\tau = m/\omega$. Then, to leading order,
\begin{equation}\label{eq:leading-order-m-a-omega}
    \partial_t m = -\omega,\quad \partial_t a = - \frac{\omega^2}{4am^n}, \quad \partial_t \omega = 0
\end{equation}
are the expected dynamics of $m$, $a$, and $\omega$. Note that the first equation says that the minimum drops with speed $\omega$, which is constant. The second equation says that the descent of the film changes its curvature, which is forced by a cancellation in the equation for the remainder. It turns out that the relative change of $a$ is very small so that $a$ and $\omega$ are almost constant, while the minimum decreases linearly. We will obtain \Cref{eq:leading-order-m-a-omega} up to very small errors from the renormalisation of the remainder equation.

\paragraph{The remainder equation} We can now derive the equation for the remainder. For this, we insert the ansatz \Cref{eq:ansatz} into the thin-film equation \Cref{eq:thin-film-equation}. The time derivative gives
\begin{equation}
    \partial_t h(t,x) = \partial_t m\bigl(1 + \partial_m \Psi\bigr) + (\partial_t a) \bigl(x^2 + \partial_a \Psi\bigr) + \partial_t \omega \frac{\Psi}{\omega} + \partial_t R. 
\end{equation}
The flux term gives
\begin{equation}
    \partial_x\bigl(h^n\partial_x^3 h\bigr) = \omega + \partial_x\bigl((m+ax^2)^n \partial_x^3 R\bigr) + \partial_x\bigl((h^n-(m+ax^2)^n)(\partial_x^3 \Psi + \partial_x^3R)\bigr).
\end{equation}
Using the expected dynamics \Cref{eq:leading-order-m-a-omega} of $m$, $a$, and $\omega$, and rearranging the linear and nonlinear parts of the equation, we obtain the remainder equation
\begin{equation}\label{eq:remainder-equation-intro-original-var}
\begin{split}
    \partial_t R  + \partial_x\bigl((m+ax^2)^n \partial_x^3 R\bigr) & = f - \bigl(\partial_t m + \omega\bigr)\bigl(1 + \partial_m \Psi\bigr) - \Bigl(\partial_ta + \frac{\omega^2}{4 a m^n}\Bigr)\bigl(x^2 + \partial_a \Psi\bigr) - \partial_t \omega \frac{\Psi}{\omega} \\
    &  \quad- \partial_x\bigl((h^n-(m+ax^2)^n)(\partial_x^3 \Psi + \partial_x^3R)\bigr),
\end{split}
\end{equation}
where we denote
\begin{equation*}
    f= \omega\partial_m \Psi + \frac{\omega^2}{4 a m^n}\bigl(x^2 + \partial_a \Psi\bigr).
\end{equation*}
We will need to prove that the right-hand side is small. If the deviations of $m$, $a$, and $\omega$ from \Cref{eq:leading-order-m-a-omega} are small, then the modulation errors are small. For $f$, we observe that $f(0) = \partial_x f(0) = 0$ and
\begin{equation*}
    \partial_x^2 \bigl(\omega \partial_m\Psi\bigr) = \frac{\omega^2}{2a} (m+ax^2)^{-n} + \frac{\omega^2}{4am^n} \partial_x^2 \partial_a \Psi.
\end{equation*}
The two constants cancel, which is the reason for the curvature modulation in \Cref{eq:leading-order-m-a-omega}, and we get
\begin{equation*}
    \partial_x^2 f \approx \frac{\omega^2}{2a}(m+ax^2)^{-n}.
\end{equation*}
Moreover, we prove below that, in the self-similar variables introduced below, $f/\omega$ is of order $\eps^{\beta_F}$ for some $\beta_F > 0$. Finally, the nonlinear term is small if $h^n\approx (m+ax^2)^n$, so we may hope to close a bootstrap argument provided we know that $\Psi$ and $R$ are small compared with the parabola.

\paragraph{Change of variables} Next, we introduce a change of variables that allows us to quantify smallness taking the evolution of the minimum and accordingly the relevant length and time scales into account. If the remainder is small compared to the minimum, it makes sense to consider the variable $R/m$. Further, recall that the corrector matches the inner profile at the length scale $\ell$ which goes to zero as $m\to 0$. We thus introduce the scale-invariant variable $y=x/\ell(t)$. Finally, the time scale on which the film touches down is $\tau = m/\omega $. We therefore measure time in units of the remaining time via $\tfrac{ds}{dt} = \tfrac{\omega}{m}$. Provided \eqref{eq:leading-order-m-a-omega} describes the correct leading-order behaviour, we have $\tau = m/\omega = T-t$ and $s= -\log(T-t)$. With these variables, we make the ansatz
\begin{equation}\label{eq:change-of-variables-remainder}
    R(t,x) = m(t) U(s,y).
\end{equation}
Using that $(m+ax^2)^n = (a\ell^2)^n(y^2 + \eps^2)^n$, we can insert \Cref{eq:change-of-variables-remainder} into \Cref{eq:remainder-equation-intro-original-var} to obtain
\begin{equation}\label{eq:remainder-equation-intro}
    \partial_s U = \Lcal_{\eps}U + F_{\eps} - \frac{\partial_t m + \omega}{\omega} - \frac{\ell^2}{\omega}\Bigl(\partial_t a + \frac{\omega^2}{4 a m^n}\Bigr)y^2 - \frac{m\partial_t \omega}{\omega^2} \frac{y^{4-2n}}{C_n} + N(U,\eps)
\end{equation}
with linear operator
\begin{equation*}
    \Lcal_{\eps} U = U - \frac{1}{4-2n} y\partial_y U - \partial_y \bigl((y^2 + \eps^2)^n\partial_y^3U\bigr),
\end{equation*}
and $F_{\eps} = f/\omega$. In the three modulation terms, we have replaced the profiles $1+\partial_m \Psi$, $\ell^{-2}(x^2 + \partial_a \Psi)$ and $\Psi/m$ by their limits $1$, $y^2$, and $y^{4-2n}/C_n$ as $\eps \to 0$. The nonlinear term $N(U,\eps)$ collects all remaining terms including the error of this replacement. The precise form is given in \Cref{sec:remainder-equation}.

\paragraph{The linear operator} Since $\eps$ is very small, we view $\Lcal_{\eps}$ as a small perturbation of $\Lcal_0$ and study the linear dynamics of $\partial_s U = \Lcal_0 U$. We will show that the spectrum of $\Lcal_0$ can be explicitly computed. Relevant here is that there are three non-negative eigenvalues for the modes
\begin{equation}\label{eq:modulational-eigenvalues}
    \Lcal_0 1 = 1,\quad \Lcal_0 y^2 = \frac{1-n}{2-n} y^2, \quad \Lcal_0(y^{4-2n} + C_n) = 0
\end{equation}
and the rest of the spectrum lies on the negative real axis with a spectral gap of size $\tfrac{1}{2-n}$, see \Cref{thm:linear-spectrum}. To obtain that $R$ remains small, we thus want to solve \Cref{eq:remainder-equation-intro} on the orthogonal complement of $\spn\{1,y^2,y^{4-2n}+C_n\}$. This approach is standard in the theory of modulational stability and it gives rise to the modulation ODEs for $m$, $a$, and $\omega$, \Cref{eq:leading-order-m-a-omega}. To make this precise, let $\psi_m$, $\psi_a$, and $\psi_{\omega}$ be the eigenfunctions with eigenvalues $1$, $\frac{1-n}{2-n}$, and $0$ of the adjoint operator $\Lcal^*_0$; we impose
\begin{equation*}
    \int_0^{\infty} U(s,y) \psi_m(y) \dd y =  \int_0^{\infty} U(s,y) \psi_a(y) \dd y =  \int_0^{\infty} U(s,y) \psi_{\omega}(y) \dd y = 0.
\end{equation*}
With these conditions, the linear part generates exponential decay for $U$. Using this, we will be able to solve for $m(t)$, $a(t)$, and $\omega(t)$ using the implicit function theorem. Pairing \Cref{eq:remainder-equation-intro} with $\psi_m$, $\psi_a$ and $\psi_\omega$, respectively, we then find
\begin{equation*}
    \frac{\partial_t m + \omega}{\omega},\quad \frac{\ell^2}{\omega}\Bigl(\partial_t a + \frac{\omega^2}{4 a m^n}\Bigr),\quad \frac{m\partial_t \omega}{\omega^2} = \Ocal(|F_{\eps}| + |U|),
\end{equation*}
which shows that our guess \Cref{eq:leading-order-m-a-omega} does not need to be imposed, but follows as modulational ODEs directly. We can now close these smallness conditions using a bootstrap argument.

\paragraph{The renormalisation group}

We study \Cref{eq:remainder-equation-intro} for $W=\partial_y U$. Writing
\begin{equation*}
    e_m := \frac{\partial_t m + \omega}{\omega}, \qquad e_a := \frac{\ell^2}{\omega}\Bigl(\partial_t a + \frac{\omega^2}{4am^n}\Bigr), \qquad e_{\omega} := \frac{m\partial_t\omega}{\omega^2}
\end{equation*}
for the modulation errors and using $\partial_y \Lcal_{\eps} = \Mcal_{\eps}\partial_y$, we obtain from \Cref{eq:remainder-equation-intro}
\begin{equation}\label{eq:W-equation-intro}
    \partial_s W = \Mcal_{\eps} W + \partial_y F_{\eps} - 2e_a y - \frac{4-2n}{C_n} e_{\omega} y^{3-2n} + \partial_y \Ncal(U,\eps)
\end{equation}
with the linear operator
\begin{equation*}
    \Mcal_{\eps} W = \Bigl(1 - \frac{1}{4-2n}\Bigr) W - \frac{1}{4-2n} y\partial_y W - \partial_y^2\bigl((y^2+\eps^2)^n \partial_y^2 W\bigr).
\end{equation*}
In particular, the fourth-order part of $\Mcal_{\eps}$ is symmetric and non-negative in $L^2$, which allows for energy-dissipation inequalities in the variable $W$. Moreover, the constant modulation term drops out.

The modulation errors are small, but they do not vanish, so the parameters keep evolving in the variable $s$. Since $\eps^{2(2-n)} = \omega m^{1-n}/a^2$ and $\partial_s \log m = -1 + e_m$, the definitions of $e_a$ and $e_\omega$ give, together with \Cref{eq:W-equation-intro}, the system
\begin{equation}\label{eq:RG-system-intro}
\begin{aligned}
    \partial_s \log \eps & = -\frac{1-n}{2(2-n)} + \frac{(1-n)e_m + e_{\omega} - 2\eps^2 e_a + \frac12 \eps^{4-2n}}{2(2-n)}, \\
    \partial_s \log a & = \eps^2 e_a - \tfrac14 \eps^{4-2n}, \\
    \partial_s \log \omega & = e_{\omega}, \\
    \partial_s W & = \Mcal_{\eps} W + \partial_y F_{\eps} - 2e_a y - \frac{4-2n}{C_n} e_{\omega} y^{3-2n} + \partial_y \Ncal(U,\eps).
\end{aligned}
\end{equation}
The modulation errors are determined by $\eps$ and $W$ through the orthogonality conditions. The height and the original time are then recovered from $m^{1-n} = a^2\eps^{2(2-n)}/\omega$ and $\tfrac{\dd t}{\dd s} = \tfrac{m}{\omega}$. Up to a localisation to a neighbourhood of $x=0$, which we need on the torus, \Cref{eq:RG-system-intro} is autonomous and the flow of a continuous renormalisation group in the sense of \cite{bricmont1994CommunicationsonPureandAppliedMathematics,wayne1997-07ArchRationalMechAnal}. Its fixed points are the points $(0,a,\omega,0)$, that is, the profiles $H = y^2$. At a fixed point, $a$ and $\omega$ are marginal, $\eps$ is irrelevant with the rate $\frac{1-n}{2(2-n)}$, and $W$ is irrelevant on a complement of $\spn\{\partial_y y^2, \partial_y y^{4-2n}\}$, where the flow of $\Mcal_0$ decays with every rate $\gamma < \frac{1}{2-n}$, see \Cref{prop:decay}. Since the forcing $\partial_y F_{\eps}$ and the initial data are sufficiently small, $W$ stays sufficiently small and the modulational errors are integrable in $s$, so $a$ and $\omega$ converge, and $t(s) = t(s_0) + \int_{s_0}^{s} \frac{m}{\omega}\dd\sigma$ stays bounded as $s\to\infty$. We will make this picture rigorous in \Cref{sec:bootstrap}.

\subsection{Main result}

\begin{theorem}\label{thm:main-result}
    Let $0<n<1$, let $\beta = \min\{3-2n,\tfrac{2n}{1-n}\}$ if $n\neq \tfrac{1}{2}$ and $\beta \in (0,2)$ if $n= \tfrac{1}{2}$. Let $\kappa = \tfrac{1-n}{2(2-n)}\beta$, and let $a_0,\omega_0 >0$ and $K_0 \geq 1$. Then there is $r_1 >0$, and for every $r_0 \in (0,r_1]$, $c_0>0$, and $K_{\mathrm{ext}} \geq 1$ a number $m_1 = m_1(r_0,c_0,K_{\mathrm{ext}}) >0$ such that the following holds. Let $h_0\in C^{\infty}(\Tbb)$ be even and positive, let $m_0 = h_0(0)$ and assume
    \begingroup
    \renewcommand{\thmitemformat}{(A\arabic*)}
    \begin{thmenum}[label=(A\arabic*), ref=\thetheorem(A\arabic*)]
        \item\thmitemlabel{it:ass-1} $R_0 = h_0 - m_0 - a_0x^2 - \Psi(\cdot;m_0,a_0,\omega_0)$ satisfies $|\partial_x^kR_0(x)| \leq K_0|x|^{4-k}$ for $0\leq k \leq 4$ and $|\partial_x^5R_0(x)|\leq K_0$ for $|x|\leq r_0 $;
        \item\thmitemlabel{it:ass-2} $h_0 \geq c_0$ and $|\partial_x^k h_0|\leq K_{\mathrm{ext}}$ for $k \leq 5$ and $\tfrac{r_0}{2} \leq |x|\leq \pi$;
        \item\thmitemlabel{it:ass-3} $m_0 \leq m_1$.
    \end{thmenum}
    \endgroup
    Then the solution $h$ of \Cref{eq:thin-film-equation} with $h(0,x) = h_0(x)$, $x\in\Tbb$, is smooth and positive on a maximal interval $[0,T)$ with $T<\infty$ and the following holds:
    \begin{thmenum}
        \item\thmitemlabel{it:main-thm-time} $T = \frac{m_0}{\omega_0}\bigl(1+\Ocal(m_0^{\kappa})\bigr)$;
        \item\thmitemlabel{it:main-thm-min} there is $\omega_{\infty} > 0$ with $|\omega_0 - \omega_{\infty}| \leq C\omega_0m_0^{\kappa}$ and
        \begin{equation*}
            h(t,0) = \omega_{\infty}(T-t) \bigl(1+\Ocal((T-t)^{\kappa})\bigr) \quad \text{as } t\nearrow T;
        \end{equation*}
        \item\thmitemlabel{it:main-thm-curvature} $\tfrac{1}{2}\partial_x^2h(t,0) \to a_{\infty}$ as $t\nearrow T$ and $|a_{\infty}/a_0 -1| \to 0$ as $m_0\to 0$;
        \item\thmitemlabel{it:main-thm-profile} for all $t\in [0,T)$, we have
        \begin{equation*}
            h(t,x) \geq \frac{1}{4}(h(t,0) + a_0x^2) \quad \text{for } |x| \leq \frac{r_0}{16} \quad \text{and} \quad h(t,x) \geq c \quad  \text{for } |x| \geq \frac{r_0}{16},
        \end{equation*}
        for some constant $c>0$. In particular, the touchdown takes place at $x=0$ only;
        \item\thmitemlabel{it:main-thm-convergence} there is $h_*\in C^{\infty}(\Tbb\setminus\{0\})$ such that $h(t,\cdot) \to h_*$  as $t\nearrow T$ in $C^k_{\loc}(\Tbb\setminus\{0\})$ for every $k\in \N$ with
        \begin{equation*}
            h_*(x) = a_{\infty}x^2\bigl(1+\Ocal(|x|^{\alpha})\bigr) \quad \text{as }x\to 0,
        \end{equation*}
        where $\alpha = \tfrac{2}{5}(1-n)>0$.
    \end{thmenum}
\end{theorem}

\begin{remark}
    The assumptions imply that $x=0$ is the strict global minimum of $h_0$. Indeed, by \iref{it:ass-1} and $\Psi \geq 0$, we have $h_0(x) \geq m_0 + a_0x^2 - K_0x^4 > m_0$ for $0\leq |x|\leq r_0$ as soon as $K_0r_0^2 < a_0$. By \iref{it:ass-2}, $h_0 \geq c_0 > m_0$ for $|x|\geq \tfrac{r_0}{2}$ as soon as $m_1 < c_0$.
\end{remark}

\begin{remark}
    The proof of \Cref{thm:main-result} gives more regularity for the limiting profile, namely $|\partial_x^k(h_*(x) - a_{\infty}x^2)| \leq C|x|^{2+\alpha -k}$ for $0\leq k \leq 3$ and $|x| \leq \frac{r_0}{32}$, see \Cref{cor:profile-at-T}. In particular, $h_* \in C^2(\Tbb)$. We do not expect $h_*$ to be smooth at $x=0$ since the ansatz \Cref{eq:ansatz} suggests that $h_*(x) - a_{\infty}x^2 \approx \tfrac{\omega_{\infty}}{C_na_{\infty}^n}|x|^{4-2n}$ as $x\to 0$.
\end{remark}

The assumptions of the theorem can be realised.

\begin{lemma}
    Fix $a_0,\omega_0 >0$ and a mass $M>0$. Then there are $r_0>0$, $K_0\geq1$, $c_0>0$, $K_{\mathrm{ext}}\geq 1$ and $m_1 > 0$ such that for every $m_0 \in (0,m_1]$ there is an even, positive initial condition $h_0 \in C^{\infty}(\Tbb)$  with
    \begin{equation*}
        h_0(0) = m_0, \quad \int_{\Tbb}h_0\dd x = M,
    \end{equation*}
    that satisfies \iref{it:ass-1}, \iref{it:ass-2}, and \iref{it:ass-3}.
\end{lemma}

\begin{proof}
    Take an even cut-off function $\chi\in C^{\infty}(\Tbb)$ with $0\leq \chi\leq 1$ and $\chi \equiv 1$ on $|x|\leq r_0$, $\chi \equiv 0$ on $|x|\geq 2 r_0$ and take any constant $g_0 > 0$. For $m_0 > 0$, let
    \begin{equation*}
        h_0(x) = \chi(x)\bigl(m_0 + a_0x^2 + \Psi(x;m_0,a_0,\omega_0)\bigr) + (1-\chi(x))g_0,
    \end{equation*}
    where $\Psi$ is defined via \Cref{eq:def-corrector} and hence $0\leq \Psi \leq \tfrac{\omega_0}{C_na_0^n}|x|^{4-2n}$, which implies that $h_0 > 0$ is smooth, even and $h_0(0) = m_0$.

    Then by definition, $R_0 \equiv 0$ on $|x|\leq r_0$, so \iref{it:ass-1} is immediate. For \iref{it:ass-2}, we notice that on $|x|\geq 2r_0$, we have $h_0\equiv g_0$ and on $r_0/2\leq |x|\leq 2r_0$, we have $h_0 \geq \min\{m_0 + a_0x^2 + \Psi(x;m_0,a_0,\omega_0),g_0\} \geq \min \{\tfrac{1}{4}a_0r_0^2,g_0\}=:c_0$. The higher derivatives of $\Psi$ in $|x|\geq r_0/2$ can be bounded by \Cref{eq:def-corrector} so that we also find a suitable constant $K_{\mathrm{ext}} \geq 1$.

    Finally, we can determine $g_0$ so that $h_0$ has mass $M$. For this, since $\supp \chi\subset [-2r_0,2r_0]$, we crudely estimate
    \begin{equation*}
        0 < \int_{\Tbb} \chi\bigl(m_0 + a_0x^2 + \Psi(x;m_0,a_0,\omega_0)\bigr) \dd x \leq 4 r_0\bigl(m_0 + 4a_0r_0^2 +\frac{\omega_0}{C_na_0^n}|2r_0|^{4-2n} \bigr).
    \end{equation*}
    Hence, fixing $r_0$ small enough, the contribution of the inner profile to the mass is at most $\tfrac{1}{2}M$ for all $m_0\leq r_0^2$. Then, we may define
    \begin{equation*}
        g_0 = \Bigl(\int_{\Tbb}(1-\chi)\dd x\Bigr)^{-1}\Bigl(M - \int_{\Tbb} \chi\bigl(m_0 + a_0x^2 + \Psi(x;m_0,a_0,\omega_0)\bigr) \dd x\Bigr), \qquad \frac{M}{4\pi} \leq g_0 \leq \frac{M}{2\pi-4}.
    \end{equation*}
    Then, this immediately gives $\int_{\Tbb}h_0\dd x = M$ and we take $m_1 = r_0^2$, which finishes the proof.
\end{proof}

\begin{figure}[H]
    \centering
    \includegraphics[width=0.7\linewidth]{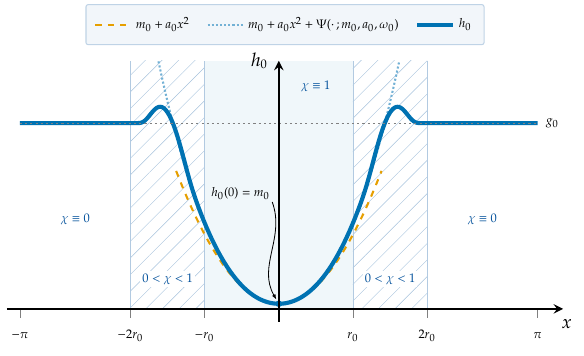}
    \caption{The initial profiles are parabolas $m_0+a_0x^2$ with an explicit corrector $\Psi(\cdot;m_0,a_0,\omega_0)$ in a region about $x=0$, while they are smooth and positive far away from the origin.}
    \label{fig:initial-condition}
\end{figure}

\subsection{Related results}

\paragraph{Positive solutions} Since \Cref{eq:thin-film-equation} has no comparison principle, all positivity results rest on integral estimates, in particular on entropies $\int h^p \dd x$ that do not increase along positive solutions. Bernis and Friedman constructed non-negative weak solutions for $n\geq 1$ and showed that positive initial data yield positive solutions if $n\geq 4$ \cite{bernis1990-01JournalofDifferentialEquations}. This result was later improved to $n\geq \tfrac{7}{2}$, see \cite{bertozzi1994TrendsandPerspectivesinAppliedMathematics} for positive solutions and \cite{beretta1995-06ArchRationalMechAnal,bertozzi1996CommunicationsonPureandAppliedMathematics} for weak solutions. For $n < \tfrac{7}{2}$, positivity is known for data that are sufficiently flat compared with their energy, for every $n >0$ \cite{giacomelli2006report,knupfer2008thesisa}.

\paragraph{Rupture} Numerical simulations and formal asymptotics predict finite-time touchdown for small $n$ \cite{bertozzi1994TrendsandPerspectivesinAppliedMathematics,bertozzi1996-06SIAMJournalonAppliedMathematics,king2025-05PhilosophicalTransactionsoftheRoyalSocietyA:MathematicalPhysicalandEngineeringSciences}. In the simulations of \cite{bertozzi1994TrendsandPerspectivesinAppliedMathematics}, whose boundary conditions force the film towards the substrate, symmetric touchdown in finite time was the only behaviour observed for $n<\tfrac{1}{2}$; rupture was found up to $n\approx 1.4$, while for $n\gtrsim 0.75$ other data led to asymmetric or infinite-time singularities. For the Hele-Shaw case $n=1$, finite-time breakup was observed under pressure forcing \cite{dupont1993-06PhysicalReviewE,dharma2026-11preprint} and with gravity \cite{goldstein1993-05PhysicalReviewLetters}. Without any forcing, for periodic data with a very thin and flat neck, \cite{almgren1996-06PhysicsofFluids} observed, depending on the neck width, two pinch points that merge, two pinch points that separate, or a single symmetric pinch-off, while thicker necks relax to the flat state. Rigorous proofs of rupture have so far required forcing. \cite{beretta1995-06ArchRationalMechAnal} show that for boundary conditions with prescribed height and pressure, every positive solution ruptures in finite time for $n<\tfrac{1}{2}$ and \cite{constantin2018-08CommunicationsinMathematicalPhysics} show pinch-off in finite or infinite time for the corresponding Hele-Shaw problem with $P>2$. Finite-time rupture of periodic solutions is proved under an energy criterion for terms of van der Waals type \cite{chou2007-01Nonlinearity} and for destabilising power-law terms if $0<n<\tfrac12$ \cite{chou2008-01SIAMJMathAnal}.

\paragraph{Formal description of the touchdown} The structure of our ansatz relies on former work on formal asymptotics. For $n<1$, \cite{bertozzi1994TrendsandPerspectivesinAppliedMathematics} described a parabolic neck $h\approx (T-t) + Bx^2$ with the flux correction $\partial_x^3 h \approx x/\bigl((T-t) + Bx^2\bigr)^n$, which is our corrector \Cref{eq:def-corrector}. \cite{bertozzi1996-06SIAMJournalonAppliedMathematics} showed that a consistent expansion about the parabola forces the minimum to descent like $(T-t)^k$, $k\in \N$, with $k=1$ as the generic case. King and Bowen \cite{king2025-05PhilosophicalTransactionsoftheRoyalSocietyA:MathematicalPhysicalandEngineeringSciences} recently matched the touchdown region of width $(T-t)^{\frac{1}{2}}$ to an outer region of width $(T-t)^{1/(4-2n)}$ in which the leading mode is our descent mode $y^{4-2n} + C_n$. This is the generic touchdown for $n<1$. At $n=1$, the two scales coincide, and for $1<n<2$ the touchdown is predicted only under increasingly exceptional circumstances, apart from a branch of self-similar solutions which extends slightly beyond $n=1$. For $n = 1$, the symmetric touchdown observed under forcing is self-similar of the second kind with $\min h \sim (T-t)^{\alpha}$, $\alpha \approx 1.236$ \cite{king2025-05PhilosophicalTransactionsoftheRoyalSocietyA:MathematicalPhysicalandEngineeringSciences,dharma2026-11preprint}, and symmetric pinch-off in the unforced Hele-Shaw cell is unstable \cite{almgren1996-06PhysicsofFluids}. Beyond the touchdown time, weak solutions exist \cite{beretta1995-06ArchRationalMechAnal,bertozzi1996CommunicationsonPureandAppliedMathematics} but are not unique \cite{beretta1995-06ArchRationalMechAnal,king2001-06EuropeanJournalofAppliedMathematics}. Finally, the lifting of the film from a conical touch-down point is analysed in \cite{cuesta2018-01SIAMJMathAnal}.

\paragraph{Related singularities} Film rupture driven by van der Waals forces is self-similar of the first kind. Its similarity profiles, their selection and their stability are well understood formally and numerically \cite{zhang1999-09PhysicsofFluids,witelski1999-09PhysicsofFluids,witelski2000-12PhysicaDNonlinearPhenomena,vaynblat2001-05PhysicsofFluids,dallaston2017-05Nonlinearity,dallaston2018-01PhysRevLett,dallaston2021-06JournalofFluidMechanics,dallaston2026-06Nonlinearity}. The same holds for pinch-off by surface diffusion \cite{bernoff1998-11JournalofStatisticalPhysics} and for rupture driven by evaporation \cite{ji2017-03PhysicaDNonlinearPhenomena}. We refer to \cite{eggers1997-07RevModPhys,eggers2008-12Nonlinearity,eggers2015-09book,witelski2020MATH} for reviews. For long-wave unstable thin-film equations, finite-time blow-up was proved by energy methods \cite{bertozzi2000IndianaUnivMathJ,chugunova2010-08preprinta,bian2026-05preprint}, and self-similar blow-up solutions and their stability was studied in \cite{slepcev2005IndianaUnivMathJ,witelski2004-04EurJApplMath,evans2007-04EuropeanJournalofAppliedMathematics,slepcev2009InterfacesandFreeBoundaries}.

\paragraph{Methods} Our proof combines an explicit linear analysis with a modulational stability argument. We compute the spectrum of the limiting linear operator $\Lcal_0$ which degenerates like $y^{2n}$ at $y=0$ by reducing the eigenvalue problem to a generalised hypergeometric equation \cite{olver2026-09webpage}. Explicit spectra of linearisations in similarity variables are also known at the source-type self-similar solutions of the thin-film equation \cite{bernoff2002-07AppliedMathematicsLetters,mccann2015-02CommunicationsinPartialDifferentialEquations}. For these spreading solutions, stability was proved in \cite{gnann2015-01SIAMJMathAnal,seis2018-04Analysis&PDE}.

The dynamical part of our proof follows the stability theory for blow-up in self-similar variables \cite{giga1985CommunicationsonPureandAppliedMathematics,herrero1993-04AnnInstHPoincareCAnalNonLineaire,bricmont1994-03Nonlinearity,merle1997-01DukeMathematicalJournal} in its modulation-theoretic form \cite{weinstein1985-05SIAMJMathAnal,filippas1995-02JournalofDifferentialEquations,merle2004-06Inventmath,collot2019-07MemoirsoftheAMS} and it can be read as a renormalisation group in the sense of \cite{bricmont1994CommunicationsonPureandAppliedMathematics,wayne1997-07ArchRationalMechAnal,promislow2002-01SIAMJMathAnal}, see also \cite{bernoff2010-03JEngMath}. These methods have also been used to establish diffusive stability results for nonlinear waves, see e.g.~\cite{schneider1996-07CommunMathPhys,schneider2017book}.

\subsection{Outline of the paper}

In \Cref{sec:linear-analysis} we determine the spectrum of $\Lcal_0$ via a variable transformation from the eigenvalue problem to a hypergeometric differential equation and compute the adjoint eigenfunctions which belong to the three non-negative eigenvalues. In \Cref{sec:bootstrap} we derive the equations for the remainder and the modulation parameters $m,a,\omega$, interpret them as a continuous renormalisation group flow, and state the bootstrap argument \Cref{prop:bootstrap}. The proof of the bootstrap argument rests on five propositions, which are proved in the remaining sections. \Cref{sec:RG-linear} contains the linear theory in the polynomially weighted space $X$. In \Cref{sec:touchdown-region}, we control the touchdown region and prove improved bounds for the remainder and its time regularity. \Cref{sec:exterior} shows that the film stays close to the parabola outside the self-similar region and positive and smooth far away from the touchdown. In \Cref{sec:modulation}, we construct the parameters by a quantitative implicit function theorem and bound the modulation errors. Finally, \Cref{sec:main-theorem} contains the proof of \Cref{thm:main-result}.

\section{Linear analysis}\label{sec:linear-analysis}

We now begin with the linear analysis of the operator $\Lcal_0$ of the remainder equation \Cref{eq:remainder-equation-intro} for $\eps = 0$. Recall that $U$ solves the remainder equation \Cref{eq:remainder-equation-intro} in the self-similar variable $y=x/\ell(t)$, with the linear operator $\Lcal_{\eps}$. First, as $m(t) \to 0$, we obtain $\ell(t) \to 0$ and $\eps(t) \to 0$, so the domain $\ell(t)^{-1}\Tbb$ exhausts $\R$: since $U$ is even, we work on $(0,\infty)$. Second, the mobility $(y^2+\eps^2)^n$ converges to $y^{2n}$ for every $y>0$ and $\Lcal_{\eps}$ formally behaves like
\begin{equation*}
    \Lcal_{0} U = U - \frac{1}{4-2n} y\partial_y U - \partial_y \bigl(y^{2n}\partial_y^3U\bigr).
\end{equation*}
This operator is degenerate at $y=0$ but independent of the length scale and its eigenfunctions can be computed explicitly. The operators $\Lcal_{\eps}$ and $\Lcal_0$ differ qualitatively only in the region $y\lesssim \eps$, which we analyse in \Cref{sec:touchdown-region}, where we show that the contribution is controlled by the dissipation and an explicit bound for the flux.

The goal of this section is to solve the eigenvalue problem for $\Lcal_0$ and for its adjoint. We prove that besides the three non-negative eigenvalues \Cref{eq:modulational-eigenvalues} giving rise to the modulation equations, the rest of the spectrum is strictly contained in the negative half-plane with a spectral gap of size $\tfrac{1}{2-n}$. We are looking for eigenfunctions of $\Lcal_0$ so that
\begin{equation}\label{eq:eigenfct-at-zero}
    \partial_y V(y) \to 0 \quad \text{and} \quad y^{2n}\partial_y^3 V(y) \to 0 \quad \text{as }y \to 0,
\end{equation}
since we are considering functions that are even about $y=0$. At infinity, we require $V$ to grow at most polynomially, that is, there are $C,K>0$ such that
\begin{equation}\label{eq:eigenfct-at-infinity}
    |V(y)| \leq C(1+y)^K.
\end{equation}
Under these hypotheses, we obtain the following result.

\begin{theorem}\label{thm:linear-spectrum}
    Let $0<n<1$ and $\lambda \in \C$. The equation $\Lcal_0 V = \lambda V$ has a non-trivial solution on $(0,\infty)$ with $V'(0) = 0$ and $y^{2n}V''' \to 0$ as $y \to 0$ with at most polynomial growth at infinity if and only if
    \begin{equation*}
        \lambda \in \{1-j\,:\, j \in \N_0\} \cup \bigl\{\tfrac{1-n}{2-n} - j\,:\, j \in \N_0\bigr\}
    \end{equation*}
    and all eigenvalues are simple. In particular, for $0< n < 1$, the only eigenvalues with $\Re \lambda \geq 0$ are given by \Cref{eq:modulational-eigenvalues} and all other eigenvalues satisfy $\Re \lambda \leq -\tfrac{1}{2-n}$.
\end{theorem}

The main observation is that we can reduce the eigenvalue problem to studying the hypergeometric differential equation. Define
\begin{equation*}
    \Acal U = \partial_y \bigl(y^{2n}\partial_y^3U\bigr) + \frac{1}{4-2n} y\partial_y U.
\end{equation*}
Then $\mu$ is an eigenvalue of $\Acal = 1 - \Lcal_0$ with an eigenfunction that satisfies \Cref{eq:eigenfct-at-zero} at zero and \Cref{eq:eigenfct-at-infinity} at infinity if and only if $\lambda = 1 - \mu$ is an eigenvalue of $\Lcal_0$ with the same eigenfunction. The eigenvalue problem for $\Acal$ can be transformed into a hypergeometric differential equation.

\begin{lemma}
    Let $z = -\tfrac{y^{4-2n}}{(4-2n)^4}$ and $\vartheta = z \frac{d}{dz}$. Then $V\colon (0,\infty) \to \C$ satisfies $(\Acal-\mu)V = 0$ if and only if $\tilde{V}(z) = V(y)$ satisfies $\Hcal \tilde{V} = 0$, where
    \begin{equation*}
        \Hcal = \vartheta(\vartheta + b_1 - 1)(\vartheta + b_2 - 1)(\vartheta + b_3-1) - z(\vartheta + a_1)
    \end{equation*}
    and $b_1 = \frac{1}{4-2n}$, $b_2 = 1 - \frac{1}{4-2n}$, $b_3 = 1 - \frac{2}{4-2n}$ and $a_1 = -\mu$. More precisely, $(\Acal-\mu)V(y) = -\tfrac{1}{z}\Hcal\tilde{V}(z)$.
\end{lemma}

\begin{proof}
    We have $y\partial_y = (4-2n) \vartheta$ and $y^{-(4-2n)} = -\tfrac{1}{(4-2n)^4z}$. Since $y^3 \partial_y^3 = y\partial_y(y\partial_y - 1)(y\partial_y - 2)$, we get
    \begin{equation*}
    \begin{split}
        \partial_y\bigl(y^{2n}\partial_y^3 V\bigr) & = y^{-(4-2n)} (y\partial_y + 2n-3)y\partial_y(y\partial_y-1)(y\partial_y - 2)V \\
        & = -\frac{1}{z} \vartheta(\vartheta + b_1 - 1)(\vartheta + b_2 - 1)(\vartheta + b_3-1)\tilde{V}.
    \end{split}
    \end{equation*}
    Furthermore, we have
    \begin{equation*}
        \frac{1}{4-2n} y\partial_y V - \mu V = (\vartheta + a_1)\tilde{V}.
    \end{equation*}
    This concludes the proof.
\end{proof}

The equation $\Hcal\tilde{V} = 0$ is the \emph{hypergeometric differential equation} \cite[(16.8.3)]{olver2026-09webpage} with $p=1$ and $q=3$, and its solutions are well understood. Whenever $b_1,b_2,b_3\notin -\N_0$, it is solved by the entire function
\begin{equation*}
    _1F_3(a_1;b_1,b_2,b_3;z) = \sum_{k=0}^{\infty} \frac{(a_1)_k}{(b_1)_k(b_2)_k(b_3)_k}\frac{z^k}{k!},
\end{equation*}
where we denote
\begin{equation*}
    (a)_k := a(a+1)\cdots(a+k-1), \quad a\in \C,
\end{equation*}
and we point out that $(a)_k = 0$ for all sufficiently large $k$ if and only if $-a\in \N_0$.

We can use these solutions as building blocks to obtain a basis of the solution space of $(\Acal - \mu)V = 0$. Since $\Acal$ is a fourth-order differential operator and $|y|^{2n}>0$ on $(0,\infty)$, we get a four-dimensional space of solutions.

\begin{lemma}\label{lem:hypergeometric-basis}
    Let $0<n<1$, $\mu \in \C$ and $z =-\tfrac{y^{4-2n}}{(4-2n)^4}$. For $n \neq \tfrac{1}{2}$ the functions
    \begin{equation}\label{eq:hypergeometric-basis-of-sol}
    \begin{split}
        V_0(y) & = {}_1F_3\bigl(a_1; b_1, b_2, b_3; z\bigr), \\
        V_1(y) & = y {}_1F_3\bigl(1+a_1-b_2; 2-b_2, 1+b_1-b_2, 1+b_3-b_2; z\bigr), \\
        V_2(y) & = y^2 {}_1F_3\bigl(1+a_1-b_3; 2-b_3, 1+b_1-b_3, 1+b_2-b_3; z\bigr), \\
        V_3(y) & = y^{3-2n} {}_1F_3\bigl(1+a_1-b_1; 2-b_1, 1+b_2-b_1, 1+b_3-b_1; z\bigr)
    \end{split}
    \end{equation}
    form a basis of solutions of $(\Acal - \mu)V = 0$ on $(0,\infty)$. If $n=\tfrac{1}{2}$, then there is a function $V_3^*$ with $V_3^* = y^2\log y + \Ocal(y^5|\log y|)$ that completes the basis $V_0,V_1,V_2,V_3^*$. Moreover, as $y\to 0$, it holds
    \begin{equation*}
        V_0 = 1 + \Ocal(y^{4-2n}), \quad V_1 = y + \Ocal(y^{5-2n}), \quad V_2 = y^2 + \Ocal(y^{6-2n}),\quad V_3 = y^{3-2n} + \Ocal(y^{7-4n})
    \end{equation*}
\end{lemma}

\begin{proof}
    For $0<n<1$, we have $b_1\in \bigl(\tfrac{1}{4},\tfrac{1}{2}\bigr)$. This implies that $b_2 = 1-b_1$, $b_3=1-2b_1$, $b_2-b_1 = b_3$, and $b_2-b_3=b_1$ are all non-integers. Only $b_1-b_3 = \tfrac{3}{4-2n}-1$ is an integer for $n=\tfrac{1}{2}$.

    For $n \neq \tfrac{1}{2}$, \cite[(16.8.6)]{olver2026-09webpage} yields the fundamental set of solutions \Cref{eq:hypergeometric-basis-of-sol} of $\Hcal\tilde{V} = 0$.

    For $n=\tfrac{1}{2}$, $V_0$, $V_1$, and $V_2$ are still linearly independent solutions, but since $b_1 = b_3 = \tfrac{1}{3}$, the equation $\Hcal\tilde{V} = 0$ has a double root. Using the Frobenius method, we find that there is a further linearly independent solution $V_3^* =  z^{2/3}\log z + \Ocal( z^{2/3}\log z)$. This completes the proof.
\end{proof}

\begin{lemma}
    Let $0<n<1$, $\mu \in \C$. A solution of $(\Acal-\mu)V = 0$ on $(0,\infty)$ satisfies \Cref{eq:eigenfct-at-zero} if and only if $V\in \spn \{V_0,V_2\}$.
\end{lemma}

\begin{proof}
    By \Cref{lem:hypergeometric-basis}, any solution to $(\Acal-\mu)V = 0$ is a linear combination of $V_0$, $V_1$, $V_2$, and $V_3$ or $V_3^*$ for $n=\tfrac{1}{2}$. Using the expansions of \Cref{lem:hypergeometric-basis}, we obtain
    \begin{equation*}
        V_0'(y) = \Ocal(y^{3-2n}) \to 0, \quad V_1'(y) \to 1, \quad V_2'(y) = \Ocal(y) \to 0, \quad V_3'(y) = \Ocal(y^{2-2n}) \to 0
    \end{equation*}
    and $(V_3^{*})'(y) = \Ocal(y\log y) \to 0$ as $y \to 0$. This rules out $V_1$. For the flux, we note that
    \begin{equation*}
        y^{2n}V_0'''(y) = \Ocal(y) \to 0, \quad y^{2n}V_2''' = \Ocal(y^3) \to 0,\quad y^{2n}V_3''' \to (3-2n)(2-2n)(1-2n),
    \end{equation*}
    which is nonzero for $0<n<1$ with $n\neq \tfrac{1}{2}$. Finally, $y^{2n}(V_3^{*})'''(y) \to 2$ as $y\to 0$, so also $V_3$ and $V_3^*$ do not satisfy \Cref{eq:eigenfct-at-zero}.
\end{proof}

With this, we can now use the general theory of hypergeometric functions to obtain eigenfunctions of $\Acal$ and hence of $\Lcal_0$ with polynomial growth at infinity. Notice that by the definition of $(a)_k$, $_{1}F_3(a_1;b_1,b_2,b_3;z)$ is a polynomial in $z$ if and only if $-a_1 \in \N_0$.

\begin{lemma}\label{lem:existence-eigenvalues}
    $V_0$ is a polynomial in $y^{4-2n}$ if and only if $\mu = j \in \N_0$. $V_2/y^2$ is a polynomial in $y^{4-2n}$ if and only if $\mu = \frac{2}{4-2n} + j$, $j\in \N_0$. 
\end{lemma}

Finally, we show that we have found all solutions of $(\Acal-\mu)V = 0$, by studying the behaviour of solutions of the hypergeometric differential equation at infinity. Note that $y\to +\infty$ corresponds to $z\to-\infty$. Therefore, we use that by \cite[(16.11.9)]{olver2026-09webpage}
\begin{equation}\label{eq:1F3-asymptotics}
    \frac{\Gamma(a_1)}{\Gamma(b_1)\Gamma(b_2)\Gamma(b_3)}{}_1F_3(a_1;b_1,b_2,b_3;z) \sim E_{1,3}(-ze^{i\pi}) + E_{1,3}(-ze^{-i\pi}), \quad \text{as } z\to -\infty
\end{equation}
where $E_{1,3}$ is defined via
\begin{equation}\label{eq:def-E13}
    E_{1,3}(-ze^{\pm i\pi}) = \frac{1}{2\pi 3^{\nu' + 1/2}}\exp\bigl(3(-z)^{1/3}e^{\pm i\pi/3}\bigr) \bigl(3(-z)^{1/3}e^{\pm i\pi/3}\bigr)^{\nu'}\bigl(1 + \Ocal(|z|^{-1/3})\bigr),
\end{equation}
with $\nu' = a_1 - b_1 - b_2 - b_3 + 1$ and $(-z)^{1/3} >0$.

\begin{lemma}\label{lem:behaviour-at-infinity}
    Let $\nu = \frac{2}{4-2n} - 1 - \mu$. Then, as $y\to \infty$, that is, as $z\to-\infty$, it holds
    \begin{equation*}
    \begin{split}
        V_0 & = \bigl(3(-z)^{1/3}\bigr)^{\nu} e^{\frac{3}{2}(-z)^{1/3}} \Bigl(\kappa_0 \cos\bigl(\tfrac{3\sqrt{3}}{2}(-z)^{1/3} + \tfrac{\pi\nu}{3}\bigr) + o(1)\Bigr), \\
        V_2 & = \bigl(3(-z)^{1/3}\bigr)^{\nu}e^{\frac{3}{2}(-z)^{1/3}} \Bigl(\kappa_2 \cos\bigl(\tfrac{3\sqrt{3}}{2}(-z)^{1/3} + \tfrac{\pi\nu}{3} - \tfrac{2\pi}{4-2n}\bigr) + o(1)\Bigr),
    \end{split}
    \end{equation*}
    with
    \begin{equation*}
    \begin{split}
        \kappa_0 & = \frac{\Gamma\bigl(\frac{1}{4-2n}\bigr) \Gamma\bigl(1-\frac{1}{4-2n}\bigr) \Gamma\bigl(1-\frac{2}{4-2n}\bigr)}{\pi  3^{\nu+1/2} \Gamma(-\mu)},\\
        \kappa_2 & = \frac{(4-2n)^{\frac{8}{4-2n}} \Gamma\bigl(1+ \frac{1}{4-2n}\bigr) \Gamma\bigl(1+\frac{2}{4-2n}\bigr) \Gamma\bigl(\frac{3}{4-2n}\bigr)}{\pi  3^{\nu+1/2} \Gamma\bigl(\frac{2}{4-2n}-\mu\bigr)}.
    \end{split}
    \end{equation*}
    In particular, $\kappa_0 = 0$ if and only if $\mu \in \N_0$, and $\kappa_2 = 0$ if and only if $\mu \in \tfrac{2}{4-2n} + \N_0$.
\end{lemma}

\begin{proof}
    Since $e^{\pm i\pi/3} = \tfrac{1}{2}\pm\tfrac{\sqrt{3}}{2}i$, we have in \Cref{eq:def-E13}
    \begin{equation*}
        \exp\bigl(3(-z)^{1/3}e^{\pm i\pi/3}\bigr) \bigl(e^{\pm i\pi/3}\bigr)^{\nu'} = e^{\frac{3}{2}(-z)^{1/3}} \exp\Bigl(\pm i\bigl(\tfrac{3\sqrt{3}}{2}(-z)^{1/3} + \tfrac{\pi\nu'}{3}\bigr)\Bigr).
    \end{equation*}
    Then \Cref{eq:1F3-asymptotics} reads
    \begin{equation}\label{eq:1F3-cos}
    \begin{split}
        \frac{\Gamma(a)}{\Gamma(b_1')\Gamma(b_2')\Gamma(b_3')}\;{}_1F_3(a;b_1',b_2',b_3';z) = \frac{\bigl(3(-z)^{1/3}\bigr)^{\nu'}  e^{\frac{3}{2}(-z)^{1/3}}}{\pi 3^{\nu'+1/2}} \Bigl(\cos\bigl(\tfrac{3\sqrt{3}}{2}(-z)^{1/3} + \tfrac{\pi\nu'}{3}\bigr) + \Ocal(|z|^{-1/3})\Bigr)
    \end{split}
    \end{equation}
    as $z \to - \infty$.

    We can apply this now to $V_0$ and $V_2$. With $b_1 = \tfrac{1}{4-2n}$, we have $V_0 = {}_1F_3(-\mu; b_1, 1-b_1, 1-2b_1; z)$, so $\nu = \nu_0 = 2b_1 - 1 - \mu$. If $\mu\notin\N_0$, we multiply \Cref{eq:1F3-cos} by $\Gamma(b_1)\Gamma(1-b_1)\Gamma(1-2b_1)/\Gamma(-\mu)$ and obtain the claim. If $\mu\in\N_0$, then $V_0$ is a polynomial in $z$ and $\kappa_0 = 0$, and the claim holds because $\bigl|\bigl(3(-z)^{1/3}\bigr)^{\nu}\bigr|  e^{\frac{3}{2}(-z)^{1/3}}$ grows faster than any power of $|z|$.

    We have $V_2 = y^2 {}_1F_3(2b_1-\mu; 1+2b_1, 3b_1, 1+b_1; z)$, so $\nu_2 = -4b_1 - 1 - \mu$. Moreover, $y^{4-2n} = (4-2n)^4(-z)$ gives
    \begin{equation*}
        y^2 = (4-2n)^{8b_1} (-z)^{2b_1} = (4-2n)^{8b_1} 3^{-6b_1} \bigl(3(-z)^{1/3}\bigr)^{6b_1}.
    \end{equation*}
    If $\mu\notin 2b_1+\N_0$, we multiply \Cref{eq:1F3-cos} by $y^2 \Gamma(1+2b_1)\Gamma(3b_1)\Gamma(1+b_1)/\Gamma(2b_1-\mu)$. The powers combine to
    \begin{equation*}
        \frac{3^{-6b_1} \bigl(3(-z)^{1/3}\bigr)^{6b_1} \bigl(3(-z)^{1/3}\bigr)^{\nu-6b_1}}{3^{\nu-6b_1+1/2}} = \frac{\bigl(3(-z)^{1/3}\bigr)^{\nu}}{3^{\nu+1/2}},
    \end{equation*}
    and the phase is $\tfrac{\pi\nu_2}{3} = \tfrac{\pi\nu_0}{3} - 2\pi b_1$. This is the claim. If $\mu\in 2b_1+\N_0$, then $V_2/y^2$ is a polynomial in $z$ and $\kappa_2 = 0$, and we argue as for $V_0$. Note that $\kappa_0$ and $\kappa_2$ vanish exactly where $1/\Gamma(-\mu)$ and $1/\Gamma(2b_1-\mu)$ vanish.
\end{proof}

We can now combine this to give a proof of \Cref{thm:linear-spectrum}

\begin{proof}[Proof of \Cref{thm:linear-spectrum}]
    We have $\Lcal_0V = \lambda V$ if and only if $(\Acal - \mu)V=0$ with $\mu = 1-\lambda$. Then by \Cref{lem:existence-eigenvalues}, we know that $(\Acal - \mu)V=0$ has a solution with \Cref{eq:eigenfct-at-zero} and \Cref{eq:eigenfct-at-infinity} if $\mu \in \N_0$ or $\mu \in \frac{1}{2-n} + \N_0$.

    Assume $\mu \in \C\setminus\bigl(\N_0 \cup \frac{1}{2-n} + \N_0\bigr) $. Then a solution to $(\Acal-\mu)V = 0$ with the correct behaviour at zero is given by $V=\alpha V_0 + \beta V_2$ for some constants $\alpha, \beta$. Since $|(3(-z)^{1/3})^{\nu}| e^{3(-z)^{1/3}/2} =(3(-z)^{1/3})^{\Re \nu} e^{3(-z)^{1/3}/2}$ grows faster than any power of $y$ as $y \to \infty$, \Cref{lem:behaviour-at-infinity} implies that if $V$ were polynomially bounded at infinity, then necessarily
    \begin{equation*}
        \alpha \kappa_0 \cos\Bigl( \frac{3\sqrt{3}}{2}(-z)^{1/3} + \frac{\pi \nu}{3}\Bigr) + \beta \kappa_2\cos\Bigl( \frac{3\sqrt{3}}{2}(-z)^{1/3} + \frac{\pi \nu}{3} - \frac{2\pi}{4-2n} \Bigr)  \longrightarrow 0,\quad  \text{as } -z \to \infty.
    \end{equation*}
    Since this function is $2\pi$-periodic, this implies that it vanishes identically, and since $2\pi/(4-2n)$ is not a multiple of $\pi$, the two cosine functions are linearly independent, we obtain $\alpha\kappa_0 = \beta \kappa_2 = 0$. Again, by \Cref{lem:behaviour-at-infinity} this implies $\alpha = \beta  = 0$, which concludes the proof.
\end{proof}

\subsection{The adjoint eigenvalue problem}\label{sec:linear-adjoint}

Next we identify the eigenfunctions of the adjoint operator for the non-negative eigenvalues of $\Lcal_0$. Here, the adjoint operator is defined with respect to the scalar product
\begin{equation*}
    \langle \phi,\psi \rangle = \int_0^{\infty} \phi \psi \dd y.
\end{equation*}
The formal adjoint of $\Acal$ is then given by
\begin{equation*}
    \Acal^{\dagger} \psi = \partial_y^3\bigl(y^{2n} \partial_y \psi\bigr) - \frac{1}{4-2n}\partial_y\bigl(y\psi\bigr).
\end{equation*}
We look for eigenfunctions $\psi$ of $\Acal^{\dagger}$ such that
\begin{equation}\label{eq:pairing-for-adjoint-eigenfct}
    \langle \Acal V, \psi \rangle = \langle V, \Acal^{\dagger} \psi\rangle
\end{equation}
for all $V\in C^4\bigl((0,\infty)\bigr)$ that satisfy \Cref{eq:eigenfct-at-zero} and \Cref{eq:eigenfct-at-infinity}. In particular, $\psi$ has to decay faster than any polynomial. The conditions at $y=0$ are then identified by integration by parts in \Cref{eq:pairing-for-adjoint-eigenfct}, which has the boundary terms
\begin{equation*}
    y^{2n}\partial_y^3 V \psi - \partial_y^2V y^{2n} \partial_y \psi + \partial_y V \partial_y\bigl(y^{2n}\partial_y \psi\bigr) - V\partial_y^2\bigl(y^{2n} \partial_y \psi\bigr) + \frac{1}{4-2n} yV\psi.
\end{equation*}
All boundary terms at infinity vanish by the decay of $\psi$. From \Cref{eq:eigenfct-at-zero}, we thus have the conditions
\begin{equation}\label{eq:adj-eigenfct-at-zero}
    y\psi \to 0,\quad y^{2n}\partial_y\psi \to 0,\quad \partial_y\bigl(y^{2n}\partial_y \psi\bigr) = \Ocal(1),\quad \partial_y^2\bigl(y^{2n} \partial_y \psi\bigr) \to 0, \qquad \text{as } y\to 0.
\end{equation}

The eigenvalue problem for $\Acal^{\dagger}$ is again a hypergeometric differential equation.

\begin{lemma}\label{lem:hypergeometric-adjoint}
    Let $z=-\tfrac{y^{4-2n}}{(4-2n)^4}$ and $\vartheta=z\frac{d}{dz}$ as above. Then
    $(\Acal^{\dagger}-\mu)\psi(y)=-\tfrac{1}{z} \Hcal^*\tilde\psi(z)$ for
    $\tilde\psi(z)=\psi(y)$, where
    \begin{equation*}
        \Hcal^*=\vartheta(\vartheta+b_1-1)(\vartheta+2b_1-1)(\vartheta+3b_1-1)
        +z(\vartheta+b_1+\mu)
    \end{equation*}
    and $b_1 = \tfrac{1}{4-2n}$.
\end{lemma}

\begin{proof}
Recall that $y\partial_y=(4-2n)\vartheta$ and $y^{-(4-2n)}=-\tfrac{1}{(4-2n)^4z}$.
Hence
\begin{equation*}
\begin{split}
    \partial_y^3\bigl(y^{2n}\partial_y\psi\bigr) &=y^{-(4-2n)} y\partial_y (y\partial_y+2n-1)(y\partial_y+2n-2)(y\partial_y+2n-3)\psi\\
    &=-\frac{1}{z} \vartheta(\vartheta+3b_1-1)(\vartheta+2b_1-1)(\vartheta+b_1-1)\tilde\psi
\end{split}
\end{equation*}
and $\tfrac{1}{4-2n}\partial_y(y\psi)=(\vartheta+b_1)\tilde\psi$.
\end{proof}

The equation $\Hcal^*\tilde\psi=0$ is the differential
equation \cite[(16.21.1)]{olver2026-09webpage} of the Meijer $G$-function
\cite[(16.17.1)]{olver2026-09webpage}
\begin{equation}\label{eq:Meijer-G-function}
\begin{split}
    G_\mu(y)&=G^{2,1}_{1,4}\bigl(-z; 1-b_1-\mu; 0, 1-2b_1, 1-3b_1, 1-b_1\bigr)\\
    &=\frac{1}{2\pi i}\int_{\Re s=-\sigma}
    \frac{\Gamma(-s) \Gamma(1-2b_1-s) \Gamma(b_1+\mu+s)}{\Gamma(3b_1+s) \Gamma(b_1+s)} (-z)^s\dd s,
\end{split}
\end{equation}
where $0<\sigma<b_1+\Re\mu$. For $\mu=0$ and $\mu=2b_1$ the factor
$\Gamma(b_1+\mu+s)$ cancels, and $G_\mu$ is the function $G^{2,0}_{0,3}$. For
$\mu=1$ we have $\Gamma(b_1+1+s)/\Gamma(b_1+s)=b_1+s$. So for the three
eigenvalues the integrand is analytic in $\{\Re s<0\}$. We define
\begin{equation*}
    \psi_m := \frac{1}{b_1} G_0,\qquad \psi_a := \frac{1}{b_1} G_{2b_1},\qquad
    \psi_\omega := \frac{1}{b_1^2} G_1 .
\end{equation*}
\bigskip

\begin{proposition}\label{prop:adjoint-eigenvalues}
Let $0<n<1$, $j\in\{m,a,\omega\}$ and $(\mu_m,\mu_a,\mu_\omega)=(0,2b_1,1)$.
\begin{thmenum}
    \item\thmitemlabel{it:adjoint-eigenvalues-1} $\psi_j$ is real and smooth on $(0,\infty)$. The function $\psi_j$ and all its derivatives decay faster than any power at infinity. Near $y=0$ we have
    \begin{equation*}
       \psi_j = c_0 + c_2y^{2-2n} + \Ocal(y^{4-2n}),
    \end{equation*}
    and this relation may be differentiated. In particular, $\psi_j$ satisfies \Cref{eq:adj-eigenfct-at-zero}.
    \item\thmitemlabel{it:adjoint-eigenvalues-2} For $\Re s>0$,
    \begin{equation*}
    \begin{split}
        \int_0^\infty y^{s-1}\psi_m\dd y & = \frac{\Gamma(b_1s) \Gamma(1-2b_1+b_1s)}{b_1^{4b_1s} \Gamma(3b_1-b_1s)},\\
        \int_0^\infty y^{s-1}\psi_a\dd y & = \frac{\Gamma(b_1s) \Gamma(1-2b_1+b_1s)}{b_1^{4b_1s} \Gamma(b_1-b_1s)}, \\
        \int_0^\infty y^{s-1}\psi_\omega\dd y & = (1-s) \int_0^\infty y^{s-1}\psi_m\dd y = (1-s)\frac{\Gamma(b_1s) \Gamma(1-2b_1+b_1s)}{b_1^{4b_1s} \Gamma(3b_1-b_1s)}.
    \end{split}
    \end{equation*}
    \item\thmitemlabel{it:adjoint-eigenvalues-3} $\Acal^{\dagger}\psi_j=\mu_j\psi_j$. Moreover,
    \begin{equation}\label{eq:adj-fund}
        \psi_\omega =\partial_y(y\psi_m) \qquad \text{and} \qquad \partial_y^2\bigl(y^{2n}\partial_y\psi_m\bigr)=\frac{1}{4-2n} y \psi_m .
    \end{equation}
\end{thmenum}
\end{proposition}

\begin{proof}
    \iref{it:adjoint-eigenvalues-1}: Since $2b_1\in(\tfrac{1}{2},1)$ is not an integer, \cite[(16.17.2)]{olver2026-09webpage} gives
    \begin{equation*}
    \begin{split}
        G_\mu & = \frac{\Gamma(1-2b_1) \Gamma(b_1+\mu)}{\Gamma(b_1) \Gamma(3b_1)}\;{}_1F_3\bigl(b_1+\mu; b_1, 2b_1, 3b_1; -z\bigr)\\
        & \quad + \frac{\Gamma(2b_1-1) \Gamma(1-b_1+\mu)}{\Gamma(1-b_1) \Gamma(1+b_1)}\;(-z)^{1-2b_1} {}_1F_3\bigl(1-b_1+\mu; 1-b_1, 1+b_1, 2-2b_1; -z\bigr) .
    \end{split}
    \end{equation*}
    The two functions ${}_1F_3$ are entire functions of $z$ with the value $1$ at $z=0$, and since $b_1=\tfrac{1}{4-2n}$,
    \begin{equation*}
        -z=b_1^4y^{4-2n},\qquad (-z)^{1-2b_1}=b_1^{4-8b_1}y^{2-2n} .
    \end{equation*}
    So $G_{\mu_j}$ is real and smooth on $(0,\infty)$, and $\psi_j=c_0+c_2 y^{2-2n}+\Ocal(y^{4-2n})$ as $y\to0$, where the relation may be differentiated. In particular,
    \begin{equation*}
        y^{2n}\partial_y\psi_j = (2-2n)c_2y+\Ocal(y^3),
    \end{equation*}
    which gives \Cref{eq:adj-eigenfct-at-zero}.

    To obtain the decay at infinity, we use Stirling's formula in the form \cite[(5.11.9)]{olver2026-09webpage}, that is, $|\Gamma(x+i\tau)|\sim\sqrt{2\pi} |\tau|^{x-\frac{1}{2}}e^{-\pi|\tau|/2}$ as $\tau\to\pm\infty$, uniformly for bounded real $x$. We apply this to each product of Gamma functions
    \begin{equation*} 
    \begin{split}
        \gamma_0(s) & = \frac{\Gamma(-s) \Gamma(1-2b_1-s)}{\Gamma(3b_1+s)},\\
        \gamma_{2b_1}(s) & = \frac{\Gamma(-s) \Gamma(1-2b_1-s)}{\Gamma(b_1+s)},\\
        \gamma_1(s) & = (b_1+s) \gamma_0(s) .
    \end{split}
    \end{equation*}
    in \Cref{eq:Meijer-G-function}. In particular, exactly one factor $e^{-\pi|\tau|/2}$ remains and the powers of $|\tau|$ add up to
    \begin{equation}\label{eq:adj-stirling}
        |\gamma_{\mu_j}(-\sigma+i\tau)|\le C (1+|\tau|)^{3\sigma+\mu_j+\frac{1}{2}-5b_1} e^{-\pi|\tau|/2}\qquad\text{for }\tau\in\R,
    \end{equation}
    where $C$ is bounded for $\sigma$ in compact subsets of $(0,\infty)$. Hence, by Cauchy's theorem, the integral in \Cref{eq:Meijer-G-function} does not depend on $\sigma>0$, and we may differentiate under the integral. Since $\vartheta(-z)^s=s (-z)^s$, we obtain for every $k\in\N_0$ and every $\sigma>0$
    \begin{equation}\label{eq:adj-diff}
        \vartheta^kG_{\mu_j}=\frac{1}{2\pi i}\int_{\Re s=-\sigma}s^k \gamma_{\mu_j}(s) (-z)^s\dd s,\qquad
        |\vartheta^kG_{\mu_j}|\le C_{k,\sigma} (-z)^{-\sigma} .
    \end{equation}
    Since $y\partial_y=(4-2n)\vartheta$ and $-z=\tfrac{y^{4-2n}}{(4-2n)^4}$, the function $\psi_j$ and all its derivatives decay faster than any power of $y$.
        
    \noindent\iref{it:adjoint-eigenvalues-2}: Fix $j$ and $\sigma>0$. By \Cref{eq:adj-stirling}, $\tau \mapsto \gamma_{\mu_j}(-\sigma+i\tau)$ is continuous and integrable on $\R$. We parametrise the line of integration in \Cref{eq:Meijer-G-function} by $-\sigma+i\tau$, $\tau\in\R$, substitute $-z=e^u$, and obtain
    \begin{equation*}
        g(u) := e^{\sigma u} G_{\mu_j}\big|_{-z=e^u} = \frac{1}{2\pi}\int_{-\infty}^{\infty}\gamma_{\mu_j}(-\sigma+i\tau) e^{i\tau u}\dd\tau.
    \end{equation*}
    The function $g$ is integrable since \Cref{eq:adj-diff} with $k=0$ implies that $|g(u)|\le C e^{-\sigma|u|/2}$. So $\tau \mapsto \gamma_{\mu_j}(-\sigma+i\tau)$ and its Fourier transform are both integrable, and the Fourier inversion theorem gives, for every $\tau$
    \begin{equation*}
        \gamma_{\mu_j}(-\sigma+i\tau) = \int_{-\infty}^{\infty} g(u)  e^{-i\tau u}\dd u
        = b_1^{4(\sigma-i\tau)-1}\int_0^\infty y^{\frac{\sigma-i\tau}{b_1}-1} G_{\mu_j}\dd y ,
    \end{equation*}
    where we substituted $e^u = -z = \tfrac{y^{4-2n}}{(4-2n)^4}$. With $s=\tfrac{\sigma-i\tau}{b_1}$ this reads
    \begin{equation*}
        \int_0^\infty y^{s-1} G_{\mu_j}\dd y = b_1^{1-4b_1s} \gamma_{\mu_j}(-b_1s) = \frac{\Gamma(b_1s) \Gamma(1-2b_1+b_1s) \Gamma(b_1+\mu_j-b_1s)}{b_1^{4b_1s-1} \Gamma(3b_1-b_1s) \Gamma(b_1-b_1s)}
        \qquad\text{for }\Re s>0 .
    \end{equation*}
    Since $\psi_m = \tfrac{1}{b_1}G_0$, $\psi_a = \tfrac{1}{b_1}G_{2b_1}$ and $\psi_\omega = \tfrac{1}{b_1^2}G_1$, and $\Gamma(b_1+1-b_1s) = b_1(1-s) \Gamma(b_1-b_1s)$, this is \iref{it:adjoint-eigenvalues-2}.

    \noindent\iref{it:adjoint-eigenvalues-3}: By \cite[(16.21.1)]{olver2026-09webpage} we have $\Hcal^*G_\mu=0$, so $\Acal^{\dagger}\psi_j=\mu_j\psi_j$ by \Cref{lem:hypergeometric-adjoint}.

    For the first identity in \Cref{eq:adj-fund} we use $y\partial_y=(4-2n)\vartheta$, \Cref{eq:adj-diff} and $\gamma_1(s)=(b_1+s) \gamma_0(s)$ and obtain
    \begin{equation*}
        \partial_y(y\psi_m)=\frac{1}{b_1} (b_1+\vartheta) \psi_m
        =\frac{1}{b_1^2}\cdot\frac{1}{2\pi i}\int_{\Re s=-\sigma}(b_1+s) \gamma_0(s) (-z)^s\dd s
        =\frac{1}{b_1^2} G_1=\psi_\omega .
    \end{equation*}
    For the second identity, $G_0$ is the function $G^{2,0}_{0,3}(-z;-;0,1-2b_1,1-3b_1)$, for which \cite[(16.21.1)]{olver2026-09webpage} reads
    \begin{equation*}
        \vartheta(\vartheta+2b_1-1)(\vartheta+3b_1-1) G_0=-z G_0 .
    \end{equation*}
    On the other hand, since $y\partial_y=\tfrac1{b_1}\vartheta$, $2n-2=\tfrac{2b_1-1}{b_1}$ and $2n-1=\tfrac{3b_1-1}{b_1}$,
    \begin{equation*}
        \partial_y^2\bigl(y^{2n}\partial_y\psi\bigr)
        =y^{2n-3} (y\partial_y+2n-2)(y\partial_y+2n-1) y\partial_y\psi
        =\frac{y^{2n-3}}{b_1^3} \vartheta(\vartheta+2b_1-1)(\vartheta+3b_1-1) \tilde\psi .
    \end{equation*}
    For $\psi=\psi_m$ the right-hand side is $\tfrac{y^{2n-3}}{b_1^3} (-z) \psi_m=b_1 y \psi_m$, because $-z=b_1^4 y^{4-2n}$. This completes the proof.
\end{proof}

By duality, only the diagonal pairings do not vanish, and by \Cref{it:adjoint-eigenvalues-2} these are given by
\begin{equation}\label{eq:relevant-pairings}
\begin{split}
    \langle 1,\psi_m \rangle & = \frac{\Gamma(b_1)\Gamma(1-b_1)}{b_1^{4b_1}\Gamma(2b_1)} \neq 0, \\
    \langle y^2,\psi_a \rangle & = \frac{\Gamma(3b_1)\Gamma(1+b_1)}{b_1^{12b_1}\Gamma(-2b_1)} \neq 0,\\
    \langle y^{4-2n}+C_n,\psi_\omega \rangle & = (4-2n)C_n\langle1,\psi_m\rangle.
\end{split}
\end{equation}
In particular, $\langle y^{4-2n},\psi_m \rangle=-C_n\langle 1,\psi_m \rangle$, $\langle  y^{4-2n},\psi_a \rangle=0$ and $\langle y^{4-2n},\psi_\omega\rangle=(4-2n)C_n\langle 1,\psi_m \rangle$.

\section{The nonlinear argument}\label{sec:bootstrap}

In this section we transform our problem into a renormalisation group flow and show that we can bootstrap the conditions for the flow depending on sufficient bounds for the solutions of the interior problem $(m,a,\omega)$ and the self-similar problem $U$. We reformulate the problem as a flow for the variables $(\eps,a,\omega, W)$ with $\eps^2 = m/(a\ell^2)$ and $W=\partial_y U$. Then we state the bootstrap argument and the propositions that improve its conditions. The proofs of the propositions are then provided in the subsequent sections of this paper. 

\subsection{The remainder equation}\label{sec:remainder-equation}

Recall from \Cref{eq:ansatz}, that the interior profile is given by $m(t) + a(t) x^2 + \Psi(x;m(t),a(t),\omega(t))$ and that we write the solution to \Cref{eq:thin-film-equation} as
\begin{equation*}
    h(t,x) = m(t) + a(t) x^2 + \Psi(x;m(t),a(t),\omega(t)) + R(t,x), \quad R(t,x) = m(t) U(s,y)
\end{equation*}
where, with the length scale $\ell$ formally derived in \Cref{eq:def-ell}, we have introduced the self-similar variables
\begin{equation}\label{eq:def-y-s-ell}
    y = \frac{x}{\ell}, \quad \frac{ds}{dt} = \frac{\omega}{m}, \quad \ell^{4-2n} = \frac{a^nm}{\omega}.
\end{equation}
We will furthermore denote
\begin{equation}\label{eq:def-eps}
    \eps^2 = \frac{m}{a\ell^2}, \qquad \mu_{\eps}(y) = (y^2+\eps^2)^n, \quad \text{so that} \quad (m+ax^2)^n = (a\ell^2)^n \mu_{\eps}(y). 
\end{equation}
Observe that both $\ell$ and $\eps$ are functions of $s$. In particular, if $m\to 0$, the self-similar region $x\sim \ell$ will shrink in the $x$-scale, while in the self-similar variables $x\sim \ell$ corresponds to $y\sim 1$.

Inserting this ansatz into \Cref{eq:thin-film-equation} and using that $\Psi$ is linear in $\omega$ by \Cref{eq:def-corrector}, we may compute
\begin{equation*}
    \partial_t \bigl(m(t) + a(t) x^2 + \Psi(x;m(t),a(t),\omega(t)) \bigr) = \partial_tm(1+\partial_m\Psi) + \partial_t a (x^2 + \partial_a \Psi) + \partial_t \omega \frac{\Psi}{\omega}.
\end{equation*}
Then, replacing $x$ by the rescaled spatial variable $y$, we get the right-hand side of the form
\begin{equation*}
    \frac{\partial_t m}{\omega} \Phi_m + \frac{\ell^2\partial_t a}{\omega} \Phi_a + \frac{m\partial_t\omega}{\omega^2}\Phi_{\omega},
\end{equation*}
where we denote
\begin{equation}\label{eq:def-Phi}
\begin{split}
    \Phi_m(y;m(t),a(t),\omega(t)) & = 1 + \partial_m \Psi(\ell y;m(t),a(t),\omega(t)), \\ \Phi_a(y;m(t),a(t),\omega(t)) & = y^2 + \ell^{-2}\partial_a \Psi(\ell y;m(t),a(t),\omega(t)), \\ \Phi_{\omega}(y;m(t),a(t),\omega(t)) & = \frac{\Psi(\ell y;m(t),a(t),\omega(t))}{m(t)}.
\end{split}
\end{equation}
Using that $\Psi$ satisfies \Cref{eq:integrated-corrector-equation}, $m+ax^2 = a\ell^2(y^2 + \eps^2)$ and $\omega\ell^{2-2n} = a^{n+1}\eps^2$ by definition of $\ell$, we obtain
\begin{equation}\label{eq:initial-value-problems-Phi}
\begin{split}
    \partial_y^2 \Phi_m & = \frac{1}{2}\eps^2\bigl((y^2+\eps^2)^{-n} - \eps^{-2n}\bigr), \qquad \Phi_m(0) = 1, && \Phi'_m(0) = 0 \\
    \partial_y^2 \Phi_a & = 2 + \frac{1}{2}\eps^2 \bigl(y^2(y^2+\eps^2)^{-n} - \tfrac{1}{1-n}\bigl((y^2+\eps^2)^{1-n} - \eps^{2-2n}\bigr)\bigr), \quad && \Phi_{a}(0) = \Phi_{a}'(0)=0,\\
    \partial_y^2 \Phi_{\omega} & = \frac{1}{2(1-n)}\bigl((y^2+\eps^2)^{1-n} - \eps^{2-2n} \bigr), && \Phi_{\omega}(0) = \Phi_{\omega}'(0)=0.
\end{split}
\end{equation}
Integrating twice, we obtain the estimates
\begin{equation}\label{eq:estimates-Phi-phi}
    \bigl|\Phi_m - 1\bigr| \leq C \eps^{2-2n}y^2, \qquad \bigl|\Phi_a - y^2\bigr| \leq C \eps^{2}y^{4-2n}, \qquad \bigl|\Phi_{\omega} - \tfrac{y^{4-2n}}{C_n}\bigr| \leq C \eps^{2-2n}y^2.
\end{equation}
Observe that as $\eps \to 0$, we have
\begin{equation}\label{eq:def-phi}
    \Phi_m \to 1 =: \phi_m, \quad \Phi_{a} \to y^2 =: \phi_a, \quad \text{and} \quad \Phi_{\omega} \to y^{4-2n}/C_n =: \phi_{\omega},
\end{equation}
where the first two are eigenfunctions of $\Lcal_0$ with eigenvalues $1$ and $\tfrac{1-n}{2-n}$, and the eigenfunction $y^{4-2n} + C_n$ belonging to the eigenvalue $0$ can be reconstructed from $C_n(\Phi_{\omega} + \Phi_m)$. Note that this structure has a natural interpretation in terms of our self-similar scales: since $\Psi$ is linear in $\omega$, $\Phi_m + \Phi_{\omega}$ is the derivative of the interior profile $m + ax^2 + \Psi$ along $(m,\omega) \mapsto (\lambda m, \lambda \omega)$. Since this rescaling leaves $m/\omega$ and $\ell$ fixed, both the time rescaling and the space rescaling are unaffected and the change is stationary, giving eigenvalue $0$. A change of $m$ is a translation of the touchdown time since the remaining time $\tau = m/\omega$ changes linearly; this corresponds to an eigenvalue of $1$. Finally, a perturbation of $a$ to $a+\delta_a$ gives a perturbation of the regime to $\delta_a x^2/m = \delta_a \ell^2/m y^2$. Since $\ell^2/m \sim e^{(1-\tfrac{2}{4-2n})s}$, we obtain the eigenvalue $1-\tfrac{2}{4-2n} = \tfrac{1-n}{2-n}$.

We expect $m$, $a$, and $\omega$ to evolve almost like \Cref{eq:leading-order-m-a-omega}. With this motivation, it makes sense to denote the modulation errors by
\begin{equation*}
    e_m := \frac{\partial_t m + \omega}{\omega}, \qquad e_a := \frac{\ell^2}{\omega} \bigl(\partial_t a + \frac{\omega^2}{4am^n}\bigr), \qquad e_{\omega} = \frac{m\partial_t\omega}{\omega^2}.
\end{equation*}
Then the remainder equation is given by
\begin{equation}\label{eq:remainder-equation}
    \partial_s U = \Lcal_{\eps}U + F_{\eps} - e_m \Phi_m - e_a \Phi_a - e_{\omega}\Phi_{\omega} + \Scal(U) + \Ncal(U),
\end{equation}
where we denote by $F_{\eps}$ the residual from introducing the modulation errors
\begin{equation}\label{eq:def-F-eps}
    F_{\eps} := \Phi_m - 1 + \frac{\omega\ell^2}{4am^n}\Phi_a = \Phi_m - 1 + \frac{1}{4}\eps^{2-2n}\Phi_a,
\end{equation}
where we used that $\omega\ell^2 = \eps^{2-2n}am^n$ by definition of $\eps$. In particular, $F_{\eps}(0) = \partial_y F_{\eps}(0) = 0$. We may use \Cref{eq:initial-value-problems-Phi} to obtain
\begin{equation*}
    \partial_y^2 F_{\eps} = \frac{\eps^2}{2(y^2+\eps^2)^n} + \frac{\eps^{4-2n}}{8}\Biggl(\frac{y^2}{(y^2+\eps^2)^n} - \frac{(y^2+\eps^2)^{1-n} - \eps^{2-2n}}{1-n}\Biggr),
\end{equation*}
where the cancellation of the $\eps^{2-2n}$-terms again underlines that we have to allow the change of the curvature. Together, this implies the pointwise bounds, uniformly for small $\eps$,
\begin{equation}\label{eq:pointwise-bounds-F-eps}
    |F_{\eps}(y)| \leq C \eps^{\beta_F}(1+|y|)^{4-2n}, \quad |\partial_y F_{\eps}(y)| \leq C \eps^{\beta_F}(1+|y|)^{3-2n},
\end{equation}
where $\beta_F$ is defined by
\begin{equation*}
    \beta_F = \min\{2,3-2n\} \quad \text{for } n\neq \frac{1}{2} \quad \text{and} \quad \beta_F \in (0,2) \quad \text{for } n = \frac{1}{2},
\end{equation*}
which comes from
\begin{equation}\label{eq:case-integral}
    \int_0^y \frac{\eps^2}{2(r^2 + \eps^2)^n} \dd r \leq \begin{cases}
        \frac{1}{2(1-2n)}\eps^2 y^{1-2n} & \text{if } n < \tfrac{1}{2}, \\
        \frac{1}{2} \eps^2\log(1+2y/\eps) & \text{if } n = \tfrac{1}{2}, \\
        C \eps^{3-2n} & \text{if } n > \tfrac{1}{2}.
    \end{cases}
\end{equation}

The nonlinearity collects all missing terms coming from $\partial_x(h^n\partial_x^3 h)$, so that
\begin{equation}\label{eq:def-Ncal}
    \Ncal(U) := - \partial_y\bigl((H^n-\mu_{\eps})(\partial_y^3\Phi_{\omega} + \partial_y^3U)\bigr), \quad H = \frac{h}{a\ell^2} = y^2 + \eps^2 + \eps^2(\Phi_{\omega} + U).
\end{equation}
Finally, $\Scal$ contains the terms coming from the change of variables in $\partial_t R$. For this, observe that $R=mU$ implies
\begin{equation*}
    \frac{1}{\omega}\partial_t R = \frac{\partial_t m}{\omega} U + \partial_s U - \frac{m}{\omega} \frac{\partial_t\ell}{\ell} y \partial_y U.
\end{equation*}
Now we note that by definition of $\ell$, see \Cref{eq:def-y-s-ell}, we have
\begin{equation*}
    - \frac{\partial_t m}{\omega} = 1 - e_m, \qquad \frac{m}{\omega} \frac{\partial_t\ell}{\ell} = \frac{1}{4-2n} \frac{m}{\omega} \bigl(n\frac{\partial_ta}{a} + \frac{\partial_tm}{m} - \frac{\partial_t \omega}{\omega}\bigr) = \frac{1}{4-2n}\bigl(-1 + e_m - e_{\omega} + n \partial_s \log a\bigr).
\end{equation*}
For the last term, we further observe that by definition of $e_a$, it holds
\begin{equation*}
    \partial_s \log a = \frac{m}{\omega} \frac{\partial_t a}{a} = \frac{m}{\omega a} \biggl(\frac{\omega}{\ell^2} e_a - \frac{\omega^2}{4am^n}\biggr) = \eps^2 e_a - \frac{1}{4}\eps^{4-2n}.
\end{equation*}
Then the remaining terms not already included in $\Lcal_{\eps}$ are given by
\begin{equation}\label{eq:def-Scal}
    \Scal(U) := -e_m U + \frac{1}{4-2n}\bigl(e_m - e_{\omega} + n \eps^2e_a  - \tfrac{n}{4}\eps^{4-2n}\bigr) y \partial_y U = -e_m U + e_{\ell} y\partial_y U,
\end{equation}
where the last notation is motivated by
\begin{equation*}
    \partial_s \log \ell = - \frac{1}{4-2n} + e_{\ell}, \quad e_{\ell} = \frac{e_m-e_{\omega} + n\partial_s \log a}{4-2n}.
\end{equation*}

It will be easier to obtain bounds for $W = \partial_y U$. This stems from the fact that $\partial_y^2(\mu\partial_y^2 \cdot)$ is symmetric and non-negative for any mobility $\mu\geq 0$. Differentiating \Cref{eq:remainder-equation}, we obtain the equation for $W$ given by
\begin{equation}\label{eq:remainder-equation-W}
    \partial_s W = \Mcal_{\eps} W + \partial_y\bigl(F_{\eps} - e_m\Phi_m - e_a \Phi_a - e_{\omega}\Phi_{\omega} + \Scal(U) + \Ncal(U)\bigr)
\end{equation}
with linear operator given by
\begin{equation*}
    \Mcal_{\eps}W = \Bigl(1 - \frac{1}{4-2n}\Bigr) W - \frac{1}{4-2n}y\partial_y W - \partial_y^2(\mu_{\eps}\partial_y^2 W).
\end{equation*}

\paragraph{The function space} We define the function space
\begin{equation*}
    X = L^2\bigl((0,\infty);\rho \dd y\bigr)
\end{equation*}
where, $R_{\rho} \geq 5$ and $b> \tfrac{11}{2} - 2n$, we define the weight $\rho\in C^{\infty}([0,\infty))$ by
\begin{equation}\label{eq:def-weight}
    \rho \equiv 1 \quad \text{for } y\in [0,R_{\rho}], \qquad \rho(y) = (y/R_{\rho})^{-2b}\quad \text{for } y \in [2R_{\rho},\infty)
\end{equation}
and $\rho$ is nonincreasing with
\begin{equation*}
    |\rho'(y)| \leq C \frac{\rho(y)}{y} \quad \text{and} \quad |\rho''(y)| \leq C \frac{\rho(y)}{y^2}.
\end{equation*}

The motivation for choosing this weight is twofold: the polynomial decay at infinity makes sure that the right-hand side of \Cref{eq:remainder-equation-W} is contained in $X$. In particular, the eigenfunctions of $\Mcal_0$, $\partial_y \Phi_j$ and $\partial_y F_{\eps}$ are in $X$. Furthermore, we need to be careful: the term $y\partial_y W$ is not a compact perturbation at infinity. On the contrary, the fourth-order part is smaller by a factor $y^{-(4-2n)}$. However, the equation
\begin{equation*}
    \partial_s\tilde{W} = (1-b_1)\tilde{W} - b_1y\partial_y \tilde{W}
\end{equation*}
has the solution $\tilde{W}(s,y) = e^{(1-b_1)s} \tilde{W}_0(e^{-b_1s}y)$ and we compute
\begin{equation*}
    \int_0^{\infty} |\tilde{W}(s,y)|^2 y^{-2b} \dd y = e^{-2(b_1(b+1/2)-1)s} \int_0^{\infty} |\tilde{W}_0(y)|^2 y^{-2b}\dd y,
\end{equation*}
so that a polynomial weight lets the transport part of the semigroup decay exponentially.

We also point out that on the space $X$, there is an energy-dissipation mechanism: indeed, along smooth flows of the linear equation $\partial_s W = \Mcal_{\eps}W$ it holds
\begin{equation}\label{eq:energy-dissipation-W}
    \frac{d}{ds}\|W\|_X^2 + D_{\eps}(W) \leq 2C_1\|W\|_X^2,
    \qquad
    D_{\eps}(W) := \int_0^{\infty} (y^2+\eps^2)^n |\partial_y^2 W|^2 \rho \dd y,
\end{equation}
with a constant $C_1$ that does not depend on $\eps\in(0,1]$, see \Cref{lem:M-eps-energy-dissipation}.

\paragraph{Localisation} We study the thin-film equation on the torus, so the remainder $R(t,\ell y)/m$ is only defined for $|y|\leq \pi/\ell$, while the linear theory is done on $(0,\infty)$. This is important since $\ell \to 0$ along a solution that ruptures. In order to bring the solution to the torus again, we have to localise. For this, we define for a fixed radius $r_0 > 0$ the smooth, even, nonincreasing function $\chi_{r_0}$ with
\begin{equation*}
    \chi_{r_0}(x) \equiv 1 \quad \text{for } |x| \leq \frac{r_0}{32}, \qquad \chi_{r_0}(x) \equiv 0 \quad \text{for } |x|\geq \frac{r_0}{16}.
\end{equation*}

Then, we define
\begin{equation*}
    \tilde{U}(s,y) = \frac{\chi_{r_0}(\ell y) R(t,\ell y)}{m(s)}, \qquad \tilde{W} = \partial_y U, \qquad \chi_0(s,y) = \chi_{r_0}(\ell(s)y).
\end{equation*}
We immediately drop the tildes and from now on, $U$ and $W$ will denote the localised functions. 

\begin{lemma}\label{lem:localised-remainder-equation}
    The localised function $U$ satisfies the equation
    \begin{equation*}
        \partial_s U = \Lcal_{\eps}U + \chi_0 \bigl(F_{\eps} - e_m \Phi_m - e_a\Phi_a - e_{\omega}\Phi_{\omega} \bigr) + \Scal(U) - \partial_y \bigl((H^n - \mu_{\eps}) (\chi_0 \partial_y^3\Phi_{\omega} + \partial_y^3 U)\bigr) + F_{\loc},
    \end{equation*}
    where $F_{\loc}$ is supported in $\tfrac{r_0}{32\ell}\leq |y| \leq \tfrac{r_0}{16\ell}$. If $h\geq c_E >0$ and $|\partial^k_xh| \leq C_E$ for $\tfrac{r_0}{32}\leq |x| \leq \tfrac{r_0}{16}$ and $0\leq k \leq 4$, then
    \begin{equation*}
        \|\partial_y F_{\loc}\|_{X} \leq C(r_0,c_E,C_E) \ell^{b+\tfrac{1}{2}}, \quad |\langle F_{\loc}, \psi_j\rangle| \leq C_N(r_0,c_E,C_E) \ell^N
    \end{equation*}
    for every $N\in \N$.
\end{lemma}

Note that our analysis makes sure that $h$ is strictly positive outside the touchdown region, see \Cref{def:controlled}, so that the estimates for $F_{\loc}$ always follow. Since $\ell \leq C\eps^{1/(1-n)}$, in fact these terms can be made of arbitrarily small order choosing $b$ large enough.

\begin{proof}
    Write the remainder equation \Cref{eq:remainder-equation-intro-original-var} as
    \begin{equation*}
        \partial_t R + \partial_x\bigl(h^n\partial_x^3 R\bigr) = \Rcal_0 - \partial_x\bigl((h^n-(m+ax^2)^n)\partial_x^3 \Psi\bigr),
    \end{equation*}
    where $\Rcal_0 =\omega \bigl(F_{\eps} - e_m \Phi_m - e_a\Phi_a - e_{\omega}\Phi_{\omega}\bigr)$. We multiply by $\chi_{r_0}$ and commute $\chi_{r_0}$ with $\partial_x$ and obtain
    \begin{equation*}
        \partial_t (\chi_{r_0}R) + \partial_x\bigl(h^n\partial_x^3 (\chi_{r_0}R) \bigr) = \chi_{r_0}\Rcal_0 - \partial_x\bigl(\chi_{r_0}(h^n-(m+ax^2)^n)\partial_x^3 \Psi\bigr) + F_{\chi},
    \end{equation*}
    where 
    \begin{equation*}
        F_{\chi} = \partial_x\bigl(h^n[\partial_x^3,\chi_{r_0}]R\bigr) + \chi_{r_0}' h^n\partial_x^3 R + \chi_{r_0}'(h^n-(m+ax^2)^n)\partial_x^3 \Psi.
    \end{equation*}
    In the variables $(s,y)$ we obtain
    \begin{equation*}
        F_{\loc}(s,y) := \frac{1}{\omega}F_{\chi}(t,\ell y).
    \end{equation*}
    On $\supp \chi_{r_0}'(x)\subset [r_0/32,r_0/16]$ now every term is bounded by the assumptions and since $m+ax^2+\Psi$ is bounded. Hence $|F_{\chi}| + |\partial_x F_{\chi}| \leq C = C(r_0,c_{E},C_{E})$, and since $\rho(y) \leq Cy^{-2b}$, we get
    \begin{equation*}
        \|\partial_y F_{\loc}\|_{X}^2 \leq C\ell^2 \int_{\frac{r_0}{32\ell}}^{\frac{r_0}{16\ell}} y^{-2b} \dd y \leq C\ell^{2b+1}.
    \end{equation*}
    The pairings are estimated via $|\langle F_{\loc},\psi_j\rangle| \leq \|F_{\loc}\|_{L^1}\|\psi_j\|_{L^{\infty}(r_0/(32\ell),\infty)} \leq C_N \ell^N$ for every $N$ since $\psi_j$ decays faster than any polynomial.
\end{proof}

\paragraph{Fixing $\beta$} Recall that by construction we assumed that the remainder is $\Ocal(x^4)$ at $x=0$. In particular, initially $|R_0(\ell_0 y)| \lesssim \ell_0^4 y^4$ and $|U_0(y)| \lesssim \tfrac{\ell_0^4}{m_0} y^4$. So the initial condition is of size $\ell^4/m \sim \eps^{\frac{2n}{1-n}}$, which comes from \Cref{eq:def-y-s-ell} and \Cref{eq:def-eps}. The forcing term $F_{\eps}$ has a pointwise bound of size $\eps^{\beta_F}$, so we expect the solution $U$ and hence also $W = \partial_y U$ to be of the size $\eps^{\beta}$, where
\begin{equation}
    \beta = \min\{\beta_F,\frac{2n}{1-n}\}.
\end{equation}
We point out that $\beta = \frac{2n}{1-n}$ for $n< \tfrac{1}{2}$ and $\beta = \beta_F$ for $n > \tfrac{1}{2}$, so the behaviour of the remainder equation changes: for $n<\tfrac{1}{2}$ its dynamics is determined by the data, for $n> \tfrac{1}{2}$ by the forcing in the touchdown region.

Note that $\eps$ is itself time-dependent, so we can hope for bounds of the form $\|W(s)\|_X \leq K \eps(s)^{\beta}$. In fact, differentiating $\eps^{2(2-n)} = \omega m^{1-n}/a^2$ yields the following flow for $\eps$:
\begin{equation}
    \partial_s \log \eps = - \frac{1-n}{2(2-n)} + \frac{(1-n)e_m + e_{\omega} - 2\partial_s \log a}{2(2-n)}.
\end{equation}
Since the second term consists of modulation errors and of $\eps^{4-2n}$ we expect that this term is integrable in $s$, so to leading order
\begin{equation*}
    \eps(s) = \eps(s_0)e^{- \frac{1-n}{2(2-n)}(s-s_0)},
\end{equation*}
which implies that
\begin{equation}
    \eps(s)^{\beta} = \eps(s_0)^{\beta} e^{-\kappa(s-s_0)} \sim (T-t)^{\kappa},
\end{equation}
where $\kappa$ is from \Cref{thm:main-result}. We make this rigorous in \Cref{cor:control-estimates-modulation}.

\subsection{Defining $m$, $a$, and $\omega$}

The remainder equation \Cref{eq:remainder-equation} still contains the unstable and centre modes $e_m\Phi_m$, $e_a\Phi_a$ and $e_{\omega}\Phi_{\omega}$. In order to solve for a remainder which remains small, we have to remove those modes. For this, we define the functions $m(t)$, $a(t)$, and $\omega(t)$ by the orthogonality relations
\begin{equation}\label{eq:orthogonality-relations}
    \langle U(s,\cdot),\psi_m\rangle = \langle U(s,\cdot),\psi_a\rangle = \langle U(s,\cdot),\psi_{\omega}\rangle = 0
\end{equation}
which implies that $U$, and hence also $W$, has no component in the unstable and centre directions. Furthermore, we get by integration by parts
\begin{equation}\label{eq:U-at-y-0}
    U(s,0) = -\frac{1}{\langle 1,\psi_m\rangle} \int_0^{\infty} W(s,y) \Theta_m(y) \dd y,
\end{equation}
where we define
\begin{equation*}
    \Theta_j(y) = \int_{y}^{\infty} \psi_j(y') \dd y', \qquad j \in \{m,a,\omega\},
\end{equation*}
which decay faster than any polynomial. We point out that $\Theta_m(0) = \langle 1,\psi_m \rangle \neq 0$ and $\Theta_a(0) = \Theta_\omega(0)=0$.

Assuming the remainder is small, we can show that parameters satisfying the orthogonality relations \Cref{eq:orthogonality-relations} always exist. We first do this for a function of space only, that is, we fix a time. For a given set of parameters $(m,a,\omega) \in (0,\infty)^3$ with $\ell$ and $\eps$ defined via \Cref{eq:def-y-s-ell,eq:def-eps} and a given smooth and positive function $h$ on $\Tbb$, we make the dependence of $U$ on the parameters explicit and denote $U[m,a,\omega](y)$ by
\begin{equation*}
    U[m,a,\omega](y) := \frac{\chi_{r_{0}}(\ell y) \biggl(h(\ell y) - \bigl(m+a(\ell y)^2 + \Psi(\ell y;m,a,\omega)\bigr)\biggr)}{m}, \qquad W[m,a,\omega](y) = \partial_y U [m,a,\omega](y).
\end{equation*}
We can then show that, whenever $W[m,a,\omega](y)$ is small enough, we can find corresponding parameters for which the orthogonality relations hold.

\begin{proposition}\label{prop:existence-of-parameters}
    There is a constant $C_*$ and for every $K\geq 1$ a number $\eps_* = \eps_*(K) >0$ with the following property: let $h$ be any smooth positive function on $\Tbb$ and let $(\bar{m},\bar{a},\bar{\omega}) \in (0,\infty)^3$ be parameters with $\bar{\eps}\leq \eps_*$ for which
    \begin{equation*}
        \|W[\bar{m},\bar{a},\bar{\omega}]\|_{X} + |U[\bar{m},\bar{a},\bar{\omega}](0)| \leq K \bar{\eps}^{\beta}.
    \end{equation*}
    Then there is exactly one solution $(m,a,\omega) \in (0,\infty)^3$ such that
    \begin{equation*}
        \langle U[m,a,\omega], \psi_m \rangle = \langle U[m,a,\omega], \psi_a \rangle = \langle U[m,a,\omega], \psi_\omega \rangle = 0
    \end{equation*}
    and
    \begin{equation*}
        \Big|\frac{m}{\bar{m}} - 1\Big| + \bar{\eps}^{-2}\Big|\frac{a}{\bar{a}} - 1\Big| + \Big|\frac{\omega}{\bar{\omega}} - 1\Big| \leq C_* K \bar{\eps}^{\beta}.
    \end{equation*}
    Moreover, it holds
    \begin{equation*}
        \|W[m,a,\omega]\|_{X} \leq C_* K \bar{\eps}^{\beta}.
    \end{equation*}    
    If $h$ depends smoothly on $t$ and $(\bar{m},\bar{a},\bar{\omega})$ is continuously differentiable in $t$, then so is $(m,a,\omega)$.
\end{proposition}

We give the proof in \Cref{sec:modulation}. Note that this result kills two birds with one stone: it defines the initial conditions for the curves $m,a,\omega$ and it defines the evolution of the same parameters in the bootstrap argument.

\subsection{The renormalisation group}

Combining this, we point out that we can consider the full problem as a system in $(\eps,a,\omega,W)$, which is given by
\begin{equation}\label{eq:RG-system}
\begin{split}
    \partial_s \log \eps & = - \frac{1-n}{2(2-n)} + \frac{(1-n)e_m + e_{\omega} - 2\eps^2 e_a 
    + \tfrac{1}{2}\eps^{4-2n}}{2(2-n)}, \\
    \partial_s \log a & = \eps^2 e_a - \tfrac{1}{4}\eps^{4-2n}, \\
    \partial_s \log \omega & = e_{\omega}, \\
    \partial_s W &= \Mcal_{\eps} W + \partial_y \Bigl(\chi_0\bigl(F_{\eps} - e_m\Phi_m - e_a\Phi_a - e_{\omega}\Phi_{\omega}\bigr) + \Scal(U)\Bigr) \\
    & \quad - \partial_y^2\bigl((H^n-\mu_{\eps})(\chi_0\partial_y^3\Phi_{\omega} + \partial_y^3 U)\bigr) + \partial_y F_{\loc}.
\end{split}
\end{equation}

We further fix the following initial conditions for the equation: given $(m_0,a_0,\omega_0)$ from \Cref{thm:main-result}, we define $\eps_0$ by \Cref{eq:def-eps}. Applying \Cref{prop:existence-of-parameters} to $(m_0,a_0,\omega_0)$, we obtain the initial values $(m(0),a(0),\omega(0))$, which in turn define $\eps(0)$ via \Cref{eq:def-eps}. We also define $s_0 = s(0) = -\log \frac{m_0}{\omega_0}$, mainly so that $s\approx -\log(T-t)$. We finally note that $\eps(s_0) = \eps_0\bigl(1 + \Ocal(K_0\eps_0^{\beta})\bigr)$.

The modulation errors $(e_m,e_a,e_{\omega})$ are not part of the unknowns of \Cref{eq:RG-system}, but by the orthogonality conditions \Cref{eq:orthogonality-relations} they are functions of $\eps$ and $W$. Were it not for the localisation, this system would be autonomous. It is the flow of a renormalisation group in the sense of \cite{bricmont1994CommunicationsonPureandAppliedMathematics} and its fixed points for $\eps=0$ are precisely the points $(0,a,\omega,0)$, that is, $H=y^2$. The linearisation at the fixed point has the form $\partial_s W = \Mcal_0 W$ and the spectrum of $\Mcal_0$ can be determined from $\Lcal_0$: its only non-negative eigenvalues are $0$ and $\tfrac{1-n}{2-n}$ belonging to $\partial_y \bigl(y^{4-2n} + C_n\bigr) \sim \partial_y\bigl(\Phi_m + \Phi_{\omega}\bigr)$ and $\partial_y y^2 \sim \partial_y \Phi_a$, respectively. We show that the flow of $\Mcal_0$ on a complement of the two eigenfunctions decays with any rate $\gamma < \frac{1}{2-n}$. The two non-negative modes belong to the inner profile and using the orthogonality conditions removes them.

In the language of renormalisation groups, the variables $a$ and $\omega$ are marginal and the variable $\eps$ is irrelevant with rate $\tfrac{1-n}{2(2-n)} = \tfrac{\kappa}{\beta}$ and $W$ is irrelevant with rate $\gamma < \tfrac{1}{2-n}$. Since the equation for $W$ contains a forcing and $\partial_yF_{\eps} \sim \eps^{\beta} \sim e^{-\kappa s}$ with $\kappa < \tfrac{1}{2-n}$, we expect $\|W\|\lesssim \eps^{\beta}$ and so also $e_m,e_a,e_{\omega}\sim \eps^{\beta}$ and integrable in $s$, which make $a$ and $\omega$ converge as $s\to \infty$, and $m= \omega (T-t)$ reaches zero in finite time.

The remainder of this paper makes this idea rigorous. There are several additional problems in applying the standard approaches from continuous renormalisation groups: first, even though $\eps$ is irrelevant, its flow changes the linear operator and $\Mcal_{\eps} - \Mcal_0$ is not small: for $y$ very small, $(y^2+\eps^2)^n$ and $y^{2n}$ are different at leading order. This is why we need a careful analysis in the touchdown region. Second, compared to the earlier applications of the renormalisation group method, our equation is quasilinear with mobility $H^n$, so we replace invariant-manifold theory by energy-based approaches to study the equation for $W$. Third, the modulational parameters can only be controlled using the dissipation of $W$ and we only get time-averaged bounds. Fourth, the variables $(\eps,a,\omega,W)$ describe the film for $|x| \leq \frac{r_0}{16}$ close to the touchdown point only. Since the equation for $W$ contains the mobility $H^n$ up to the cut-off though, we show that $h$ stays close to the parabola $a_0x^2$ for $\ell \ll |x| \leq \tfrac{r_0}{16}$ and remains smooth and positive further out. The reason is that the dynamics of the thin film further out are quasi-static compared to the dynamics of the touchdown: at distance $r$ from the origin the time scale of the equation is $r^{4-2n}/a^n$, while the
remaining time is $\ell^{4-2n}/a^n$.

\subsection{Controlled evolutions}

The heuristics predict that $W$, the modulation errors $(e_m,e_a,e_{\omega})$ and all relevant quantities of \Cref{eq:RG-system} are of size $\eps^{\beta}$. We make this rigorous by a bootstrap argument in the spirit of \cite{collot2019-07MemoirsoftheAMS}: we assume bounds of this size, with certain constants, on a time interval $[s_0,s_1]$ and show that the same bounds then hold with smaller constants. By continuity, they then hold for all times. We point out that due to the quasilinear structure of the equation, we can control the modulation errors and the flux in the touchdown region only in a time-averaged sense.

The modulation errors are determined by the orthogonality relations \Cref{eq:orthogonality-relations}. To find a sufficient bound, it turns out that we have to control
\begin{equation*}
    \int_0^{\infty} (H^n-y^{2n}) \partial_y^2 W \partial_y \psi_j \dd y,
\end{equation*}
that is, a second derivative of $W$. Due to the quasilinear structure, such terms are controlled by the dissipation only, which in turn is only controlled in a time-averaged sense. This motivates to measure the time-averaged modulation error over windows $[\sigma-1,\sigma]$ weighted by $\eps(s)^{-2\beta}$ and to define
\begin{equation}\label{def:modulation-error-norm}
    M(e_m,e_a,e_{\omega};\sigma)^2 = \int_{\sigma-1}^{\sigma}\eps(s)^{-2\beta}|(e_m,e_a,e_{\omega})(s)|^2 \dd s,
\end{equation}
as well as the time-averaged dissipation
\begin{equation}\label{def:dissipation-time-averaged}
    \Dcal(W;\sigma) := \int_{\sigma-1}^{\sigma} \eps(s)^{-2\beta} D_{\eps(s)}(W) \dd s.
\end{equation}

Close to the touchdown, $H^n \sim \eps^{2n} \gg y^{2n}$ and integrals containing $(H^n-y^{2n})\partial_y^2 W$ are not controlled by the dissipation any longer. In order to bound these terms, we can use the equation again. Defining the flux
\begin{equation}\label{eq:def-flux}
    J := H^n\partial_y^2 W + (H^n-\mu_{\eps}) \partial_y^3 \Phi_{\omega},
\end{equation}
in the touchdown region we get $\partial_y^2 J = V - \partial_s W$, where $V$ contains at most first derivatives of $W$. We therefore need a bound for $\partial_s W$ in the touchdown region, which we again get in a time-averaged sense.

To make this precise, we choose a smooth cut-off $\chi$ with $\chi\equiv 1$ for $y\in [0,4]$ and $\chi \equiv 0$ for $y \geq 5$, and then define
\begin{equation}\label{eq:flux-energy}
    E_{\mathrm{flux}}(s) = \frac{1}{2} \int_0^{\infty} \chi^4 \frac{J^2}{H^n} \dd y, \quad J = H^n \partial_y^2 W + (H^n- \mu_{\eps}) \partial_y^3 \Phi_{\omega}.
\end{equation}

We now collect all the terms we need to control in order to prove the main result and call a solution to \Cref{eq:thin-film-equation} \emph{controlled} on $[0,t_1]$ if all these bounds are satisfied.

\begin{definition}\label{def:controlled}
    Let $K_R,K_D,K_M,K_T \geq 1$, $0<\eps_1\leq \tfrac{1}{2}$ and $0<\eta \leq \tfrac{1}{16}$. We call the solution $h$ to \Cref{eq:thin-film-equation} controlled on $[0,t_1]$ if there is a solution $(\eps,a,\omega,W)$ to \Cref{eq:RG-system} and \Cref{eq:orthogonality-relations} on $[s_0,s_1]$, where $s_1=s(t_1)$, such that for all $s,\sigma \in [s_0,s_1]$
    \begin{thmenum}
        \item\thmitemlabel{it:controlled-1} $\|W(s)\|_X \leq K_R\eps(s)^{\beta}$ and $\Dcal(W;\sigma) \leq K_D^2$;
        \item\thmitemlabel{it:controlled-2} $M(e_m,e_a,e_{\omega};\sigma) \leq K_M$;
        \item\thmitemlabel{it:controlled-3} $E_{\mathrm{flux}}(s) \leq K_T^2 \eps(s)^{2\beta}$ and $\int_{\sigma-1}^{\sigma} \eps(s)^{-2\beta}\|\chi^2 \partial_s W\|_{L^2}^2 \dd s \leq K_T^2$;
        \item\thmitemlabel{it:controlled-4} $\eps(s) \leq \eps_1$, $\tfrac{1}{2}a_0 \leq a(s) \leq 2a_0$, $\tfrac{1}{2}\omega_0 \leq \omega(s) \leq 2 \omega_0$;
        \item\thmitemlabel{it:controlled-5} $\big|\tfrac{a}{a_0} - 1\big| \leq \eta$ and the following estimates hold:
        \begin{enumerate}
            \item for every $r$ with $5\ell(s) \leq r \leq \tfrac{r_0}{32}$ it holds
            \begin{equation}\label{eq:bound-on-annuli}
                \sum_{k=0}^{4} r^{k-\frac{5}{2}} \|\partial_x^k(h-a_0x^2)\|_{L^2(r,2r)} \leq \frac{a_0}{C_S}\eta;
            \end{equation}
            \item for $|x|\geq \tfrac{r_0}{32}$ it holds $h(t(s),x)\geq \tfrac{1}{2}c_E$ and $|\partial_x^k h(t(s),x)|\leq 2 C_E$ for $0\leq k \leq 4$.
        \end{enumerate}
    \end{thmenum}
\end{definition}

We will interchangeably write that a solution is controlled on $[0,t_1]$ or on $[s_0,s_1]$ and mean the same thing.

\begin{remark}\label{rem:control-to-parabola}
    We point out that \Cref{eq:bound-on-annuli} is invariant under the scaling $x \mapsto rx$ and $h \mapsto r^2h$: with $f(\xi) = \tfrac{h(r\xi) - a_0(r\xi)^2}{a_0r^2}$, it reads
    \begin{equation*}
        \sum_{k=0}^{4} \|\partial_{\xi}^kf\|_{L^2(1,2)} \leq \frac{\eta}{C_S}
    \end{equation*}
    and with $C_S\geq 1$ being the constant such that
    \begin{equation*}
        \sup_{\xi \in [1,2]} |\partial_{\xi}^j f| \leq C_S \sum_{k=0}^{4} \|\partial_{\xi}^kf\|_{L^2(1,2)}, \quad 0 \leq j \leq 3,
    \end{equation*}
    we obtain $|h(x) - a_0x^2| \leq \eta a_0r^2$ for $r < x < 2r$. But then, this implies that
    \begin{equation*}
        |h(x) - a_0x^2| \leq \eta a_0x^2 \quad \text{for } 5 \ell(s) \leq |x| \leq \frac{r_0}{16}.
    \end{equation*}
\end{remark}

Before we can get to the bootstrap argument, we collect a few immediate consequences of \Cref{def:controlled}.

In the following, we will write $o_{\eps}$ for a quantity that may depend on $K_R, K_D,K_M,K_T,r_0,c_0,K_{\mathrm{ext}}$, but, once these are fixed, tends to zero as $\eps_1 \to 0$ and $m_0 \to 0$.

Furthermore, we will always assume that $\eps_1$ is so small that
\begin{equation*}
    40 \ell(s) \leq \frac{r_0}{32}.
\end{equation*}

Next, we show that for a controlled solution, $h$ is very close to the parabola $m+ax^2$ in $0 \leq y \leq \tfrac{r_0}{16\ell}$.

\begin{lemma}\label{lem:control-estimates-profile}
    Let the solution be controlled on $[s_0,s_1]$. Then for $s\in [s_0,s_1]$, it holds
    \begin{thmenum}
        \item $|U(s,0)| \leq CK_R\eps^{\beta}$ and $|U(s,y)-U(s,0)| \leq CK_R\eps^{\beta}y^{1/2} (1+|y|^2)^{b/2}$ for any $y\geq 0$.
        \item For $0\leq y \leq 5$,
        \begin{equation*}
            \Big|\frac{h}{m+ax^2} - 1\Big| = \Big|\frac{H}{y^2 + \eps^2}-1\Big| \leq 3 \eta + \eps^2.
        \end{equation*}
        \item For $5 \leq y \leq \tfrac{r_0}{16\ell}$,
        \begin{equation*}
            \Big|\frac{h}{m+ax^2} - 1\Big| = \Big|\frac{H}{y^2+ \eps^2}-1\Big| \leq 3 \eta + \eps^2.
        \end{equation*}
    \end{thmenum}
    Choosing $\eps_1$ small enough so that $  C(K_R\eps_1^{\beta} + \eps_1^2) < \frac{1}{2}$, it holds for $0\leq y \leq \frac{r_0}{16\ell}$
    \begin{equation*}
        \frac{1}{2}\mu_{\eps} \leq H^n \leq 2 \mu_{\eps}.
    \end{equation*}
\end{lemma}

\begin{proof}
    By \Cref{eq:U-at-y-0}, we may estimate
    \begin{equation*}
        |U(s,0)| = \Big|\frac{1}{\langle 1,\psi_m\rangle} \int_0^{\infty} W(s,y) \Theta_m(y) \dd y \Big| \leq \frac{\|\Theta_m/\rho\|_{X}}{|\langle 1, \psi_m \rangle|} \|W(s)\|_{X} \leq CK\eps(s)^{\beta},
    \end{equation*}
    where $\Theta_m/\rho \in X$ by \Cref{sec:linear-adjoint}. For the difference, we estimate
    \begin{equation*}
        |U(s,y) - U(s,0)| = \Big| \int_{0}^{y} W(s,y') \dd y' \Big| \leq \|W(s)\|_{X} \Bigl(\int_{0}^{y} \rho^{-1} \dd y'\Bigr)^{1/2} \leq CK\eps(s)^{\beta}y^{1/2}(1+|y|^2)^{b/2},
    \end{equation*}
    by the definition of the weight $\rho$.

    Since $\chi_0 \equiv 1$ on $0\leq y \leq 5$, we have
    \begin{equation*}
        \frac{H}{y^2+\eps^2} - 1 = \frac{\eps^2 \Phi_{\omega} + \eps^2 U}{y^2+\eps^2}
    \end{equation*}.
    Since $\Phi_{\omega} \leq y^{4-2n}/C_n$, which follows from \Cref{eq:def-corrector} by integrating three times, the first term can be estimated as
    \begin{equation*}
        \frac{\eps^2 \Phi_{\omega}}{y^2+\eps^2} \leq \frac{\eps^2}{C_n} y^{2-2n} \leq C \eps^2.
    \end{equation*}
    For the remainder, we use that by the first inequality $|U(s,y)| \leq CK_R \eps(s)^{\beta}$ for $y\leq 5$, so that
    \begin{equation*}
        \frac{\eps^2 |U|}{y^2+\eps^2} \leq |U(s,y)| \leq CK_R\eps(s)^{\beta}.
    \end{equation*}

    For $y\geq 5$, this bound for $U$ grows like $y^{b+1/2}$, so we instead compare $h$ with the parabola $a_0x^2$ for $5 \ell \leq x \leq \tfrac{r_0}{16}$. There, we have
    \begin{equation*}
        \frac{h}{m + ax^2} - 1 = \frac{h -a_0x^2}{m+ax^2} + \frac{(a_0-a)x^2}{m+ax^2} - \frac{m}{m+ax^2}.
    \end{equation*}
    Recall from \Cref{rem:control-to-parabola} that $|h(x)-a_0x^2| \leq \eta a_0x^2$ for $5\ell \leq x \leq \tfrac{r_0}{16}$. Further, $|a_0-a|\leq \eta a_0$ holds by \Cref{def:controlled}. Finally, 
    \begin{equation*}
        \frac{m}{m+ax^2} = \frac{\eps^2}{\eps^2 + y^2} \leq \frac{\eps^2}{25}.
    \end{equation*}
    Together, this implies
    \begin{equation*}
        \Big|\frac{h}{m+ax^2} - 1\Big| = \Big|\frac{H}{y^2+ \eps^2}-1\Big| \leq 3 \eta + \eps^2.
    \end{equation*}

    The final bound follows from
    \begin{equation*}
        \Big|\frac{H^n}{\mu_{\eps}}-1\Big| \leq \Big|\frac{H}{y^2 + \eps^2}-1\Big|,
    \end{equation*}
    which holds true since $0<n<1$. This completes the proof.
\end{proof}

\begin{corollary}\label{cor:control-estimates-modulation}
    Let the solution be controlled on $[s_0,s_1]$. Then for $s_0 \leq s \leq s' \leq s_1$:
    \begin{thmenum}
        \item\thmitemlabel{it:cor-eps-decay} $\eps$ decays exponentially, i.e.,
        \begin{equation*}
            \eps(s') \leq 2 e^{-\frac{1-n}{2(2-n)}(s'-s)}\eps(s);
        \end{equation*}
    \item\thmitemlabel{it:cor-mod-error} the modulation errors are integrable
    \begin{equation*}
        \int_s^{s'} |(e_m,e_a,e_{\omega})(\sigma)| \dd \sigma \leq CK_M\eps(s)^{\beta}, \qquad \int_{s}^{s'} \eps(\sigma)^{4-2n} \dd \sigma \leq C \eps(s)^{4-2n};
    \end{equation*}
    \item\thmitemlabel{it:cor-parameters} the parameters are controlled in the sense that
    \begin{equation*}
       \Big|\log \frac{\eps(s')}{\eps(s)} + \frac{\kappa}{\beta}(s'-s)\Big| + \Big|\frac{\omega(s')}{\omega(s)} - 1\Big| + \Big|\frac{a(s')}{a(s)} - 1\Big| = o_{\eps}.
    \end{equation*}
    \end{thmenum}
\end{corollary}

\begin{proof}
    Let $\tau = m/\omega$. Then, by definition of $\eps$, we have
    \begin{equation}\label{eq:def-eps-2(2-n)}
        \eps(s)^{2(2-n)} = \frac{\omega(s)^{2-n}\tau(s)^{1-n}}{a(s)^2}.
    \end{equation}
    By \Cref{def:controlled} and Cauchy–Schwarz, we obtain
    \begin{equation*}
        \int_{\sigma-1}^{\sigma} |(e_m,e_a,e_{\omega})| \dd r \leq K_M \sup_{\sigma-1\leq s \leq \sigma}\eps(s)^{\beta} \leq K_M \eps_1^{\beta}.
    \end{equation*}
    Now, since $\partial_s \log \tau = -1 + e_m - e_{\omega}$ by \Cref{eq:RG-system}, we may use the time-averaged bound of the modulation error to estimate
    \begin{equation*}
        \log \frac{\tau(s')}{\tau(s)} \leq -(s'-s) + (s'-s + 1)K_M \eps_1^{\beta} \leq -\frac{1}{2}(s'-s) + 1.
    \end{equation*}
    Since by \Cref{def:controlled}, both $a$ and $\omega$ are bounded above and below, we get by \Cref{eq:def-eps-2(2-n)}
    \begin{equation*}
        \eps(s') \leq C e^{-\frac{1-n}{2(2-n)}(s'-s)} \eps(s).
    \end{equation*}
    With this estimate, we can improve the bounds for modulation errors and obtain the estimates in \iref{it:cor-mod-error}.

    Finally, note that
    \begin{equation*}
    \begin{split}
        \log \frac{\omega(s')}{\omega(s)} & = \int_{s}^{s'}e_{\omega}(\sigma) \dd \sigma, \qquad \log \frac{a(s')}{a(s)} = \int_{s}^{s'} \eps(\sigma)^2 e_a(\sigma) - \frac{1}{4} \eps(\sigma)^{4-2n} \dd \sigma, \\
        \log \frac{\tau(s')}{\tau(s)} +(s'-s) & = \int_{s}^{s'} (e_m(\sigma) - e_{\omega}(\sigma)) \dd \sigma,
    \end{split}
    \end{equation*}
    and the integrals on the right-hand-side are all $o_{\eps}$. Since $2(2-n)\log \eps(s) = (2-n)\log\omega + (1-n)\log \tau - 2 \log a$, these estimates also allow to obtain the corresponding estimate for $\log \tfrac{\eps(s')}{\eps(s)}+ \tfrac{\kappa}{\beta}(s-s')$ and also obtain \iref{it:cor-eps-decay}. This completes the proof.
\end{proof}

\subsection{The bootstrap argument}

With this, we can state the bootstrap result.

\begin{proposition}\label{prop:bootstrap}
    Let $a_0,\omega_0 > 0$ and $K_0\geq 1$. There are $K_R,K_D,K_M,K_T\geq 1$, $r_1>0$ and for every $0< r_0 \leq r_1$, $c_0 > 0$, $K_{\mathrm{ext}} \geq 1$ there are numbers $0< \eta \leq \tfrac{1}{16}$, $0<\eps_1 \leq \tfrac{1}{2}$ and $m_1 >0$ such that the following holds. Let $h_0$ satisfy \iref{it:ass-1}, \iref{it:ass-2} and \iref{it:ass-3} and let $h$ be the solution to \Cref{eq:thin-film-equation} with initial value $h_0$ and $T\leq \infty$ its maximal time of existence. Then there are continuously differentiable functions $m,a,\omega \colon [0,T) \to (0,\infty)$ such that \Cref{eq:orthogonality-relations} hold at every time, and
    \begin{equation}\label{eq:condition-initial-cond-parameters}
        \Big|\frac{m(0)}{m_0} - 1\Big| + \Big|\frac{\omega(0)}{\omega_0} - 1\Big| + \eps_0^{-2} \Big|\frac{a(0)}{a_0} - 1\Big| \leq C K_0 \eps_0^{\beta},
    \end{equation}
    where $\eps_0$ is given by \Cref{eq:def-eps} for $m_0$, $a_0$, and $\ell_0$. Moreover, with
    \begin{equation*}
        s(t) = s_0 + \int_0^{t} \frac{\omega(t')}{m(t')} \dd t', \quad S = \lim_{t\to T} s(t) \in (s_0,\infty],
    \end{equation*}
    the solution is controlled on $[s_0,s_1]$ for every $s_1 < S$.
\end{proposition}

In order to prove this proposition, we will show that the flow of the renormalisation group improves the constants so that we can bootstrap. We point out that in one regard our situation is simpler than the one in \cite{collot2019-07MemoirsoftheAMS,merle2020-01IntMathResNotices}, as all unstable modes of the dynamics are controlled by the modulation equations. The improvement of the constants is the statement of the following four main propositions. Together with the proof of \Cref{prop:existence-of-parameters}, the proof of these propositions is the content of the subsequent sections.

Throughout, we fix a rate $\gamma$ with $\kappa < \gamma < \frac{1}{2-n}$ and denote by $\eta_1$ a threshold for $\eta$ depending only on $n$ and the weight $\rho$. We point out that the constants $C_M$, $C_T$, $C_{\gamma}$, $C_R$, and $C_{\eta}$ all depend only on $n$, $a_0$, $\omega_0$, $K_0$, $\gamma$ and $\rho$. The constant $C_D$ additionally depends on $K_M$.

\begin{proposition}\label{prop:modulation}
    There is a constant $C_M>0$ such that for every solution which is controlled on $[s_0,s_1]$ and every $\sigma \in [s_0,s_1]$ it holds
    \begin{equation*}
        M(e_m,e_a,e_{\omega};\sigma) \leq C_M\bigl(1+\eta\Dcal(W;\sigma)^{1/2}\bigr) + o_{\eps}.
    \end{equation*}
\end{proposition}

\begin{proposition}\label{prop:remainder}
    There are constants $C_{\gamma}\geq 1$ and $C_R$ and a constant $C_D = C_D(K_M)$ such that for every solution which is controlled on $[s_0,s_1]$ with $\eta \leq \eta_1$ and $s,\sigma \in [s_0,s_1]$ it holds
     \begin{equation}\label{eq:remainder-decay-bound}
         \frac{\|W(s)\|_X}{\eps(s)^{\beta}} \leq C_{\gamma} e^{-(\gamma-\kappa)(s-s_0)}\frac{\|W(s_0)\|_X}{\eps(s_0)^{\beta}} + C_R(1+K_M + \eta K_D)  + o_{\eps},
     \end{equation}
     and furthermore
     \begin{equation}\label{eq:remainder-dissipation-bound}
         \Dcal(W;\sigma) \leq \frac{1}{2} C_D\bigl(1 + \sup_{\sigma-1\leq s \leq \sigma} \eps(s)^{-2\beta}\|W(s)\|_X^2\bigr) + o_{\eps}.
     \end{equation}
\end{proposition}

\begin{proposition}\label{prop:time-regularity}
    There is a constant $C_T\geq 1$ such that for every solution which is controlled on $[s_0,s_1]$ with $E_{\mathrm{flux}}(s_0) \leq K_T^2\eps(s_0)^{2\beta}$ and every $\sigma \in [s_0,s_1]$ it holds
    \begin{equation*}
        \sup_{s\in [\sigma-1,\sigma]\cap [s_0,s_1]} \frac{1}{\eps(s)^{2\beta}}E_{\mathrm{flux}}(s)  + \int_{\sigma-1}^{\sigma} \eps(s)^{-2\beta} \|\chi^2\partial_sW\|^2_{L^2} \dd s \leq C_T\bigl(K_R^2 + K_D^2 + K_M^2 + 1\bigr) + o_{\eps}.
    \end{equation*} 
\end{proposition}

\begin{proposition}\label{prop:exterior-region}
    Let the initial data satisfy \iref{it:ass-1}, \iref{it:ass-2} and $K_0r_0^2 \leq \tfrac{1}{4}a_0$. Then there are constants $c_{E},C_{E} > 0$, which depend only on $n$, $a_0$, $\omega_0$, $K_0$, $r_0$, $c_0$ and $K_{\mathrm{ext}}$, and a constant $C_{\eta}$ such that for every solution which is controlled on $[s_0,s_1]$ with $\eta \leq \eta_1$ and every $s\in [s_0,s_1]$ the following holds:
    \begin{thmenum}
        \item\thmitemlabel{it:exterior-region-1} $h(t(s),x)\geq \tfrac{1}{2}c_0$ for $|x| \geq \tfrac{r_0}{2}$ and $h\geq c_{E}$ and $|\partial_x^k h(t(s),x)| \leq C_{E}$ for $0\leq k \leq 4$ and $|x| \geq \frac{r_0}{32}$;
        \item\thmitemlabel{it:exterior-region-2} for every $r$ with $5\ell(s) \leq r \leq \frac{r_0}{32}$ it holds
        \begin{equation}\label{eq:annuli-bound-prop}
            \sum_{k=0}^{4}r^{k-\frac{5}{2}}\|\partial_x^k(h-a_0x^2)\|_{L^2(r,2r)} \leq \frac{a_0}{C_S} \bigl(C_{\eta}(r_0^{2-2n} + K_0r_0^2) + o_{\eps}\bigr).
        \end{equation}
    \end{thmenum}
\end{proposition}

\begin{proof}[Proof of \Cref{prop:bootstrap}]
    We first need to show that the solution is controlled at the initial time. By \iref{it:ass-1}, the remainder $R_0(x) = h_0(x) - m_0 - a_0x^2 - \Psi(x;m_0,a_0,\omega_0)$ satisfies $|\partial_x^k R_0| \leq K_0|x|^{4-k}$ for $|x| \leq r_0$ and $0\leq k \leq 4$. In the variable $y = x/\ell_0$ this reads
    \begin{equation*}
        |\partial_y^k U_0| \leq K_0 \frac{\ell_0^4}{m_0} y^{4-k} = K_0 a_0^{\frac{2n}{1-n}}\omega_0^{-\frac{1}{1-n}} \eps_0^{\frac{2n}{1-n}}y^{4-k} \leq K_0 a_0^{\frac{2n}{1-n}}\omega_0^{-\frac{1}{1-n}} \eps_0^{\beta}y^{4-k}.
    \end{equation*}
    Since $y^3\in X$, we obtain that
    \begin{equation*}
        \|W_0\|_{X} + |U(0)| \leq C K_0 \eps_0^{\beta}.
    \end{equation*}
    With this split, $(m_0,a_0,\omega_0)$ and $U_0$ might not satisfy the orthogonality relations. However, we may apply \Cref{prop:existence-of-parameters} with $(\bar{m},\bar{a},\bar{\omega}) = (m_0,a_0,\omega_0)$ and $K=CK_0$ to obtain the parameters $(m(0),a(0),\omega(0))$, which satisfy \Cref{eq:condition-initial-cond-parameters}, and the corresponding $U(s_0)$ that satisfies \Cref{eq:orthogonality-relations}. Furthermore, \Cref{prop:existence-of-parameters} also guarantees that $\|W(s_0)\|_X \leq CK_0\eps_0^{\beta}$. Moreover, since $\eps(s_0)/\eps_0 = 1 + \Ocal(\eps_0^{\beta})$, we may replace $\eps_0$ by $\eps(s_0)$ and obtain
    \begin{equation*}
        \|W(s_0)\|_X \leq C_{\mathrm{in}}K_0 \eps(s_0)^{\beta}.
    \end{equation*}
    We also need to estimate $E_{\mathrm{flux}}(s_0)$. For this, let $y\leq 5$. Since
    \begin{equation*}
        J(y) = \frac{\ell(t)^3}{m(t)}\bigl(H^n \partial_xh - \mu_{\eps}\partial_x^3\Psi\bigr)(\ell y) = \frac{h^n(\ell y)\partial_x^3h(\ell y) - \omega\ell y}{\omega \ell},
    \end{equation*}
    $h_0 = m_0 + a_0x^2 + \Psi(\cdot;m_0,a_0,\omega_0) + R_0$ and by \Cref{eq:def-corrector}, we have
    \begin{equation*}
         \omega(0)\ell(s_0) J(y) = \omega_0 x \biggl( \Bigl(\frac{h_0}{m_0 +a_0x^2}\Bigr)^n - 1\biggr) + (\omega_0-\omega(0))x + h_0^n\partial_x^3 R_0.
    \end{equation*}
    The second term is estimated by $|\omega(0) - \omega_0|\leq CK_0\eps(s_0)^{\beta}$. 
    For the other terms, let $0\leq x \leq 5\ell$; then $0\leq \Psi(x;m_0,a_0,\omega_0) \leq \tfrac{\omega_0}{C_n a_0^n} x^{4-2n}$, $|R_0| \leq K_0 x^4$ and $m_0 > 0$ combine to
    \begin{equation*}
        \Big| \bigl(\frac{h_0}{m_0 +a_0x^2}\bigr)^n - 1 \Big| \leq \Big| \frac{h_0}{m_0+a_0x^2} - 1 \Big| \leq C \bigl(\ell(s_0)^{2-2n} + K_0 \ell(s_0)^2\bigr) \leq CK_0\eps(s_0)^2.
    \end{equation*}
    This controls the first term, and, choosing $\eps_1$ smaller if necessary so that the right-hand side is less than $\tfrac{1}{4}$, we also obtain $\frac{3}{4}(m_0+a_0x^2) \leq h_0 \leq 2(m_0+a_0x^2)$. Then the third term can be estimated via $h_0^n \leq 2(m_0+a_0x^2)^n \leq C\ell^{2n} \leq C \eps^{2n/(1-n)}$ and $|\partial_x^3 R_0|\leq K_0x$. Since $\beta \leq \min \{2,\tfrac{2n}{1-n}\}$, this gives
    \begin{equation*}
        |J(s_0,y)| \leq CK_0\eps(s_0)^{\beta}y, \quad \text{for } 0 \leq y \leq 5.
    \end{equation*}
    Moreover, we get
    \begin{equation*}
        \frac{H_0}{y^2+\eps^2} = \frac{h_0}{m(0) + a(0)x^2} \geq \frac{3}{4} \frac{m_0+a_0x^2}{m(0) + a(0)x^2} \geq \frac{1}{2},
    \end{equation*}
    which implies $H_0^{-n/2} \leq Cy^{-n}$ and thus
    \begin{equation*}
        E_{\mathrm{flux}}(s_0) = \frac{1}{2}\int_0^{\infty} \chi^4(y) \frac{J^2(s_0,y)}{H_0^n(y)} \dd y \leq C^2K_0^2\eps(s_0)^{2\beta} \int_0^{\infty}\chi^4(y)y^{2-2n} \dd y \leq C_{\mathrm{in}}K_0^2\eps(s_0)^{2\beta}.
    \end{equation*}
    Finally, for the exterior region, we have $h_0 - a_0x^2 = m_0 + \Psi(\cdot;m_0,a_0,\omega_0) + R_0$ with $m_0 = a_0\eps_0^2 \ell_0^2 \leq \tfrac{a_0}{25} \eps_0^2 r_0^2$ for $r_0 \geq 5 \ell_0$ and $0\leq \Psi(x;m_0,a_0,\omega_0)\leq C x^{4-2n}$ and $|\partial_x^kR_0(x)|\leq K_0x^{4-k}$. This implies the bound \Cref{eq:annuli-bound-prop}. Furthermore, by \iref{it:ass-2}, we also obtain $0 < c_{E}\leq h_0$ and $|\partial_x^k h_0|\leq C_{E}$, $0\leq k \leq 4$, for $|x|\geq \frac{r_0}{32}$.

    Next, we show that a controlled solution satisfies all conditions of \Cref{def:controlled} with better constants, provided the constants are chosen suitably. For this, let the solution be controlled on $[s_0,s_1]$ and assume for the moment that
    \begin{equation*}
        K_R \geq C_{\mathrm{in}} K_0, \qquad \eta \leq \eta_1,\qquad K_0r_0^2 \leq \frac{1}{4}a_0,
    \end{equation*}
    so that we can apply \Cref{prop:time-regularity,prop:remainder,prop:exterior-region} and for all $s,\sigma \in [s_0,s_1]$ we obtain the bounds
    \begin{equation}\label{eq:improving-inequalities}
    \begin{split}
        M(e_m,e_a,e_{\omega};\sigma) & \leq C_M(1+\eta K_D) + o_{\eps}, \\
        \frac{\|W(s)\|_X}{\eps(s)^{\beta}} & \leq C_{\gamma}C_{\mathrm{in}} K_0 + C_R(1+K_M+\eta K_D) + o_{\eps}, \\
        \Dcal(W;\sigma) & \leq \frac{1}{2}C_D(1+K_R^2) + o_{\eps}, \\
        \frac{E_{\mathrm{flux}}(s)}{\eps(s)^{2\beta}} + \int_{\sigma-1}^{\sigma} \eps(s)^{-2\beta} \|\chi^2\partial_sW\|^2_{L^2} \dd s & \leq C_T\bigl(K_R^2 + K_D^2 + K_M^2 + 1\bigr) + o_{\eps}.
    \end{split}
    \end{equation}
    By \Cref{prop:exterior-region} we also obtain \Cref{eq:annuli-bound-prop} and $h\geq c_{E}$ and $|\partial_x^k h(t(s),x)| \leq C_{E}$ for $0\leq k \leq 4$ and $|x| \geq \frac{r_0}{32}$. Finally, by \Cref{cor:control-estimates-modulation} and \Cref{eq:condition-initial-cond-parameters}, we obtain
    \begin{equation*}
        \eps(s) \leq 2 \eps(s_0), \qquad \Big|\frac{a(s)}{a_0} - 1\Big| + \Big|\frac{\omega(s)}{\omega_0} - 1\Big| = o_{\eps}.
    \end{equation*}

    We now choose the constants in such a way that each of these right-hand sides is smaller than the constant in \Cref{def:controlled}. We point out that this follows since the system of inequalities is triangular, so we can choose the constants one after another.

    We begin with $\eta$: since \Cref{eq:annuli-bound-prop} does not depend on any of the constants of \Cref{def:controlled}, we may define
    \begin{equation*}
        \eta := 2 C_{\eta} \bigl(r_0^{2-2n} + K_0r_0^2\bigr) \leq \frac{1}{16},
    \end{equation*}
    provided $r_0>0$ is chosen small enough. 
    
    Next, we choose $K_M$ by $\Cref{eq:improving-inequalities}_1$: set $K_M := 4C_M$ and require $\eta K_D \leq 1$. Then, from $\Cref{eq:improving-inequalities}_2$ we may set
    \begin{equation*}
        K_R := 4\bigl(C_{\gamma} C_{\mathrm{in}} K_0 + C_R(1+K_M)\bigr)
    \end{equation*}
    and since this implies $C_R\leq \tfrac{1}{8}K_R$, we have $C_R\eta K_D \leq \tfrac{1}{8}K_R$ as well once we obtain $\eta K_D \leq 1$.

    Fourth, the right-hand side of $\Cref{eq:improving-inequalities}_3$ now allows us to set
    \begin{equation*}
        K_D^2 := C_D\bigl(1+K_R^2\bigr).
    \end{equation*}

    Fifth, by $\Cref{eq:improving-inequalities}_4$, we may set
    \begin{equation*}
        K_T^2 := 4C_T\bigl(K_R^2 + K_D^2 + K_M^2 +1\bigr).
    \end{equation*}
    Having set all the constants, we now finally choose $r_1$ so small that for all $0 < r_0 \leq r_1$, we obtain
    \begin{equation*}
        \eta \leq \min\bigg\{\frac{1}{16},\eta_1\bigg\}, \qquad \eta K_D \leq 1,\qquad K_0r_0^2 \leq \frac{1}{4}a_0.
    \end{equation*}

    Finally, for given $r_0$, $c_0$, and $K_{\mathrm{ext}}$, we choose $\eps_1$ and then $m_1$ so small that every $o_{\eps}$-term above is at most an eighth of the constant that it is compared with.

    With these choices, the above inequalities improve the conditions of \Cref{def:controlled}. Indeed, for all $s,\sigma \in [s_0,s_1]$, we obtain
    \begin{equation}\label{eq:improved-inequalities}
    \begin{alignedat}{3}
        M(e_m,e_a,e_{\omega};\sigma)
            &\leq \frac{3}{4} K_M, \qquad
        &\frac{\|W(s)\|_X}{\eps(s)^{\beta}}
            &\leq \frac{1}{2}K_R, \qquad
        &\Dcal(W;\sigma)
            &\leq \frac{3}{4}K_D^2, \\[2pt]
        \frac{E_{\mathrm{flux}}(s)}{\eps(s)^{2\beta}}
            + \int_{\sigma-1}^{\sigma} \eps(s)^{-2\beta}
              \|\chi^2\partial_sW\|^2_{L^2} \dd s
            &\leq \frac{1}{2}K_T^2, \qquad
        &\eps(s)
            &\leq \frac{1}{2}\eps_1, \qquad
        &\frac{3}{4}a_0
            &\leq a(s) \leq \frac{5}{4}a_0, \\[2pt]
        \frac{3}{4}\omega_0
            &\leq \omega(s) \leq \frac{5}{4}\omega_0.
    \end{alignedat}
    \end{equation}
    and \Cref{it:controlled-5} holds with $\frac{3}{4}\eta$, $c_{E}$, and $C_{E}$ instead of $\eta$, $\tfrac{1}{2}c_E$, and $2C_E$. 

    It remains to show that the solution $h$ is controlled as long as it exists. By \Cref{prop:existence-of-parameters}, the parameters are continuously differentiable as long as $h$ exists. So, $(\eps,a,\omega,W)$ is continuous in $s$. In particular, since we improved the constants, all pointwise and integral bounds of \Cref{def:controlled} are satisfied on a short interval $[0,t_1]$ with $t_1>0$.

    Now let $t_* \in (0,T]$ be the supremum over all $t_1 < T$ such that the parameters exist on $[0,t_1]$ and the solution is controlled on $[0,t_1]$ and let $s_* = \lim_{t\to t_*}s(t)\leq \infty$. Then the improved inequalities \Cref{eq:improved-inequalities} hold on $[s_0,s_*)$. Now assume for contradiction that $t_* < T$. Then $h$ is smooth and positive on $[0,t_*]\times \Tbb$. Then $s_*<\infty$ as $s_*=+ \infty$ and $\partial_s \log m = -1 + e_m$ would imply $m \to 0$ and thus $h(t,0) = m(1+U(s,0)) \to 0$ as $t\to t_*$ by \Cref{lem:control-estimates-profile}, which contradicts $t_* < T$. But then the limits $s\to s_*$ of $m(s)$, $a(s)$, and $\omega(s)$ exist and are positive and \Cref{eq:improved-inequalities} hold at $t_*$. Restarting the equation and by the same argument as for the initial condition at the beginning of the proof, we can control the solution up to some $t_1 > t_*$, which contradicts the definition of $t_*$. Therefore $t_*=T$ and $s_* = S$, which completes the proof.
\end{proof}

\section{Linear estimates near the renormalisation group fixed point}\label{sec:RG-linear}

The fixed points of the renormalisation group flow have $\eps = 0$ and $W=0$, and the linearisation at the fixed points is $\partial_s W = \Mcal_0 W$. This section develops the linear theory for this equation in the weighted space $X$. We will show that the flow on the complement of the two eigenfunctions belonging to $\partial_y(\Phi_m + \Phi_{\omega})$ and $\partial_y\Phi_a$ decays. Due to the quasilinear degenerate nature of the equation, there is a second major problem we have to overcome: a perturbation of the flow variables changes the mobility. For example, $\Mcal_{\eps} - \Mcal_0$ is not a compact perturbation. However, we prove a weak Duhamel formula which allows us to treat a perturbation of the mobility as a forcing of the flow of $\Mcal_0$, see \Cref{prop:weak-Duhamel}.

We recall the main definitions: for $0<n<1$ let
\begin{equation*}
    \Mcal_{\eps}W = \biggl(1-\frac{1}{4-2n}\biggr) W - \frac{1}{4-2n} y \partial_y W - \partial_y^2\bigl(\mu_{\eps} \partial_y^2 W\bigr), \qquad \mu_{\eps}(y) = (y^2 + \eps^2)^n
\end{equation*}
on odd functions $W\in L^2\bigl((0,\infty);\rho \dd y\bigr)$ with compact support, where $\rho$ is the weight defined in \Cref{sec:remainder-equation}. For $\eps = 0$ note however that $\Mcal_0$ is an unbounded operator on $X$, even for compactly supported functions, due to the degenerate point at zero. For example, $\Mcal_0y^3 \sim y^{2n-1}$ which is square integrable only if $n>\tfrac{1}{4}$.

However, we are only interested in the flow of $\Mcal_0$ on $X$ and this we can define. Note that in the original variables $(t,x)$, we have $\partial_t w = -Aw$ for $Aw=\partial_x^2(x^{2n}\partial_x^2w)$, which is a positive and self-adjoint operator on $L^2\bigl((0,\infty)\bigr)$ and induces the semigroup $e^{-tA}$. We can then extend this semigroup to $X$ via a weighted energy estimate for the flow and density of $D(A)$ in $X$. The semigroup for $\Mcal_0$ can then be constructed by transforming to the self-similar variables.

\subsection{Weighted estimates}

We collect a few estimates in weighted spaces that we will use later. We call $\nu\in C^2\bigl([0,\infty)\bigr)$ an admissible weight with constant $C_{\nu}$ if $\nu > 0$, $\nu \equiv 1$ on $[0,R_{\rho}]$ and $|\nu'| \leq C_{\nu}\nu/y$, $|\nu''| \leq C_{\nu} \nu/y^2$. In particular, $\rho$ and $\rho^{-1}$ are both admissible weights.

Recall that we denote the formal dissipation of the flow of $\Mcal_{\eps}$ by
\begin{equation*}
    D_{\eps}(W) := \int_0^{\infty} (y^2+\eps^2)^n |\partial_y^2 W|^2 \rho \dd y.
\end{equation*}
The following lemma makes this rigorous.

\begin{lemma}\label{lem:weight-estimate}
    Let $\nu$ be an admissible weight and $\eps \in [0,1]$ and let $w$ and $\partial_y w$ be locally absolutely continuous on $(0,\infty)$ such that
    \begin{equation*}
        \int_0^{\infty} \bigl(|w|^2 + \mu_{\eps} |\partial_y^2 w|^2\bigr) \nu \dd y < \infty.
    \end{equation*}
    Then
    \begin{equation}\label{eq:weight-estimate-1}
        \int_0^{\infty} \mu_{\eps} \partial_y^2 w \partial_y^2(\nu w) \dd y \geq \frac{1}{2} \int_0^{\infty} \mu_{\eps} |\partial_y^2 w|^2 \nu \dd y - C \int_{R_{\rho}/2}^{\infty} y^{2n-4} |w|^2 \nu \dd y
    \end{equation}
    and for every $\delta > 0$, it holds
    \begin{equation}\label{eq:weight-estimate-2}
        \int_{R_{\rho}/2}^{\infty} y^{2n-2} |\partial_yw|^2 \nu \dd y \leq \delta \int_{R_{\rho}/2}^{\infty} y^{2n} |\partial_y^2w|^2 \nu \dd y + C_{\delta} \int_{R_{\rho}/2}^{\infty} y^{2n-4} |w|^2 \nu \dd y.
    \end{equation}
\end{lemma}

\begin{proof}
    We first prove \Cref{eq:weight-estimate-2}. For this, let $\bar{\chi}$ be a cut-off that vanishes on $[0,R_{\rho}/2] \cup [2R,\infty)$ and satisfies $\bar{\chi} \equiv 1$ on $[R_{\rho},R]$ and $|\bar{\chi}'|\leq C/y$ with $C$ independent of $R$. Integrating the left-hand side by parts gives
    \begin{equation*}
        \int_{0}^{\infty} \bar{\chi}^2 y^{2n-2} |\partial_y w|^2 \nu \dd y = - \int_{0}^{\infty} \bar{\chi}^2 y^{2n-2} w \partial_y^2 w \nu \dd y - \int \partial_y(\bar{\chi}^2 y^{2n-2}\nu) w \partial_y \dd y.
    \end{equation*}
    Applying Young's inequality to both terms, we obtain
    \begin{equation*}
    \begin{split}
        \Big|\int_{0}^{\infty} \bar{\chi}^2 y^{2n-2} w \partial_y^2 w \nu \dd y \Big| & \leq \frac{\delta}{2} \int_0^{\infty} \bar{\chi}^2 y^{2n} |\partial_y^2w|^2 \nu \dd y + \frac{1}{2\delta} \int_0^{\infty} \bar{\chi}^2 y^{2n-4}|w|^2 \nu \dd y, \\
        \Big|\int \partial_y(\bar{\chi}^2 y^{2n-2}\nu) w \partial_y w \dd y \Big| & \leq \frac{1}{2} \int_0^{\infty}\bar{\chi}^2 y^{2n-2} |\partial_y w|^2 \nu \dd y + C \int_{R_{\rho}/2}^{2R} y^{2n-4} |w|^2 \nu \dd y,
    \end{split}
    \end{equation*}
    where the last inequality follows from $|\partial_y(\bar{\chi}^2 y^{2n-2}\nu)| \leq C\bar{\chi}\nu y^{2n-3}$ by assumptions on the weight and the cut-off. Now, absorbing the integral into the left-hand side and sending $R\to \infty$ using that the right-hand side is finite since $y^{2n}\leq \mu_{\eps}$ proves the claim.

    For \Cref{eq:weight-estimate-1}, we can compute
    \begin{equation}\label{eq:proof-weight-chain-rule}
        \int_0^{\infty} \mu_{\eps} \partial_y^2 w \partial_y^2(\nu w) \dd y = \int_0^{\infty} \mu_{\eps} |\partial_y^2 w|^2 \nu \dd y + \int_0^{\infty} \mu_{\eps} \partial_y^2 w \bigl( 2\nu' \partial_y w  + \nu'' w\bigr) \dd y 
    \end{equation}
    Since $\nu' = \nu'' = 0$ for $0 \leq y \leq R_{\rho}$ and $\mu_{\eps} \leq 2^n y^{2n}$ for $y\geq R_{\rho}$ and by admissibility of the weight, we can estimate
    \begin{equation}\label{eq:how-to-estimate-terms-with-derivatives-on-weight}
    \begin{split}
        \Big|\int_0^{\infty} \mu_{\eps} \partial_y^2 w \bigl( 2\nu' \partial_y w  + \nu'' w\bigr) \dd y \Big| & \leq C_{\nu} \int_{R_{\rho}}^{\infty} \mu_{\eps}|\partial_y^2 w| \biggl(\frac{2|\partial_y w|}{y} + \frac{|w|}{y^2}\biggr) \dd y \\
        & \leq \frac{1}{4} \int_{R_{\rho}}^{\infty} \mu_{\eps} |\partial_y^2 w|^2 \nu \dd y + C\int_{R_{\rho}}^{\infty} \bigl(y^{2n-2} |\partial_yw|^2 + y^{2n-4}|w|^2\bigr) \nu \dd y \\
        & \leq \frac{1}{2} \int_{R_{\rho}}^{\infty} \mu_{\eps} |\partial_y^2 w|^2 \nu \dd y + 2C \int_{R_{\rho}/2}^{\infty} y^{2n-4}|w|^2\nu \dd y,
    \end{split}
    \end{equation}
    where the last inequality is due to \Cref{eq:weight-estimate-2} and $y^{2n}\leq \mu_{\eps}$. Inserting this into \Cref{eq:proof-weight-chain-rule} gives \Cref{eq:weight-estimate-1}.
\end{proof}

\begin{lemma}\label{lem:M-eps-energy-dissipation}
    There is a constant $C_1 >0$ such that for all $0 < \eps \leq 1$ and all smooth and odd $W$ with compact support in $[0,\infty)$ 
    \begin{equation}
        \int_0^{\infty} W\Mcal_{\eps}W\rho \dd y \leq -\frac{1}{2} D_{\eps}(W) + C_1 \|W\|_{X}^2.
    \end{equation}
\end{lemma}

\begin{proof}
    By the definition of $\Mcal_{\eps}$,
    \begin{equation*}
        \langle \Mcal_{\eps}W,W \rangle_{\rho} = \int_0^{\infty} \biggl(\biggl(1-\frac{1}{4-2n}\biggr) W - \frac{1}{4-2n} y \partial_y W\biggr) W \rho \dd y - \int_0^{\infty}\partial_y^2\bigl(\mu_{\eps} \partial_y^2 W\bigr) W \rho \dd y.
    \end{equation*}
    For the first integral, we may write $y\partial_y W W = \tfrac{1}{2}y\partial_y(W^2)$, use that $W$ has compact support and integrate by parts to obtain
    \begin{equation*}
        \int_0^{\infty} \biggl(\biggl(1-\frac{1}{4-2n}\biggr) W - \frac{1}{4-2n} y \partial_y W\biggr) W \rho \dd y = \int_0^{\infty} \bigl(1-\frac{1}{4-2n} + \frac{1}{2(4-2n)} \frac{\partial_y(y\rho)}{\rho}\bigr) |W|^2\rho \dd y \leq \|W\|_{X}^2,
    \end{equation*}
    since $\partial_y(y\rho) = \rho + y\rho' \leq \rho$ as $\rho$ is nonincreasing.

    For the second integral, we integrate by parts twice; since $W$ is smooth and odd, $W(0) = \partial_y^2W(0) = 0$, so that there are no boundary terms. Applying \Cref{lem:weight-estimate}, we can estimate
    \begin{equation*}
        - \int_0^{\infty}\partial_y^2\bigl(\mu_{\eps} \partial_y^2 W\bigr) W \rho \dd y \leq -\frac{1}{2} \int_0^{\infty} \mu_{\eps}|\partial_y^2 W|^2 \rho \dd y + C\int_{R_{\rho}/2}^{\infty} \rho y^{2n-4}|W|^2 \dd y \leq -\frac{1}{2} D_{\eps}(W) + C\|W\|_X^2.
    \end{equation*}
    The constant depends only on the weight. This completes the proof.
\end{proof}

\begin{lemma}\label{lem:dissipation-implies-continuity}
    Let $\eps\in [0,1]$ and let $W$ and $\partial_y W$ be locally absolutely continuous with $\|W\|_{X}^2 + D_{0}(W) < \infty$. Then we have $\|W\|_{H^1(0,R)} \leq C\bigl(\|W\|_{X}^2 + D_{0}(W)\bigr)$ and
    \begin{equation*}
        |\partial_y W(y)| \leq C \|W\|_{H^2_{\mu_0}}\bigl(1 + y^{\tfrac{1}{2}-n} + |\log y|^{\tfrac{1}{2}}\bigr) \quad \text{for } 0 <  y \leq 1.
    \end{equation*}
    In particular, $W$ is continuous on $[0,R]$ and $\partial_yW$ is continuous on $[0,R]$ provided $n<\tfrac{1}{2}$.
\end{lemma}

The lemma implies that $W$ is bounded in $H^1$ near the origin in terms of $\|W\|_X + D_{\eps}(W)$, uniformly in $\eps$.

\begin{proof}
    For $y\geq \tfrac{1}{2}$, we have $y^{2n}\geq \tfrac{1}{4}$, so that $\int_{1/2}^{R} |W|^2 + |\partial_y^2W|^2 \dd y \leq 4N^2$. By interpolation and the Sobolev embedding $H^2(1/2,R) \hookrightarrow C^1(1/2,R)$, we obtain the estimate
    \begin{equation*}
        \|\partial_y W\|_{L^2(\tfrac{1}{2},R)} + |\partial_y W(1)| \leq CN.
    \end{equation*}
    For $0<y<1$, we may now write $\partial_yW(y) = \partial_y W(1) - \int_y^1\partial_y^2W(y') \dd y'$ and use Cauchy–Schwarz to obtain
    \begin{equation*}
        |\partial_y W(y) - \partial_yW(1)| \leq \Bigl(\int_y^{1}y'^{2n} |\partial_y^2W(y')|^2 \dd y'\Bigr)^{\frac{1}{2}}\Bigl(\int_y^{1}y'^{-2n} \dd y'\Bigr)^{\frac{1}{2}} \leq N \Bigl(\int_y^{1}y'^{-2n} \dd y'\Bigr)^{\frac{1}{2}}.
    \end{equation*}
    We may now bound
    \begin{equation*}
        \int_y^{1}y'^{-2n} \dd y' \leq \begin{cases}
            \frac{1}{1-2n} & \text{for } n<\frac{1}{2}, \\   
            |\log y| & \text{for } n =\frac{1}{2}, \\
            \frac{1}{2n-1}y^{1-2n} & \text{for } n > \frac{1}{2}.
        \end{cases}
    \end{equation*}
    This gives the pointwise bound.

    For the $H^1$-bound, we point out that $y\mapsto 1 + y^{\tfrac{1}{2}-n} + |\log y|^{\tfrac{1}{2}}$ is square integrable on $(0,1)$. This completes the proof.
\end{proof}

\subsection{The semigroup of $\Mcal_0$}

We now study the flow of $\Mcal_0$. We first consider the operator
\begin{equation*}
    A w := \partial_y^2\bigl(|y|^{2n} \partial_y^2w\bigr)
\end{equation*}
as an operator on $L^2\bigl((0,\infty)\bigr)$. Furthermore, $X' = L^2\bigl((0,\infty);\rho^{-1}\dd y\bigr)$ can be identified with the dual space of $X$ and $X' \subset L^2\bigl((0,\infty)\bigr) \subset H$ is a Hilbert triple. We also define the quadratic form of $A$ via
\begin{equation*}
    \langle v,w \rangle_{A} = \int_0^{\infty} \mu_0 \partial_y^2 v \partial_y^2 w\dd y, \quad v,w\in \Vcal_{A},
\end{equation*}
where $\Vcal_{A}$ is the set of $w\in L^2\bigl((0,\infty)\bigr)$ such that $w$ and $\partial_y w$ are absolutely continuous on $(0,\infty)$ and $\int_0^{\infty} \mu_0 |\partial_y^2 w|^2 \dd y < \infty$ and $w(0) = 0$. Observe that by \Cref{lem:dissipation-implies-continuity}, such functions are continuous on $[0,1]$. Finally, for $\lambda >0$, we denote the dilations by
\begin{equation*}
    S_{\lambda} w(y) = w(\lambda y).
\end{equation*}

\begin{lemma}\label{lem:Acal-selfadjoint}
    The following holds true for the operator $A$:
    \begin{thmenum}
        \item\thmitemlabel{it:Acal-selfadjoint-1} $A$ is self-adjoint on $L^2\bigl((0,\infty)\bigr)$ with domain
        \begin{equation*}
            D(A) = \bigl\{w\in \Vcal_{A}\, : \, \mu_0\partial_y^2w \in H^2_{\loc} \bigl([0,\infty)\bigr),\ (\mu_0 \partial_y^2 w)(0) = 0,\ \partial_y^2(\mu_0 \partial_y^2 w) \in L^2\bigl((0,\infty)\bigr)  \bigr\}.
        \end{equation*}
        \item\thmitemlabel{it:Acal-selfadjoint-2} Let $w\in D(A)$. Then
        \begin{equation*}
        \begin{split}
            \mu_0(y) \partial_y^2w(y) & = \partial_y(\mu_0\partial_y^2w)(0)y + \int_0^{y}\int_0^{y'} Aw \dd y'' \dd y',\\
            |\partial_y(\mu_0\partial_y^2w)(0)| & \leq C\bigl(\|\mu_0^{1/2}\partial_y^2 w\|_{L^2(0,2)} + \|Aw\|_{L^2(0,2)}\bigr).
        \end{split}
        \end{equation*}
        In particular, $\partial_y w \in C\bigl([0,1]\bigr)$.
        \item\thmitemlabel{it:Acal-selfadjoint-3} $S_{\lambda}$ maps $\Vcal_{A}$ and $D(A)$ onto themselves, and $A S_{\lambda} = \lambda^{4-2n} S_{\lambda}A$, $e^{-tA} S_{\lambda} = S_{\lambda} e^{-\lambda^{4-2n} tA}$.
        \item\thmitemlabel{it:Acal-selfadjoint-4} Let $\nu = \rho$ or $\nu = \rho^{-1}$. Then there is $C\geq 0$ such that for all $w\in L^2\bigl((0,\infty)\bigr)$ and $t\geq 0$
        \begin{equation}
            \int_0^{\infty} \nu \big|e^{-tA}w\big|^2 \dd y + \int_0^t\int_0^{\infty} \nu \mu_0 \big|\partial_y^2 e^{-\tau A} w\big|^2 \dd y \dd \tau \leq e^{Ct} \int_0^{\infty} \nu |w|^2 \dd y.
        \end{equation}
        In particular, $e^{-tA}$ extends to a bounded operator on $X$, which maps $X'$ into itself.
    \end{thmenum}
\end{lemma}

\begin{proof}
    \iref{it:Acal-selfadjoint-1}: We prove that the form is closed: for this, let $(w_j)$ be a Cauchy sequence for the norm $\bigl(\|w\|_{L^2}^2 + \langle w, w\rangle_{A}\bigr)^{1/2}$. Then $w_j \to w$ in $L^2\bigl((0,\infty)\bigr)$ and $\partial_y^2 w_j \to g$ in $L^2\bigl((0,\infty);\mu_0\dd y\bigr)$. Since $\mu_0$ is bounded below on compact subsets of $(0,\infty)$, we have $w_j\to w$ in $H^2_{\loc}\bigl((0,\infty)\bigr)$, so $g=\partial_y^2 w$. Applying \Cref{lem:dissipation-implies-continuity} to $w_j-w_k$, we obtain convergence in $H^1\bigl((0,1)\bigr)$, hence in $C\bigl([0,1]\bigr)$ and therefore $w(0) = 0$. This implies $w\in \Vcal_{A}$ and $w_j\to w$ with respect to $\bigl(\|w\|_{L^2}^2 + \langle w, w\rangle_{A}\bigr)^{1/2}$.

    Since $\langle w, w\rangle_{A}$ is symmetric, non-negative, and densely defined, we can apply \cite[Thm. VI.2.6]{kato1995book} and there is a unique self-adjoint operator $A \geq 0$ with $D(A) \subset \Vcal_{A}$ such that $w\in D(A)$ and $Aw = f$ if and only if $w\in \Vcal_{A}$ and $\langle w,\phi\rangle_{A} = (f,\phi)_{L^2}$ for all $\phi \in \Vcal_{A}$.

    To identify the domain, let $w\in \Vcal_{A}$ and denote $J=\mu_0 \partial_y^2 w$. Since $\mu_0^{1/2}\partial_y^2 w \in L^2\bigl((0,\infty)\bigr)$, we have $J\in L^2_{\loc}\bigl((0,\infty)\bigr)$. We need to show that $w\in D(A)$ if and only if
    \begin{equation}\label{eq:def-domain}
        J \in H^2_{\loc}\bigl([0,\infty)\bigr), \quad J(0) = 0, \quad \partial_y^2 J \in L^2\bigl((0,\infty)\bigr).
    \end{equation}

    If $w\in D(A)$, let $f = A w$. Then $\langle w,\phi\rangle_{A} = (f,\phi)_{L^2}$ for $\phi \in C^{\infty}_c\bigl((0,\infty)\bigr)$ implies that $\partial_y^2 J = f$ in distributions, so $J \in H^2_{\loc}\bigl([0,\infty)\bigr)$. Using $\phi_0(y) = y \chi(y)$, $\chi\in C^{\infty}_c\bigl([0,\infty)\bigr)$ with $\chi \equiv 1$ for $0\leq y \leq 1$, we obtain
    \begin{equation*}
        \langle w, \phi_0 \rangle_{A} = \int_0^{\infty} J\partial_y^2 \phi_0 \dd y = \int_0^{\infty} \phi_0 \partial_y^2 J \dd y - J(0)\partial_y \phi_0(0) = (f,\phi_0)_{L^2} -  J(0).
    \end{equation*}
    which proves $J(0) = 0$.

    For the other direction, let $w\in \Vcal_{A}$ satisfy \Cref{eq:def-domain} and let $f=\partial_y^2 J$. First, let $\phi \in \Vcal_{A}$ have compact support. Then
    \begin{equation*}
        \langle w, \phi \rangle_{A} - (f,\phi)_{L^2} = \lim_{\delta \to 0} \int_{\delta}^{\infty} J\partial_y^2 \phi - \phi \partial_y^2 J \dd y = \lim_{\delta \to 0} \partial_y J(\delta)\phi(\delta) - J(\delta)\partial_y \phi(\delta) = 0,
    \end{equation*}
    since by \Cref{lem:dissipation-implies-continuity} we have $\lim_{\delta \to 0}\delta \partial_y \phi(\delta) = 0$ and $|J(\delta)| \leq C\delta$ close to $y= 0$.

    For arbitrary $\phi \in \Vcal_{A}$, consider the cut-off $\bar{\chi}\in C^{\infty}_c\bigl([0,\infty)\bigr)$ such that $\bar{\chi} \equiv 1$ on $[0,1]$ and $\bar{\chi} \equiv 0$ on $[2,\infty)$, and let $\bar{\chi}_R(y) = \bar{\chi}(y/R)$ so that $|\bar{\chi}_R'(y)| \leq C/y$ and $|\bar{\chi}_R''(y)| \leq C/y^2$. Then
    \begin{equation*}
        \int_0^{\infty}\mu_0|\partial_y^2(\bar{\chi}_R\phi) - \bar{\chi}_R\partial_y^2 \phi|^2\dd y \leq C \int_{R}^{2R} \bigl(y^{2n-2}|\partial_y\phi|^2 + y^{2n-4}|\phi|^2\bigr) \dd y \longrightarrow 0,
    \end{equation*}
    as $R\to \infty$ by applying \Cref{lem:weight-estimate} with $\nu \equiv 1$. This implies $\langle w,\phi\rangle_{A} = (f,\phi)_{L^2}$ for all $\phi \in \Vcal_{A}$ and hence $w\in D(A)$.

    \noindent\iref{it:Acal-selfadjoint-2}: Since $J \in H^2\bigl((0,2)\bigr)$ with $\partial_y^2 J = A w$, the first identity follows immediately. For the bound, we observe that by interpolation
    \begin{equation*}
        \|\partial_y J\|_{L^2} \leq C\bigl(\|J\|_{L^2} + \|\partial_y^2 J\|_{L^2}\bigr) \leq C\bigl(\|\mu_0^{1/2}\partial_y^2 w\|_{L^2(0,2)} + \|Aw\|_{L^2(0,2)}\bigr).
    \end{equation*}
    Combining this with $\partial_y J(0) = \partial_y J(y) - \int_0^y Aw\dd y'$ proves the second bound. Finally, since $J(0) = 0$ and $J \in H^2\bigl((0,2)\bigr)$, we also obtain $|J(y)|\leq Cy$ close to zero. In particular, $|\partial_y^2w(y)| = |J(y)/\mu_0(y)| \leq C y^{1-2n}\in L^1\bigl((0,1)\bigr)$, which implies $\partial_y w \in C\bigl([0,1]\bigr)$.

    \noindent\iref{it:Acal-selfadjoint-3}: For $\lambda >0$, it holds
    \begin{equation*}
    \begin{split}
        \langle S_{\lambda} w, S_{\lambda}\phi \rangle_{A} & = \lambda^{3-2n}\langle w, \phi \rangle_{A}, \\
        (S_{\lambda}w,S_{\lambda} \phi)_{L^2} & = \lambda^{-1} (w,\phi)_{L^2}.
    \end{split}
    \end{equation*}
    So $S_{\lambda}$ maps $\Vcal_{A}$ to itself. Furthermore, for $w\in D(A)$ and $\phi \in \Vcal_{A}$, we have
    \begin{equation*}
        \langle S_{\lambda} w, \phi \rangle_{A} = \lambda^{3-2n} \langle w, S_{\lambda^{-1}}\phi \rangle_{A} = \lambda^{3-2n}(A w,S_{\lambda^{-1}}\phi)_{L^2} = \lambda^{4-2n} (S_{\lambda}A w,\phi)_{L^2}
    \end{equation*}
    which implies $A S_{\lambda} = \lambda^{4-2n} S_{\lambda}A$. The semigroup bound follows.

    \noindent\iref{it:Acal-selfadjoint-4}: First assume that $\nu$ is bounded. Let $w\in L^2\bigl((0,\infty)\bigr)$. Then, for $t >0$, we have $ e^{-tA}w \in D(A)$ and $\nu e^{-tA}w \in \Vcal_{A}$ by \Cref{lem:weight-estimate}. Hence by \Cref{lem:weight-estimate}, we get
    \begin{equation*}
    \begin{split}
        \frac{1}{2}\frac{d}{dt} \int_0^{\infty}|e^{-tA}w|^2 \nu \dd y & = -\bigl(A e^{-tA}w,\nu e^{-tA}w\bigr)_{L^2} = - \langle e^{-tA}w, \nu e^{-tA}w\rangle_{A} \\
        & \leq - \frac{1}{2}\int_0^{\infty} \nu \mu_0 \big|\partial_y^2 e^{-t A} w\big|^2 \dd y + \frac{C}{2}\int_0^{\infty} \nu |e^{-t A} w|^2 \dd y,
    \end{split}
    \end{equation*}
    which implies
    \begin{equation*}
        \frac{d}{dt}\Bigl(e^{-Ct} \int_0^{\infty}|e^{-tA}w|^2 \nu \dd y \Bigr) + e^{-Ct}\int_0^{\infty} \nu \mu_0 \big|\partial_y^2 e^{-t A} w\big|^2 \dd y  \leq 0
    \end{equation*}
    and integration from $0$ to $t$ proves the claim for $\nu = \rho$. For $\nu =\rho^{-1}$, we set $\nu_N = (\rho  + 1/N)^{-1}$ and send $N\to \infty$ and obtain the inequality for $\rho^{-1}$ by monotone convergence. Since $L^2\bigl((0,\infty)\bigr)$ is dense in $X$, $e^{-tA}$ extends to a bounded operator on $X$, which maps $X'\to X'$.
\end{proof}

We can now define the flow of $\Mcal_0$ by transforming back to the self-similar variables. For this, define
\begin{equation}\label{eq:semigroup-of-M0}
    T_0(s) = e^{(1-\frac{1}{4-2n})s} S_{e^{-\frac{1}{4-2n}s}} e^{-(1-e^{-s})A}.
\end{equation}
Furthermore, we define the formal adjoint of $\Mcal_0$ for the $L^2$-scalar product via
\begin{equation*}
    \Mcal_0^{\dagger}\Theta = \biggl(1-\frac{1}{4-2n}\biggr) \Theta  + \frac{1}{4-2n} \partial_y\bigl(y \Theta\bigr) - \partial_y^2\bigl(\mu_{0} \partial_y^2 \Theta\bigr)
\end{equation*}
and we define the space
\begin{equation*}
    \Vcal^{\dagger}_{A} = D(A) \cap X'
\end{equation*}
which admits the natural representation as domain of the generator of $T^{\dagger}_0$. Then, we can define the adjoint flow by
\begin{equation*}
    T_0^{\dagger}(s) = e^se^{-(1-e^{-s})A} S_{e^{\frac{1}{4-2n}s}}.
\end{equation*}

\begin{lemma}\label{lem:def-flow-M0}
    The following holds true for the flow and the adjoint flow:
    \begin{thmenum}
        \item\thmitemlabel{it:def-flow-M0-1} $T_0(s)$ is a semigroup on $X$ and $T^{\dagger}_0(s)$ is a semigroup on $X'$. They are adjoint to each other with respect to the $L^2$-scalar product, i.e.,
        \begin{equation*}
            (T_0(s)W,\Theta)_{L^2} = (W,T_0^{\dagger}(s)\Theta)_{L^2} \quad \text{for all } W\in X,\ \Theta \in X'.
        \end{equation*}
        \item\thmitemlabel{it:def-flow-M0-2} For $\Theta_0\in X'$ and denoting $D^{\dagger}(\Theta) := \int_0^{\infty}\rho^{-1} \mu_0|\partial_y^2 \Theta|^2\dd y$, it holds
        \begin{equation*}
            \int_0^1 D^{\dagger}(T^{\dagger}_0(s) \Theta_0) \dd s \leq C\|\Theta_0\|_{X'}^2.
        \end{equation*}
        \item\thmitemlabel{it:def-flow-M0-3} $C^{\infty}_c\bigl((0,\infty)\bigr) \subset \Vcal^{\dagger}_{A}$ and $T^{\dagger}_0(s)$ maps $\Vcal^{\dagger}_{A}$ into itself. For $\Theta_0 \in \Vcal^{\dagger}_{A}$, $\Theta(s) = T^{\dagger}_0(s)\Theta_0$ is continuously differentiable with values in $L^2\bigl((0,\infty)\bigr)$ and the unique solution to the Cauchy problem of $\partial_s \Theta = \Mcal^{\dagger}_0\Theta$.
        \item\thmitemlabel{it:def-flow-M0-4} For $\Theta \in \Vcal^{\dagger}_{A}$ and every smooth odd $W$ with compact support in $[0,\infty)$, we have the following weak duality:
        \begin{equation*}
            (W,\Mcal^{\dagger}_0 \Theta)_{L^2} = \int_0^{\infty} \biggl(\biggl(1-\frac{1}{4-2n}\biggr) W - \frac{1}{4-2n} y \partial_y W\biggr) \Theta \dd y - \int_0^{\infty} \mu_0 \partial_y^2 W \partial_y^2 \Theta \dd y.
        \end{equation*}
    \end{thmenum}
\end{lemma}

\begin{proof}
    \iref{it:def-flow-M0-1}: Since $S_{\lambda}$ is a bounded operator from $X\to X$ and from $X' \to X'$, both $T_0(s)$ and $T_0^{\dagger}(s)$ are bounded operators for all $s\geq 0$ with $T_0(0) = I_X$ and $T_0^{\dagger}(0) = I_{X'}$. For $W \in L^2\bigl((0,\infty)\bigr)$ and $\Theta \in X'$, it holds
    \begin{equation*}
    \begin{split}
        (T_0(s)W,\Theta)_{L^2} & = e^{(1-\frac{1}{4-2n})s} \int_0^{\infty} \bigl(e^{-(1-e^{-s})A}(e^{-\frac{1}{4-2n}s}y)W\bigr) \Theta(y) \dd y \\
        &= e^s(e^{-(1-e^{-s})A}W,S_{e^{\frac{1}{4-2n}s}}\Theta)_{L^2} = (W,T^{\dagger}_0(s)\Theta)_{L^2},
    \end{split}
    \end{equation*}
    since $e^{-tA}$ is self-adjoint in $L^2\bigl((0,\infty)\bigr)$. By density and since $e^{-tA}$ is bounded on $X$, this extends to $W\in X$. Finally, by \Cref{it:Acal-selfadjoint-3}, we obtain
    \begin{equation*}
    \begin{split}
        T_0(s)T_0(r) & = e^{(1-\frac{1}{4-2n})s} S_{e^{-\frac{1}{4-2n}s}} e^{-(1-e^{-s})A} e^{(1-\frac{1}{4-2n})r} S_{e^{-\frac{1}{4-2n}r}} e^{-(1-e^{-r})A}\\
        & = e^{(1-\frac{1}{4-2n})(s+r)} S_{e^{-\frac{1}{4-2n}(s+r)}} e^{-( e^{-r}(1-e^{-s}) +  1-e^{-s})A} = T_0(s+r),
    \end{split}
    \end{equation*}
    and the identity for $T^{\dagger}_0$ follows by duality.

    \noindent\iref{it:def-flow-M0-2}: By \Cref{it:Acal-selfadjoint-3} and with $u(t) = e^{-tA}\Theta_0$, it holds
    \begin{equation*}
        T^{\dagger}_0(s) \Theta_0 = e^{s} S_{e^{\frac{1}{4-2n}s}} u(e^s-1).
    \end{equation*}
    For any $\lambda \geq 1$, we have
    \begin{equation*}
        D^{\dagger}(S_{\lambda}u) = \lambda^4 \int_0^{\infty}\rho^{-1}(y) y^{2n} |(\partial_y^2u)(\lambda y)|^2 \dd y = \lambda^{3-2n}\int_0^{\infty}\rho^{-1}(x/\lambda) x^{2n} |(\partial_y^2u)(x)|^2 \dd x \leq \lambda^{3-2n}D^{\dagger}(u),
    \end{equation*}
    since $\rho^{-1}(x/\lambda) \leq \rho^{-1}(x)$ by the assumption that $\rho$ is nonincreasing. Inserting $\lambda = e^{\frac{1}{4-2n}s}$, we may conclude that
    \begin{equation*}
        \int_0^1 D^{\dagger}(T^{\dagger}_0(s) \Theta_0) \dd s \leq \int_0^1 e^{2s} e^{\frac{3-2n}{4-2n}s} D^{\dagger}(u(e^s-1)) \dd s \leq e^3 \int_0^{e-1} D^{\dagger}(u(\tau)) \dd \tau \leq C \|\Theta_0\|_{X'}^2
    \end{equation*}
    applying \Cref{it:Acal-selfadjoint-4} with $\rho^{-1}$.

    \noindent\iref{it:def-flow-M0-3}: We first show that for $\Theta \in \Vcal_{A}^{\dagger}$, we have $y\partial_y \Theta \in L^2\bigl((0,\infty)\bigr)$. Indeed, take the cut-off $\bar{\chi}\in C^{\infty}_c\bigl([0,\infty)\bigr)$ such that $\bar{\chi} \equiv 1$ on $[0,1]$ and $\bar{\chi} \equiv 0$ on $[2,\infty)$, and let $\bar{\chi}_R(y) = \bar{\chi}(y/R)$ so that $|\bar{\chi}_R'(y)| \leq C/y$ and $|\bar{\chi}_R''(y)| \leq C/y^2$. Integrating by parts then gives
    \begin{equation*}
    \begin{split}
        \int_0^{\infty} \bar{\chi}_R^2 y^2 |\partial_y \Theta|^2 \dd y & = - \int_0^{\infty} \bar{\chi}_R^2 y^2 \Theta \partial_y^2\Theta \dd y- \int_0^{\infty} \partial_y(\bar{\chi}_R y^2) \Theta \partial_y \Theta \dd y \\
        & \leq \|y^{2-n}\Theta\|_{L^2} \langle \Theta,\Theta \rangle_{A}^{\frac{1}{2}} + \frac{1}{2} \int_0^{\infty} \bar{\chi}_R^2 y^2 |\partial_y \Theta|^2 \dd y + C \|\Theta\|_{L^2}^2,
    \end{split}
    \end{equation*}
    where the boundary term vanishes as $\Theta$ is bounded and $y^2\partial_y \Theta(y) \to 0$ as $y\to 0$ by \Cref{lem:dissipation-implies-continuity}. Since $2b \geq 4-2n$, we have $y^{4-2n} \leq C\rho^{-1}$ and $\|y^{2-n}\Theta\|_{L^2} \leq C\|\Theta\|_{X'}$, which implies
    \begin{equation*}
        \|y\partial_y \Theta\|_{L^2}^2 \leq C\bigl(\|\Theta\|_{X'}^2 + \langle \Theta,\Theta \rangle_{A}\bigr).
    \end{equation*}
    In particular, $\Mcal_0^{\dagger}\Theta \in L^2\bigl((0,\infty)\bigr)$. This implies that
    \begin{equation*}
        \frac{S_{\lambda}\Theta - \Theta}{\lambda - 1} = \frac{1}{\lambda-1} \int_1^{\lambda} \frac{1}{\lambda'}S_{\lambda'}(y\partial_y \Theta) \dd \lambda' \longrightarrow y\partial_y \Theta,
    \end{equation*}
    in $L^2\bigl((0,\infty)\bigr)$ as $\lambda \to 1$. In particular, we find
    \begin{equation*}
        \frac{T_0^{\dagger}(s) \Theta - \Theta}{s} = e^{s}e^s e^{-(1-e^{-s})A} \frac{S_{e^{\frac{1}{4-2n}s}}\Theta - \Theta}{s} + \frac{e^s e^{-(1-e^{-s})A} \Theta - \Theta}{s} \longrightarrow \Mcal^{\dagger}_0 \Theta
    \end{equation*}
    in $L^2\bigl((0,\infty)\bigr)$. In particular, $\Mcal_0^{\dagger}$ is the generator of the strongly continuous semigroup $T_0^{\dagger}(s)$ and $T_0^{\dagger}(s)\Theta_0$ solves the Cauchy problem if $\Theta_0\in \Vcal_{A}^{\dagger} \subset D(\Mcal_0^{\dagger})$, see e.g.~\cite{engel2000book}.

    \noindent\iref{it:def-flow-M0-4}: This is immediate since $(W,A\Theta) = \langle W,\Theta \rangle_{A}$ and by integration by parts.
\end{proof}

\subsection{Decay estimates}

Since $\partial_y \Lcal_0 = \Mcal_0\,\partial_y$, the derivative of an eigenfunction of $\Lcal_0$ is an eigenfunction of $\Mcal_0$ with the same eigenvalue, provided it does not vanish. By \Cref{thm:linear-spectrum}, the eigenvalue $1$ of the constant eigenfunction is gone, and $\Mcal_0$ has the two eigenfunctions
\begin{equation*}
    E_a = \partial_y (y^2) = 2y, \qquad E_{\omega} = \partial_y\bigl(y^{4-2n}+C_n\bigr) = (4-2n)\,y^{3-2n}
\end{equation*}
with the eigenvalues $\tfrac{1-n}{2-n}$ and $0$, and the derivatives of all other eigenfunctions of $\Lcal_0$ belong to eigenvalues $\lambda \leq -\tfrac{1}{2-n}$. This suggests that the flow $T_0(s)$ decays with the rate $\tfrac{1}{2-n}$ on a complement of $\operatorname{span}\{E_a,E_{\omega}\}$. We prove this directly from the representation \Cref{eq:semigroup-of-M0} of the flow, without spectral theory for $\Mcal_0$ in $X$.

By \Cref{eq:semigroup-of-M0}, the behaviour of $T_0(s)W_0$ for large $s$ is determined by the function $e^{-tA}W_0$ for $t\approx 1$ and $y\approx 0$. We study this function in more detail.

\begin{lemma}\label{lem:blow-up-because-semigroup}
    There is a constant $C>0$ such that for all $W_0\in X$ and $t\in [1/2,1]$ the function $w = e^{-tA}W_0$ satisfies
    \begin{equation}\label{eq:local-expansion-w}
        |w(y) - c_1y - c_3 y^{3-2n}| \leq C \|W_0\|_X y^{5-2n} \quad \text{for } 0 < y \leq 1
    \end{equation}
    with numbers $c_1=c_1(t)$ and $c_3 = c_3(t)$ satisfying $|c_1| + |c_3| \leq C\|W_0\|_X$.
\end{lemma}

\begin{proof}
    By density it suffices to consider $W_0\in L^2\bigl((0,\infty)\bigr)$. Then $w(t) = e^{-tA}W_0$ is smooth in time and solves $\partial_t w = - A w$.

    We first show the following local energy-dissipation bounds: let $0<t_0 < t_1 \leq \tfrac{1}{2}$, and let $\bar{\chi}_0$ and $\bar{\chi}_1$ be two smooth cut-off functions with $\bar{\chi}_1\equiv 1$ on $[0,2]$, $\bar{\chi}_1 \equiv 0$ on $[6,\infty)$, and $\bar{\chi}_0 \equiv 1$ on $\supp \bar{\chi}_1$. Then
    \begin{equation}\label{eq:Acal-dissipation}
    \begin{split}
        \sup_{t\in [t_1,1]} \int_0^{\infty} \bar{\chi}_1^4 |w|^2 \dd y + \int_{t_1}^{1} \int_0^{\infty} \bar{\chi}_1^4 \mu_0|\partial_y^2 w|^2 \dd y \dd t & \leq C \int_{t_0}^{1} \int_0^{\infty} \bar{\chi}_0^4 |w|^2\dd y \dd t \\
        \sup_{t\in [t_1,1]} \int_0^{\infty} \bar{\chi}_1^4 \mu_0 |\partial_y^2w|^2 \dd y + \int_{t_1}^{1} \int_0^{\infty} \bar{\chi}_1^4 |\partial_t w|^2 \dd y \dd t & \leq C \int_{t_0}^{1} \int_0^{\infty} \bar{\chi}_0^4 \mu_0 |\partial_y^2 w|^2\dd y \dd t.
    \end{split}
    \end{equation}
    The first inequality follows immediately from
    \begin{equation*}
        \frac{1}{2}\frac{d}{dt}  \int_0^{\infty} \bar{\chi}_1^4 |w|^2 \dd y = - \langle w, \bar{\chi}_1^4 w \rangle_{A}
    \end{equation*}
    and the usual interpolation for all derivatives of the cut-off function. For the second inequality, note that $\partial_y^2\bigl(\mu_0\partial_y^2 w\bigr) = - \partial_tw$ implies
    \begin{equation*}
        \int_0^{\infty} \bar{\chi}_1^4 |\partial_t w|^2 \dd y = - \langle w , \bar{\chi}_1^4 \partial_t w \rangle_{A},
    \end{equation*}
    so that
    \begin{equation*}
    \begin{split}
        \frac{1}{2}\frac{d}{dt} \int_0^{\infty} \bar{\chi}_1^4 \mu_0 |\partial_y^2w|^2 \dd y +\int_0^{\infty} \bar{\chi}_1^4 |\partial_t w|^2 \dd y & = \int_0^{\infty} \bigl((\bar{\chi}_1^4)''\mu_0\partial_y^2 w  + 2(\bar{\chi}_1^4)' \partial_y\bigl(\mu_0\partial_y^2 w \bigr) \bigr) \partial_t w \dd y \\
        & \leq \frac{1}{4} \int_{0}^{\infty} \bar{\chi}_1^4 |\partial_t w|^2 \dd y + C \int_{2}^{6} |\mu_0 \partial_y^2w|^2 + \bar{\chi}_1^2 |\partial_y(\mu_0\partial_y^2w)|^2 \dd y \\
        & \leq \frac{1}{2} \int_{0}^{\infty} \bar{\chi}_1^4 |\partial_t w|^2 \dd y + C_{\delta} \int_0^{\infty} \bar{\chi}_0^4 \mu_0|\partial_y^2 w|^2 \dd y
    \end{split}
    \end{equation*}
    where the last inequality follows from interpolation for the last term, Young's inequality, $\mu_0 > 1$ on $[2,6]$, and using $\partial_y^2(\mu_0\partial_y^2w) = A w = - \partial_t w$. Now both inequalities follow by integration in time.

    By \Cref{it:Acal-selfadjoint-4}, both right-hand sides of \Cref{eq:Acal-dissipation} are bounded by $C\|W_0\|_X^2$. Applying \Cref{eq:Acal-dissipation} to $w$, $\partial_t w$ and $\partial_t^2 w$, which all solve $\partial_t v = -A v$, we obtain for all $\tfrac{1}{2} \leq t \leq 1$ the inequality
    \begin{equation}
        \sum_{k=0}^{2} \|\partial_t^k w\|_{L^2(0,2)} + \|\mu_0^{1/2}\partial_y^2w\|_{L^2(0,2)} + \|\mu_0^{1/2} \partial_t \partial_y^2w\|_{L^2(0,2)} \leq C \|W_0\|_{X}.
    \end{equation}

    Let $\tfrac{1}{2}\leq t \leq 1$. By \Cref{it:Acal-selfadjoint-2}, we obtain
    \begin{equation*}
        |\mu_0(y) \partial_t \partial_y^2 w(y)| \leq C \|W_0\|_{X}y
    \end{equation*}
    for $0< y \leq 1$, hence $|\partial_t \partial_y^2 w(t,y)| \leq C\|W_0\|_{X}y^{1-2n}$. Since $\partial_t w(t,\cdot) \in H^2\bigl((\tfrac{1}{2},2)\bigr)$, we also get $|\partial_y\partial_t w(t,1)|\leq C\|W_0\|_{X}$. Since $\partial_tw(t,0) = 0$, we obtain the bound $|\partial_t w(t,y)| \leq C\|W_0\|_{X} y$ on $(0,1]$. Applying the same arguments to $w$, we get
    \begin{equation*}
        \mu_0(y) \partial_y^2 w(t,y) = \partial_y\bigl(\mu_0 \partial_y^2 w\bigr)(0)y - \int_0^{y} \int_0^{y'} \partial_t w(t,y'') \dd y'' \dd y' ,
    \end{equation*}
    which implies by the previous pointwise estimate that
    \begin{equation*}
        \Big|\partial_y^2 w(t,y) - \partial_y\bigl(\mu_0 \partial_y^2 w\bigr)(0)y^{1-2n}\Big| \leq C\|W_0\|_X y^{3-2n}. 
    \end{equation*}
    In the same way, applying this to $w$ instead of $\partial_t w$, we obtain $|\partial_y w(0)| \leq C\|W_0\|_{X}$ and, integrating twice from $y=0$ and using that $w(0) = 0$, we obtain \Cref{eq:local-expansion-w} with $c_1 = \partial_yw (0)$ and $c_3 = \tfrac{\partial_y\bigl(\mu_0 \partial_y^2 w\bigr)(0)}{(3-2n)(2-2n)}$. This completes the proof.
\end{proof}

We can now prove the decay estimates for the semigroup. We define the projection operators $P_0$ on $X$ and $P_0^{\dagger}$ on $X'$ via
\begin{equation*}
    P_0W = \frac{(W,\Theta_a)_{L^2}}{(E_a,\Theta_a)_{L^2}} E_a +  \frac{(W,\Theta_{\omega})_{L^2}}{(E_{\omega},\Theta_{\omega})_{L^2}} E_{\omega}, \qquad P_0^{\dagger} \Theta = \frac{(E_a,\Theta)_{L^2}}{(E_a,\Theta_a)_{L^2}} \Theta_a +  \frac{(E_{\omega},\Theta)_{L^2}}{(E_{\omega},\Theta_{\omega})_{L^2}} \Theta_{\omega}
\end{equation*}

\begin{proposition}\label{prop:decay}
    Let $b > \tfrac{11}{2} - 2n$. Let $\lambda_a = \frac{1-n}{2-n}$ and $\lambda_{\omega} = 0$. Then
    \begin{thmenum}
        \item\thmitemlabel{it:decay-1} For any $s\geq 0$
        \begin{equation*}
            T_0(s) E_a = e^{\lambda_a s} E_a, \quad T_0^{\dagger}(s)\Theta_a = e^{\lambda_a s} \Theta_a, \quad T_0(s) E_{\omega} = e^{\lambda_{\omega} s} E_{\omega}, \quad T_0^{\dagger}(s)\Theta_{\omega} = e^{\lambda_{\omega} s} \Theta_{\omega}.
        \end{equation*}
        In particular, the projections $P_0$ and $P_0^{\dagger}$ commute with $T_0(s)$ and $T_0^{\dagger}(s)$, respectively.
        \item\thmitemlabel{it:decay-2} Let $Q_0 = 1 - P_0$ and $Q^{\dagger}_0 = 1 - P^{\dagger}_0$. For every $\gamma < \frac{1}{2-n}$ there is $C_{\gamma} > 0$ such that for every $s\geq 0$ and $\Theta_0 \in X'$
        \begin{equation*}
            \|T_0(s) Q_0\|_{X\to X} = \|T^{\dagger}_0(s)Q_0^{\dagger}\|_{X' \to X'} \leq C_{\gamma} e^{-\gamma s}
        \end{equation*}
        and
        \begin{equation*}
            \int_0^{\infty} e^{2\gamma s} D^{\dagger}(T^{\dagger}_0(s)Q_0^{\dagger}\Theta_0) \dd s \leq C_{\gamma}^2 \|\Theta_0\|^2_{X'}.
        \end{equation*}
    \end{thmenum}
\end{proposition}

\begin{proof}
    \iref{it:decay-1}: Let $j\in \{a,\omega\}$. Since $T_0(s)$ is defined by bounded extension and $E_j\notin L^2\bigl((0,\infty)\bigr)$, we again define a smooth cut-off $\bar{\chi}$ with $\bar{\chi} \equiv 1$ on $[0,1]$, $\bar{\chi} \equiv 0$ on $[2,\infty)$ and let $E_j^{R}(y) = \bar{\chi}(y/R) E_j(y)$. Then $E_j^R \in D(A)$, $A E_j^R \equiv 0$ outside $[R,2R]$ and $|A E_j^R| \leq CR^{2n-4}|E_j|$ in $[R,2R]$, which implies $A E_j^R \to 0$, $E_j^R \to E_j$ as $R\to \infty$. In particular, $e^{-tA} E_j = E_j$, and we obtain the claim from \Cref{eq:semigroup-of-M0},  using that $E_j$ is homogeneous of degree $1$ for $j=a$ and homogeneous of degree $3-2n$ for $j=\omega$ .

    The corresponding statement for the adjoint semigroup follows immediately since $\Theta_a,\Theta_{\omega} \in \Vcal_{A}^{\dagger}$ by \Cref{sec:linear-adjoint}.

    By \Cref{it:def-flow-M0-1}, we have
    \begin{equation*}
        \int_0^{\infty} (T_0(s)W_0) \Theta_j \dd y = e^{\lambda_js} \int_0^{\infty} W_0 \Theta_j \dd y \quad \text{for all } W_0\in X,
    \end{equation*}
    so $P_0$ commutes with $T_0(s)$, and $P_0^{\dagger}$ commutes with $T^{\dagger}_0$.

    \iref{it:decay-2}: Let $W_0\in X$ with $P_0W_0 = 0$. Let $s$ be large enough so that $t=1-e^{-s} \geq \tfrac{1}{2}$ and $\lambda = e^{-\frac{1}{4-2n}s} \leq R_{\rho}^{-1}$. Let $w = e^{-tA}W_0$ and let $c_1(t),c_3(t)$ be the numbers of \Cref{lem:blow-up-because-semigroup} and $r = w - c_1 y - c_3 y^{3-2n}$. Then
    \begin{equation}\label{eq:expansion-flow}
        T_0(s) W_0 = e^{\lambda_a s} c_1 y + c_3 y^{3-2n} + e^{\bigl(1-\frac{1}{4-2n}\bigr)s} S_{\lambda} r.
    \end{equation}
    We estimate the last term in $X$. By \Cref{lem:blow-up-because-semigroup}, we have $|r(\lambda y)| \leq C\|W_0\|_{X} (\lambda y)^{5-2n}$ for $0 < \lambda y \leq 1$. Hence, we may estimate
    \begin{equation*}
        e^{\bigl(1-\frac{1}{4-2n}\bigr)s}  \biggl( \int_0^{1/\lambda} |r(\lambda y)|^2 \rho \dd y \biggr)^{\frac12} \leq C \|W_0\|_X e^{\bigl(1-\frac{1}{4-2n}\bigr)s} \lambda^{5-2n} \|y^{5-2n}\|_{X} = C \|W_0\|_X \|y^{5-2n}\|_{X}  e^{-\frac{1}{2-n}s}.
    \end{equation*}
    For $\lambda y > 1$, we may use that the weight is small. There, $y\geq R_{\rho}$ and, by the choice of $\rho$, we have $\rho(x/\lambda) \leq C \lambda^{2b} \rho(x)$, $x \geq 1$. This gives
    \begin{equation*}
        \int_{1/\lambda}^{\infty} |r(\lambda y)|^2 \rho(y) \dd y = \lambda^{-1} \int_1^{\infty} \rho(x/\lambda) |r(x)|^2 \dd x \leq C \lambda^{2b-1} \|r\|_{X}^2 \leq C \lambda^{2b-1} \|W_0\|_{X}^2.
    \end{equation*}
    Now, we get $e^{\bigl(1-\frac{1}{4-2n}\bigr)s}  \lambda^{b-1/2} = e^{-c_bs}$ with $c_b > \tfrac{1}{2-n}$ by the choice of $b$. We conclude that
    \begin{equation*}
        \big\|e^{\bigl(1-\frac{1}{4-2n}\bigr)s} S_{\lambda}r\big\|_X \leq C \|W_0\|_{X}e^{-\frac{1}{2-n}s}.
    \end{equation*}
    Pairing \Cref{eq:expansion-flow} with $\Theta_a$ and $\Theta_{\omega}$ gives, since the left-hand side is zero and on the right-hand side the mixed pairings vanish,
    \begin{equation*}
    \begin{split}
        e^{\lambda_a s} c_1 \int_0^{\infty}y \Theta_a \dd y & = - \int_0^{\infty} \bigl(e^{\bigl(1-\frac{1}{4-2n}\bigr)s} S_{\lambda}r\bigr)\Theta_a \dd y \\
        c_3 \int_0^{\infty}y^{3-2n} \Theta_{\omega} \dd y & = - \int_0^{\infty} \bigl(e^{\bigl(1-\frac{1}{4-2n}\bigr)s} S_{\lambda}r\bigr)\Theta_{\omega} \dd y
    \end{split}
    \end{equation*}
    and the right-hand sides can be bounded by $C \|W_0\|_{X}e^{-\frac{1}{2-n}s}$. In particular, $e^{\lambda_a s} |c_1| + |c_3| \leq C \|W_0\|_{X}e^{-\frac{1}{2-n}s}$, which implies
    \begin{equation*}
        \|T_0(s)W_0\|_{X} \leq  C \|W_0\|_{X}e^{-\frac{1}{2-n}s}
    \end{equation*}
    for all $s$ large enough. The bound for $T^{\dagger}_0(s)Q_0^{\dagger}$ follows from duality.

    Finally, the bound for the dissipation of the adjoint flow follows: for $\gamma < \gamma' < \frac{1}{2-n}$, $\Theta_0\in X'$ and $k\in \N_0$, it holds
    \begin{equation*}
        \int_k^{k+1} D^{\dagger}(T^{\dagger}_0(s)Q_0^{\dagger}\Theta_0)\dd s \leq C\|T^{\dagger}_0(k) Q_0^{\dagger}\Theta_0\|_{X'}^2 \leq Ce^{-2\gamma' k} \|\Theta_0\|_{X'}^2,
    \end{equation*}
    where we used \Cref{lem:def-flow-M0}. Now we can multiply by $e^{2\gamma(k+1)}$ and sum over $k$ to obtain the result and conclude the proof.
\end{proof}

\subsection{A weak Duhamel formula}

Finally, we have to carry over these estimates to the remainder equation in \Cref{eq:RG-system}, which has the form
\begin{equation*}
    \partial_s W = \biggl(1-\frac{1}{4-2n}\biggr) W - \frac{1}{4-2n} y \partial_y W - \partial_y^2 \bigl(H^n\partial_y^2 W\bigr) + F,
\end{equation*}
where $F$ just collects all remaining terms. In order to use the decay estimates coming from the semigroups, we write $H^n = \mu_0 + (H^n-\mu_0)$ and we want to treat the second part as part of the forcing of the flow for $\Mcal_0$. This can only work if we pass to a weak formulation, so we test with the adjoint flow.

\begin{proposition}\label{prop:weak-Duhamel}
    Let $W$ and $\mu$ be smooth functions on $[s_0,s_1] \times [0,\infty)$ such that $W(s,\cdot)$ is odd and vanishes outside a fixed bounded set and $\mu(s,\cdot)$ is even and non-negative. Assume $W$ solves
    \begin{equation*}
        \partial_s W = \biggl(1-\frac{1}{4-2n}\biggr) W - \frac{1}{4-2n} y \partial_y W - \partial_y^2 \bigl(\mu \partial_y^2 W\bigr) + F.
    \end{equation*}
    Let $\Theta_0 \in X'$ and $\Theta(s) := T^{\dagger}_0(s) Q^{\dagger}_0\Theta_0$. Then, for every $s\in [s_0,s_1]$, it holds
    \begin{equation}\label{eq:weak-duhamel}
    \begin{split}
        ((1-P_0)W(s),\Theta_0)_{L^2} & = (W(s_0),\Theta(s-s_0))_{L^2} + \int_{s_0}^{s} (F(\sigma),\Theta(s-\sigma))_{L^2} \dd \sigma  \\
        &\quad - \int_{s_0}^{s} \int_0^{\infty} (\mu-\mu_0)(\sigma,y) \partial_y^2 W(\sigma,y) \partial_y^2 \Theta(s-\sigma,y) \dd y \dd \sigma.
    \end{split}
    \end{equation}
    Moreover, for any $\sigma \in [s_0,s]$, we may estimate
    \begin{equation*}
        \Big|\int_0^{\infty} (\mu-\mu_0)(\sigma,y) \partial_y^2 W(\sigma,y) \partial_y^2 \Theta(s-\sigma,y) \dd y\Big| \leq \biggl(\int_0^{\infty}\rho \frac{(\mu-\mu_0)^2}{\mu_0}|\partial_y^2 W(\sigma,y)|^2 \dd y\biggr)^{1/2} D^{\dagger}(\Theta(s-\sigma))^{1/2}.
    \end{equation*}
\end{proposition}

In particular, the weak version of Duhamel's formula shows that the relevant term to estimate is
\begin{equation}\label{eq:def-N-mu}
    N_{\mu}(W,s)^2 := \int_0^{\infty}\rho \frac{(\mu-\mu_0)^2}{\mu_0}|\partial_y^2 W(s,y)|^2 \dd y.
\end{equation}
The estimates for this term are part of \Cref{sec:touchdown-region}.

\begin{proof}
    Note that the bound follows immediately from Cauchy--Schwarz with the weights $\rho^{1/2}\mu_0^{-1/2}$ and $\rho^{-1/2}\mu_0^{1/2}$. We only need to prove the weak Duhamel formula.

    For this, first let $\Theta_0 \in \Vcal_{A}^{\dagger}$; then $\Theta(s)$ is a classical solution to the Cauchy problem $\partial_s \Theta = \Mcal^{\dagger}_0 \Theta$. Since, by assumption, $W$ is smooth, we get
    \begin{equation*}
        \partial_{\sigma} (W(\sigma),\Theta(s-\sigma))_{L^2} = (\partial_{\sigma}W(\sigma),\Theta(s-\sigma))_{L^2} - (W(\sigma),\Mcal^{\dagger}_0\Theta(s-\sigma))_{L^2}
    \end{equation*}
    Using the equation for $W$ and the definition of $\Mcal^{\dagger}_0$, and integrating by parts (the boundary terms vanish), we obtain
    \begin{equation*}
        \partial_{\sigma} (W(\sigma),\Theta(s-\sigma))_{L^2} = -\int_0^{\infty} (\mu-\mu_0) \partial_y^2 W(\sigma) \partial_y^2 \Theta(s-\sigma)\dd y + (F(\sigma),\Theta(s-\sigma))_{L^2}.
    \end{equation*}
    We now use $(Q_0W(\sigma),\Theta(s-\sigma))_{L^2} = (W(\sigma),Q_0^{\dagger}\Theta(s-\sigma))_{L^2}$ and integrate from $s_0$ to $s\leq s_1$, which gives \Cref{eq:weak-duhamel}. For general $\Theta_0\in X'$, we use that $\Vcal_{A}^{\dagger}$ is dense in $X'$ and that both sides are continuous on $X'$.  
\end{proof}

\section{The touchdown region}\label{sec:touchdown-region}

Recall that the touchdown region is the region where $y \lesssim \eps$. In this region, the height of the film matters as $\mu_0 \sim y^{2n}$ and $\eps^{2n} \leq \mu_{\eps}$ and the two mobilities are not comparable. In particular, for the dynamics of the remainder, we need to estimate $N_{H^n}(W,s)$, which we will, for a controlled solution, show to be of size $\eps(s)^{\beta}$ in a time-averaged sense. Finally, at the end of this section we prove \Cref{prop:time-regularity}.

\subsection{Bounds on $N_{\mu}(W)$}

Away from $y=0$, we can control $N_{H^n}(W,s)$ using the dissipation. Close to the touchdown point, where $y\ll \eps$, $\mu_{\eps} \sim \eps^{2n}$ is much smaller than $\frac{(H^n-\mu_0)^2}{\mu_0} \sim \eps^{4n}/\mu_0 \sim \eps^{4n}y^{-2n}$. So we need a different argument for $0< y < 1$. Since $H$ is even and $W$ is odd, $H^n\partial_y^2 W$ is an odd function vanishing at $y=0$, and there is $M > 0$ such that
\begin{equation}\label{eq:flux-at-touchdown-linear}
    |H^n\partial_y^2 W(y)| \leq My \quad \text{for } 0 < y \leq 1.
\end{equation}
Using this bound, we have$|\partial_y^2 W| \leq My/H^n$ and the touchdown region only contributes $\eps^{3-2n}M^2$.

\begin{lemma}\label{lem:N-mu-at-touchdown}
    At a fixed time, let $\vartheta \in [0,\tfrac{1}{2}]$ be such that $|H^n-\mu_{\eps}| \leq \vartheta \mu_{\eps}$ on $[0,1]$, and let $M > 0$ be such that \Cref{eq:flux-at-touchdown-linear} holds. Then
    \begin{equation*}
        \int_0^1 \frac{(H^n-\mu_0)^2}{\mu_0} |\partial_y^2 W|^2 \dd y \leq C\bigl(\eps^{3-2n} + \vartheta^2\bigr)M^2,
    \end{equation*}
    where the constant $C$ depends only on $n$.
\end{lemma}

\begin{proof}
    Since $H^n \geq \tfrac{1}{2}\mu_{\eps}$ on $[0,1]$ by assumption, \Cref{eq:flux-at-touchdown-linear} implies that $|\partial_y^2 W|\leq 2My/\mu_{\eps}$. Moreover, $|H^n-\mu_0|\leq \vartheta\mu_{\eps} + (\mu_{\eps}-\mu_0)$ gives
    \begin{equation*}
    \begin{split}
        \frac{(H^n-\mu_0)^2}{\mu_0} |\partial_y^2 W|^2  & \leq \frac{2\vartheta^2\mu_{\eps}^2 + 2(\mu_{\eps}-\mu_0)^2}{\mu_0^2} \frac{4M^2y^2}{\mu_{\eps}^2} = 8M^2\biggl(\vartheta^2 + \frac{(\mu_{\eps}-\mu_0)^2}{\mu_{\eps}}\biggr)y^{2-2n}\\
        & \leq 8M^2\biggl(\vartheta^2 + \frac{\eps^4}{(y^2+\eps^2)^2}\biggr)y^{2-2n},
    \end{split}
    \end{equation*}
    where the last inequality is due to
    \begin{equation*}
        \frac{\mu_{\eps} - \mu_0}{\mu_{\eps}} = 1 - \Big(\frac{y^2}{y^2+\eps^2}\Big)^n \leq \frac{\eps^2}{y^2+\eps^2},
    \end{equation*}
    since $n<1$. Finally, we integrate over $(0,1)$ and obtain the bound using
    \begin{equation}\label{eq:some-scaled-integral-we-need-again}
        \int_0^{\infty} \frac{\eps^4 y^{2-2n}}{(y^2+\eps^2)^2} \dd y = \eps^{3-2n} \int_0^{\infty} \frac{z^{2-2n}}{(1+z^2)^2} \dd z \leq C \eps^{3-2n}.
    \end{equation}
    This concludes the proof.
\end{proof}

\begin{corollary}\label{cor:N-bound-helper}
    In addition to the assumptions of \Cref{lem:N-mu-at-touchdown}, let $\tilde{\vartheta} \geq 0$ be such that $|H^n-\mu_0|\leq \tilde{\vartheta} \mu_0$ on $[1,\infty) \cap \supp W$. Then
    \begin{equation*}
        N_{H^n}(W)^2 \leq C\bigl(\eps^{3-2n} + \vartheta^2\bigr)M^2 + \tilde{\vartheta}^2D_{\eps}(W)
    \end{equation*}
    with the constant $C$ of \Cref{lem:N-mu-at-touchdown}.
\end{corollary}

\begin{proof}
    Since $\rho \equiv 1$ on $[0,1]$, it remains to bound
    \begin{equation*}
        \int_1^{\infty} \frac{(H^n-\mu_0)^2}{\mu_0} |\partial_y^2 W|^2  \rho \dd y \leq \tilde{\vartheta}^2 \int_1^{\infty} \mu_0|\partial_y^2W|^2 \rho \dd y \leq \tilde{\vartheta}^2 D_{\eps}(W),
    \end{equation*}
    directly by the assumption.
\end{proof}

\subsection{Bounds for the remainder equation}

We now study the remainder equation. For the rest of this section, we assume that the solution is controlled on $[s_0,s_1]$.

Recall that the remainder equation is given by
\begin{equation}\label{eq:remainder-equation-sec5}
    \partial_s W = \biggl(1-\frac{1}{4-2n}\biggr) W - \frac{1}{4-2n} y \partial_y W - \partial_y^2\bigl(H^n \partial_y^2 W + \chi_0(H^n-\mu_{\eps})\partial_y^3 \Phi_{\omega} \bigr) - e_m W + e_{\ell}\partial_y(yW) + F,
\end{equation}
where we denote
\begin{equation*}
    F = \partial_y \bigl(\chi_0 (F_{\eps} - e_m\Phi_m - e_a\Phi_a - e_{\omega}\Phi_{\omega}) + F_{\loc}\bigr)
\end{equation*}
Recall from \Cref{eq:def-corrector} that $\partial_y^3 \Phi_{\omega} = \tfrac{y}{\mu_{\eps}}$ and $|e_m| + |e_{\ell}| \leq C(|(e_m,e_a,e_{\omega})|+\eps^{4-2n})$.

Since $\chi_0\equiv 1$ for $0\leq y \leq 5$, the flux \Cref{eq:def-flux} can be written as
\begin{equation}\label{eq:flux-rewritten}
    J = H^n \partial_y^2 W + \chi_0(H^n-\mu_{\eps})\partial_y^3 \Phi_{\omega} =  H^n \partial_y^2 W  + (H^n-\mu_{\eps}) \frac{y}{\mu_{\eps}} = \eps^{-2} H^n \partial_y^3 H - y, \quad \text{for } 0 \leq y  \leq 5.
\end{equation}
Also note that $F_{\loc}\equiv 0$ for $0\leq y \leq 5$.

\begin{lemma}\label{lem:forcing-terms}
    For a controlled solution and any $s\in [s_0,s_1]$, we have the following estimates:
    \begin{thmenum}
        \item\thmitemlabel{it:forcing-terms-1} $\|\partial_y\bigl(\chi_0 F_{\eps}(s)\bigr)\|_{X} \leq C\eps(s)^{\beta}$ and $\|\partial_y\bigl(\chi_0 \Phi_{j}\bigr)\|_{X}\leq C$ for $j\in \{m,a,\omega\}$.
        \item\thmitemlabel{it:forcing-terms-2} $\chi_0(H^n-\mu_{\eps})\partial_y^3 \Phi_{\omega}$ is smooth and odd, and we have the estimate
        \begin{equation*}
            |(H^n(s,y)-\mu_{\eps}(y))\partial_y^3 \Phi_{\omega}(y)| \leq \frac{2\eps(s)^2\bigl(\Phi_{\omega} + |U(s,y)|\bigr)}{y^2 + \eps(s)^2}y \quad \text{for } 0\leq y \leq \frac{r_0}{32\ell}.
        \end{equation*}
        In particular, for $0\leq y \leq 5$ it holds
        \begin{equation*}
            |(H^n(s,y)-\mu_{\eps}(y))\partial_y^3 \Phi_{\omega}(y)| \leq C\bigl(\eps(s)^2 + K_R\eps(s)^{\beta}\bigr)y
        \end{equation*}
        \item\thmitemlabel{it:forcing-terms-3} It holds
        \begin{equation*}
            \int_0^{\infty} \rho \chi_0^2 \frac{|(H^n(s,y)-\mu_{\eps}(y))\partial_y^3 \Phi_{\omega}(y)|^2}{y^{2n}} \dd y \leq C\eps(s)^4 + C\eps(s)^{3-2n} K_R^2 \eps(s)^{2\beta} + o_{\eps} \eps(s)^{2\beta} \leq (C+o_{\eps})\eps(s)^{2\beta}.
        \end{equation*}
    \end{thmenum}
\end{lemma}

\begin{proof}
    \iref{it:forcing-terms-1}: We have $\partial_y(\chi_0 F_{\eps}) = \chi_0 \partial_y F_{\eps} + (\partial_y \chi_0)F_{\eps}$. The first term is estimated directly by \Cref{eq:pointwise-bounds-F-eps} and $\beta\leq \beta_F$ via
    \begin{equation*}
        |F_{\eps}(s,y)| \leq C \eps(s)^{\beta}(1+|y|)^{4-2n}, \quad |\partial_y F_{\eps}(s,y)| \leq C \eps(s)^{\beta}(1+|y|)^{3-2n}.
    \end{equation*}
    Furthermore, $\partial_y \chi_0 = \ell \chi_{r_0}'(\ell y)$ is supported in $\tfrac{r_0}{32\ell} \leq y \leq \tfrac{r_0}{16\ell}$ with $|\partial_y \chi_0|\leq C/y$. This implies that $|\partial_y(\chi_0 F_{\eps})| \leq C \eps(s)^{\beta}(1+|y|)^{3-2n}$ for all $y \geq 0$. Since $(1+|y|)^{3-2n} \in X$ by the choice of $b$, the first bound follows. For the second bound, we may argue in the same way using that by \Cref{eq:def-Phi}
    \begin{equation*}
        |\Phi_j(y)|\leq C (1+|y|)^{4-2n}, \quad |\partial_y \Phi_j(y)| \leq C \eps(s)^{\beta}(1+|y|)^{3-2n},
    \end{equation*}
    uniformly in $0<\eps\leq 1$.

    \noindent\iref{it:forcing-terms-2}: Since $H^n$, $\mu_{\eps}$ and $\chi_0$ are smooth and even, and $\partial_y^3\Phi_{\omega} = y/\mu_{\eps}$ is smooth and odd, we only need to prove the estimate. By \Cref{lem:control-estimates-profile}, we have
    \begin{equation*}
        |H^n-\mu_{\eps}| \leq \Big|\frac{H}{y^2+\eps^2} - 1\Big|\mu_{\eps} = \frac{\eps^2|\Phi_{\omega} + U|}{y^2 + \eps^2} \mu_{\eps}, \quad \text{for } 0\leq y \leq \frac{r_0}{32\ell}, 
    \end{equation*}
    where we used that $H = \eps^2 + y^2 + \eps^2(\Phi_{\omega} + U)$ on $\{\chi_0 \equiv 1\}$. Multiplying by $\partial_y^3 \Phi_{\omega} = y/\mu_{\eps}$ gives the bound for $0\leq y \leq \frac{r_0}{32\ell}$. For $0\leq y \leq 5$, we can use $\Phi_{\omega} \leq y^{4-2n}/C_n \leq Cy^2$ and $|U|\leq CK_R\eps^{\beta}$ by \Cref{lem:control-estimates-profile}. Hence,
    \begin{equation*}
         \frac{\eps^2|\Phi_{\omega} + U|}{y^2 + \eps^2} \leq C\eps^2 + CK_R\eps^{\beta} \quad \text{for } 0 \leq y \leq 5.
    \end{equation*}

    \noindent\iref{it:forcing-terms-3}: We split the integral
    \begin{equation*}
         \int_0^{\infty} \rho \chi_0^2 \frac{|(H^n(s,y)-\mu_{\eps}(y))\partial_y^3 \Phi_{\omega}(y)|^2}{y^{2n}} \dd y
    \end{equation*}
    into the regions $0\leq y \leq \tfrac{r_0}{32\ell}$ and $\tfrac{r_0}{32\ell}\leq y \leq \tfrac{r_0}{16\ell}$. For the first interval, we may estimate using \iref{it:forcing-terms-2}
    \begin{equation*}
    \begin{split}
        |(H^n(s,y)-\mu_{\eps}(y))\partial_y^3 \Phi_{\omega}(y)| & \leq  \frac{2\eps(s)^2 y}{y^2 + \eps(s)^2} \biggl( \frac{y^{4-2n}}{C_n} + |U(s,0)| + |U(s,y) - U(s,0)| \biggr) \\
        & \leq C\eps(s)^2 y^{3-2n} + CK_R\eps(s)^{\beta} \frac{\eps(s)^2}{y^2+ \eps(s)^2} \bigl(1+ y^{1/2}(1+y^2)^{b/2}\bigr).
    \end{split}
    \end{equation*}
    Then the estimate follows from the following three computations which use that $b$ is sufficiently large, \Cref{eq:some-scaled-integral-we-need-again}, and $\rho(1+y^2)^b \leq C$, respectively
    \begin{equation*}
    \begin{split}
        \int_0^{\infty} \frac{\eps^4 y^{6-4n}}{y^{2n}} \rho \dd y & = \eps^4 \int_0^{\infty} y^{6-6n} \rho \dd y \leq C\eps^4 \\
        K_R^2\eps^{2\beta} \int_0^{\infty} \frac{\eps^4 y^{2-2n}}{(y^2 + \eps^2)^2} \rho \dd y & \leq CK_R^2 \eps^{3-2n + 2\beta} \\
         K_R^2\eps^{2\beta} \int_0^{\infty} \frac{\eps^4 y^{3-2n}}{(y^2 + \eps^2)^2} \dd y & \leq K_R^2\eps^{2\beta + 4-2n} \int_0^{\infty} \frac{z^{3-2n}}{(1+z^2)^2} \dd z \leq C K_R^2\eps^{2\beta + 4-2n}.
    \end{split}
    \end{equation*}
    For the second interval, we use from \Cref{lem:control-estimates-profile} that $|H^n - \mu_{\eps}|\leq \mu_{\eps}$, which implies $|(H^n(s,y)-\mu_{\eps}(y))\partial_y^3 \Phi_{\omega}(y)| \leq y$. Since $\rho(y) \leq Cy^{-2b}$ there, we get
    \begin{equation*}
    \begin{split}
        \int_{\frac{r_0}{32\ell}}^{\frac{r_0}{16\ell}} \rho \frac{|(H^n(s,y)-\mu_{\eps}(y))\partial_y^3 \Phi_{\omega}(y)|^2}{y^{2n}} \dd y  & \leq C \int_{\frac{r_0}{32\ell}}^{\frac{r_0}{16\ell}}  y^{2-2n-2b} \dd y \leq C \biggl(\frac{r_0}{32\ell}\biggr)^{3-2n-2b} \\
        &\leq C\ell(s)^{2b-3+2n} \leq o_{\eps} \eps(s)^{2\beta},
    \end{split}
    \end{equation*}
    since $\ell(s) \leq C\eps(s)^{1/(1-n)}$ and $2b-3 + 2n > 4 \geq 2\beta(1-n)$ by the choice of $b$.
\end{proof}

Recall from \Cref{eq:flux-energy} that
\begin{equation*}
    E_{\mathrm{flux}}(s) = \frac{1}{2} \int_0^{\infty} \chi^4 \frac{J^2}{H^n} \dd y, \quad J = H^n\partial_y^2 W + (H^n- \mu_{\eps}) \partial_y^3 \Phi_{\omega},
\end{equation*}
where $\chi$ is a smooth cut-off with $\chi\equiv 1$ for $y\in [0,4]$ and $\chi \equiv 0$ for $y \geq 5$.

\begin{lemma}\label{lem:flux-and-derivative-at-zero}
    For a controlled solution and any $s\in [s_0,s_1]$, we have the following estimates:
    \begin{thmenum}
        \item\thmitemlabel{it:flux-1} A bound for the flux by the dissipation:
        \begin{equation*}
            2E_{\mathrm{flux}}(s) \leq \int_0^5 \frac{J(s,y)^2}{H(s,y)^n} \dd y \leq 4 D_{\eps}(W;s) + C(\eps(s)^2 + K_R\eps(s)^{\beta})^2.
        \end{equation*}
        \item\thmitemlabel{it:flux-2} Local bounds for $W$ in the touchdown region:
        \begin{equation*}
        \begin{split}
            \int_{0}^{5} \chi^4 \bigl(|W(s,y)|^2 + |\partial_y W(s,y)|^2 + \mu_{\eps}(y) |\partial_y^2W(s,y)|^2\bigr) \dd y & \leq C \bigl(\|W(s)\|_{X}^2 + E_{\mathrm{flux}}(s) +  C\bigl(\eps(s)^2 + K_R\eps(s)^{\beta}\bigr)^2\bigr) \\
            & \leq C \bigl(1+K_R^2 + K_T^2\bigr) \eps(s)^{2\beta}
        \end{split}
        \end{equation*}
        \item\thmitemlabel{it:derivative-at-zero} Pointwise control of $\partial_y W(s,0)$:
        \begin{equation*}
            |\partial_y W(s,0)| \leq C\bigl(1+K_R + K_T\bigr)\eps(s)^{\beta} \bigl(1 + \eps(s)^{\frac{1}{2}-n} + |\log\eps(s)|^{\tfrac{1}{2}}\bigr).
        \end{equation*}
    \end{thmenum}
\end{lemma}

\begin{proof}
    \iref{it:flux-1}: The first inequality is immediate from the definition of $\chi$. For the second inequality, we use \Cref{eq:flux-rewritten}, \Cref{lem:control-estimates-profile}, and \Cref{lem:forcing-terms} and obtain
    \begin{equation*}
    \begin{split}
    \frac{J^2}{H^n} \leq  2H^n |\partial_y^2 W|^2 + \frac{2|(H^n-\mu_{\eps})\partial_y^3 \Phi_{\omega}|^2}{H^n} \leq 4 \mu_{\eps}|\partial_y^2 W|^2 + C(\eps^2 + K_R\eps^{\beta})^2 \frac{y^2}{\mu_{\eps}}.
    \end{split}
    \end{equation*}
    Integrating this implies the result since $y^2/\mu_{\eps} = y^{2-2n}$ is integrable on $(0,5)$.

    \noindent \iref{it:flux-2}: From \Cref{eq:flux-rewritten}, we also obtain the inequality
    \begin{equation*}
        \mu_{\eps} |\partial_y^2 W|^2 \leq \frac{2(J - (H^n-\mu_{\eps})\partial_y^3 \Phi_{\omega})}{H^n} \leq 4 \frac{J^2}{H^n} + C(\eps^2 + K_R\eps^{\beta})^2 \frac{y^2}{\mu_{\eps}},
    \end{equation*}
    which we multiply with $\chi^4$ and integrate to obtain
    \begin{equation*}
        \int_0^5\chi^4\mu_{\eps} |\partial_y^2 W|^2 \dd y\leq 8 E_{\mathrm{flux}} + C(\eps^2 + K_R\eps^{\beta})^2.
    \end{equation*}
    Since $\rho \equiv 1$ on $[0,5]$, we have $\int \chi^4|W|^2\dd y \leq \|W\|_{X}^2$. For the first derivative, we may use \Cref{lem:dissipation-implies-continuity} on $[0,2]$ with $\mu_{\eps} \geq y^{2n}$ to get
    \begin{equation*}
        \int_0^2|\partial_yW|^2 \dd y \leq C \Bigl(\int_0^2|W|^2 \dd y + \int_0^2 \mu_{\eps} |\partial_y^2 W|^2 \dd y\Bigr).
    \end{equation*}
    On $[2,5]$, let $\bar{\chi}$ be a smooth cut-off with $\bar{\chi}\equiv 0$ on $[0,1]$ and $\bar{\chi}\equiv 1$ on $[2,\infty)$. Then
    \begin{equation*}
    \begin{split}
        \int_0^5 \bar{\chi}^2 \chi^4 |\partial_y W|^2 \dd y & = - \int_0^5 \bar{\chi}^2 \chi^4 W \partial_y^2 W \dd y - \int_0^5 \partial_y(\bar{\chi}^2 \chi^4) W\partial_y W \dd y \\
        & \leq \|W\|_{L^2(0,5)} \Bigl(\int_1^5\chi^8 |\partial_y^2 W|^2 \dd y\Bigr)^{\frac{1}{2}} + \frac{1}{2} \int_0^5 \bar{\chi}^2 \chi^4|\partial_y W|^2 \dd y+ C\|W\|^2_{L^2(0,5)}.
    \end{split}
    \end{equation*}
    Finally, we may estimate
    \begin{equation*}
        \int_1^5\chi^8 |\partial_y^2 W|^2 \dd y \leq \int_1^5\chi^8 \mu_{\eps}|\partial_y^2 W|^2 \dd y\leq 8 E_{\mathrm{flux}} + C(\eps^2 + K_R\eps^{\beta})^2.
    \end{equation*}
    The second inequality follows from \Cref{def:controlled}.

    \noindent\iref{it:derivative-at-zero}: By Cauchy–Schwarz with the weights $\mu_{\eps}^{1/2}$ and $\mu_{\eps}^{-1/2}$, we have
    \begin{equation*}
        |\partial_y W(0)| \leq \|\partial_y W\|_{L^2(1,2)} + \Bigl(\int_0^2\mu_{\eps}|\partial_y^2 W|^2 \dd y\Bigr)^{\frac{1}{2}}\Bigl(\int_0^2 \frac{1}{(y^2+\eps^2)^n}\dd y\Bigr)^{\frac{1}{2}}.
    \end{equation*}
    A bound similar to \Cref{eq:case-integral} together with \iref{it:flux-2} now proves the estimate.
\end{proof}

We can now prove the bound for $N_{H^n}$.

\begin{lemma}\label{lem:control-N-H-n}
     For a controlled solution and any $\sigma \in [s_0,s_1]$, we have
     \begin{equation*}
         \int_{\sigma-1}^{\sigma} \eps(s)^{-2\beta} N_{H^n}(W,s)^2 \dd s \leq C \eta^2 \Dcal(W;\sigma) + o_{\eps}.
     \end{equation*}
\end{lemma}

\begin{proof}
    We want to apply \Cref{cor:N-bound-helper} at every time $s\in [s_0,s_1]$ and then integrate in time. With $\vartheta = C(K_R\eps^{\beta}+\eps^2)\leq \frac{1}{2}$ and by \Cref{lem:control-estimates-profile} and since $W$ vanishes for $y \geq \frac{r_0}{16\ell}$, we have
    \begin{equation}\label{eq:H-mu-bounds-controlled}
    \begin{split}
        |H^n - \mu_{\eps}| & \leq \vartheta \mu_{\eps} \qquad \text{on }[0,5], \\
        |H^n - \mu_{\eps}| & \leq (3\eta + \vartheta) \mu_{\eps} \qquad \text{on } \supp W, \\
        |H^n - \mu_{0}| & \leq (6\eta + 3\vartheta) \mu_{0} \qquad \text{on }[1,\infty)\cap \supp W, \\
    \end{split}
    \end{equation}
     where we used that $\mu_{\eps}\leq 2\mu_0$ and $\mu_{\eps} - \mu_0 \leq \eps^2\mu_0$ for $y\geq 1$ and $\eps^2 \leq \vartheta$.

     By \Cref{eq:flux-rewritten}, we have $H^n\partial_y^2 W = J - (H^n-\mu_{\eps}) y/\mu_{\eps}$ on $[0,1]$. Since $J$ is smooth and odd, $|J(y)| \leq \|\partial_y J\|_{L^{\infty}(0,1)} y$ and the second term is at most $\vartheta y$. So the assumptions of \Cref{lem:N-mu-at-touchdown} hold with $M= \|\partial_y J\|_{L^{\infty}(0,1)} + \vartheta$ and \Cref{cor:N-bound-helper} holds with $\tilde{\vartheta} = 6\eta + 3\vartheta$, so we obtain
     \begin{equation}\label{eq:estimate-N-H-n}
         N_{H^n}(W)^2 \leq C\bigl(\eps^{3-2n} + \vartheta^2\bigr) \bigl(\|\partial_y J\|_{L^{\infty}(0,1)} + \vartheta\bigr)^2 + (72\eta^2 + 18 \vartheta^2)D_{\eps}(W).
     \end{equation}
     Recall that since $F_{\loc}\equiv 0$ on $[0,1]$, we may write the remainder equation there as
     \begin{equation*}
         \partial_s W = V - \partial_y^2 J.
     \end{equation*}
     Since $H^2$ embeds into $W^{1,\infty}$, we obtain
     \begin{equation*}
         \|\partial_y J\|_{L^{\infty}(0,1)}^2 \leq C\int_0^1 |J|^2 + |\partial_y^2J|^2 \dd y \leq C\int_0^1 |J|^2 \dd y + C\|\chi^2V\|_{L^2}^2 + C\|\chi^2\partial_sW\|_{L^2}^2.
     \end{equation*}
     and since $H^n \leq 2\mu_{\eps}\leq 4$, by \Cref{lem:flux-and-derivative-at-zero}, we may bound
     \begin{equation*}
         \int_0^1|J|^2\dd y \leq 8E_{\mathrm{flux}}.
     \end{equation*}
     The only remaining term not controlled is the norm of
     \begin{equation*}
         V = \biggl(1-\frac{1}{4-2n}\biggr) W - \frac{1}{4-2n} y \partial_y W - e_m W + e_{\ell}\partial_y(yW) + \partial_y \bigl(F_{\eps} - e_m\Phi_m - e_a\Phi_a - e_{\omega}\Phi_{\omega}\bigr),
     \end{equation*}
     which can be bounded using $|e_m| + |e_{\ell}| \leq C\bigl(|(e_m,e_a,e_{\omega})| + \eps^{4-2n}\bigr)$ and \Cref{lem:forcing-terms} so that
     \begin{equation}\label{eq:aux-bound-chi-V}
         \|\chi V\|_{L^2} \leq C(1+|(e_m,e_a,e_{\omega})|)\bigl(\|\chi^2 W\|_{L^2} + \|\chi^2\partial_y W\|_{L^2}\bigr) + C\eps^{\beta} + C |(e_m,e_a,e_{\omega})|,
     \end{equation}
     which by \Cref{lem:flux-and-derivative-at-zero} is estimated via
     \begin{equation*}
         \|\chi V\|_{L^2}^2 \leq C(1+|(e_m,e_a,e_{\omega})|^2)(1+K_R^2 + K_T^2)\eps^{2\beta} + C|(e_m,e_a,e_{\omega})|^2.
     \end{equation*}

     Multiplying \Cref{eq:estimate-N-H-n} by $\eps(s)^{-2\beta}$, we may finally integrate. Using \Cref{def:controlled} and the previous estimates, we get
     \begin{equation*}
         \int_{\sigma-1}^{\sigma} \eps(s)^{-2\beta} \bigl(\|\partial_y J\|^2_{L^{\infty}(0,1)} + \vartheta^2\bigr) \dd s \leq  C(1+K_R^2 + K_T^2)(1+\eps_1^{2\beta}K_M^2) + CK_M^2,
     \end{equation*}
     where we also used that $\eps^{-2\beta}\vartheta \leq C(1+K_R^2)$ by the definition of $\vartheta$ in this proof and $\beta \leq 2$. Furthermore, $\eps^{3-2n} + \vartheta^2 \leq \eps_1^{3-2n} + C(K_R\eps_1^{\beta} + \eps_1^2)^2$, so the first term in \Cref{eq:estimate-N-H-n} contributes $o_{\eps}$. The second term contributes $18\vartheta^2 \Dcal(W;\sigma) \leq 18\vartheta^2 K_D^2 = o_{\eps}$. This proves the result.
\end{proof}

\subsection{Proof of \Cref{prop:remainder}}

With the semigroup theory of \Cref{sec:RG-linear}, \Cref{prop:weak-Duhamel}, and \Cref{lem:control-N-H-n} we can now prove \Cref{prop:remainder}.

\begin{proof}[Proof of \Cref{prop:remainder}]
    The proof consists of two main steps: we first prove the dissipation bound \Cref{eq:remainder-dissipation-bound} via an energy estimate in $X$. Then we prove the exponential decay \Cref{eq:remainder-decay-bound} using the weak Duhamel formula \Cref{eq:weak-duhamel}.

    \noindent\textbf{The dissipation.} We test \Cref{eq:remainder-equation-sec5} with $\rho W$ and integrate. We then obtain
    \begin{equation*}
        \frac{1}{2} \frac{d}{ds} \|W\|_{X}^2 = I_1 + I_2 + I_3 + I_4 + I_5,
    \end{equation*}
    with the integrals
    \begin{equation*}
    \begin{split}
        I_1 & = \int_0^{\infty}\biggl(\Big(1 - \frac{1}{4-2n}\Big)W - \frac{1}{4-2n} y\partial_y W - \partial_y^2\bigl(\mu_{\eps} \partial_y^2 W\bigr) \biggr) \rho W \dd y, \\
        I_2 & = - \int_0^{\infty} \partial_y^2\bigl((H^n - \mu_{\eps}) \partial_y^2 W\bigr) \rho W \dd y, \\
        I_3 & = - \int_0^{\infty}\bigl(\partial_y^2\bigl(\chi_0(H^n-\mu_{\eps})\partial_y^3\Phi_{\omega}\bigr)\bigr) \rho W \dd y, \\
        I_4 & = \int_0^{\infty}\bigl(-e_m W + e_{\ell}\partial_y(yW)\bigr) \rho W \dd y, \\
        I_5 & = \int_0^{\infty} F \rho W \dd y. \\
    \end{split}
    \end{equation*}
    We now estimate the five integrals: $I_1$ is handled by \Cref{lem:M-eps-energy-dissipation} to obtain
    \begin{equation*}
        I_1 \leq - \frac{1}{2} D_{\eps}(W) + C_1\|W\|_{X}^2.
    \end{equation*}
    
    Since $W$ is smooth and odd, we have $W(0) = \partial_y^2W(0) = 0$, as well as $\partial_y^3\Phi_{\omega}(0) = 0$ by \Cref{eq:def-corrector}, which allows us to integrate by parts in $I_2$ and $I_3$ without boundary terms, so that, using \Cref{eq:H-mu-bounds-controlled}, we obtain
    \begin{equation*}
    \begin{split}
        |I_2| & = \Big|\int_0^{\infty} \bigl((H^n - \mu_{\eps}) \partial_y^2 W\bigr) \bigl(\rho \partial_y^2 W + 2\rho' \partial_yW + \rho'' W\bigr)\dd y  \Big| \\
        & \leq (3\eta + \vartheta) \Big( D_{\eps}(W) + \int_{R_{\rho}}^{\infty} \mu_{\eps}|\partial_y^2W|\bigl(2|\rho'||\partial_yW| + |\rho''| |W|\bigr) \dd y  \Big) \\
        &\leq C(\eta + \vartheta) \bigl(D_{\eps}(W) + \|W\|_{X}^2\bigr),
    \end{split}
    \end{equation*}
    where we handle the last term as in \Cref{eq:how-to-estimate-terms-with-derivatives-on-weight} and use that $2n-4<0$.

    For $I_3$, we use \Cref{lem:forcing-terms} and \Cref{lem:weight-estimate} to obtain
    \begin{equation*}
        |I_3| \leq \Big(\int \frac{|\chi_0(H^n-\mu_{\eps})\partial_y^3\Phi_{\omega}|^2}{\mu_0} \rho \dd y\Big)^{\frac{1}{2}} \Big(\int \mu_0|\partial_y^2(\rho W)|^2 \rho^{-1} \dd y\Big)^{\frac{1}{2}} \leq C \eps^{\beta}\bigl(D_{\eps}(W) + \|W\|_{X}^2\bigr)^{\frac{1}{2}}.
    \end{equation*}

    The integral $I_4$ is estimated by integration by parts using $\partial_y(y\rho)| \leq C\rho$, which gives 
    \begin{equation*}
        |I_4| \leq |(e_m,e_a,e_{\omega})|\|W\|_{X}^2 + |e_{\ell}|\Big|\int_0^{\infty}\Bigl(1-\frac{\partial_y(y\rho)}{2\rho}\Bigr)|W|^2\rho \dd y\Big| \leq C\bigl(|(e_m,e_a,e_{\omega})| + \eps^{4-2n}\bigr)\|W\|_{X}^2.
    \end{equation*}

    Finally, since
    \begin{equation*}
        \|F\|_{X} \leq \|\partial_y(\chi_0F_{\eps})\|_{X} + |(e_m,e_a,e_{\omega})| \sum_{j\in \{m,a,\omega\}} \|\partial_y(\chi_0 \Phi_j)\|_{X} + \|\partial_y F_{\loc}\|_X \leq C\eps^{\beta} + C|(e_m,e_a,e_{\omega})| + o_{\eps}\eps^{\beta},
    \end{equation*}
    using \Cref{lem:forcing-terms}, we obtain
    \begin{equation*}
        |I_5|\leq \|F\|_{X}\|W\|_{X} \leq (C\eps^{\beta} + C|(e_m,e_a,e_{\omega})| + o_{\eps}\eps^{\beta})\|W\|_X.
    \end{equation*}
    Since $\eta_1$ and $\eps_1$ can be chosen so small that $C(\eta_1 + \vartheta) \leq \tfrac{1}{8}$, we obtain for $\eta \leq \eta_1$ that
    \begin{equation*}
        \frac{d}{ds} \|W\|_{X}^2 + \frac{1}{2} D_{\eps}(W) \leq C(1+|(e_m,e_a,e_{\omega})|) \|W\|_{X}^2 + C\eps^{2\beta} + C|(e_m,e_a,e_{\omega})|^2,
    \end{equation*}
    which we multiply by $\eps^{-2\beta}$ and obtain, using $|\partial_s \log\eps| \leq C(1+|(e_m,e_a,e_{\omega})|)$ by \Cref{eq:RG-system}, 
    \begin{equation*}
        \frac{d}{ds}\bigl(\eps^{-2\beta} \|W\|_{X}^2\bigr) + \frac{1}{2} \eps^{-2\beta}D_{\eps}(W) \leq C(1+|(e_m,e_a,e_{\omega})|) \eps^{-2\beta}\|W\|_{X}^2 + C + C\eps^{-2\beta}|(e_m,e_a,e_{\omega})|^2.
    \end{equation*}
    Integrating over $[\sigma-1,\sigma]\cap [s_0,s_1]$ and using \Cref{def:controlled} and \Cref{cor:control-estimates-modulation}, this gives
    \begin{equation*}
        \Dcal(W;\sigma) \leq C(1+K_M^2)\Bigl(1 + \sup_{\sigma-1\leq s \leq \sigma} \eps(s)^{-2\beta} \|W(s)\|^2_{X}\Bigr) + o_{\eps},
    \end{equation*}
    so that \Cref{eq:remainder-dissipation-bound} holds with $C_D = 2C(1+K_M^2)$.

    \noindent\textbf{Exponential decay.} In order to obtain the exponential decay, we want to use \Cref{eq:weak-duhamel}. Before we do this, it is convenient to get rid of the term $e_{\ell}\partial_y(yW)$, which is clearly small, but difficult to estimate in the weak version. However, we can just transform this term away and pay the price of slightly changing the mobility. Fix $s_* \in [s_0,s_1]$ and let
    \begin{equation*}
        \alpha(s) = - \int_{s}^{s_*} e_{\ell}(\sigma) \dd \sigma, \qquad W(s,y) = e^{\alpha(s)} \bar{W}(s,e^{\alpha(s)}y), \quad z=e^{\alpha(s)}y,
    \end{equation*}
    so that $\partial_s \alpha = e_{\ell}$ and $y\partial_y W =e^{\alpha}(z\partial_z \bar{W})(s,z)$. Then, by the chain rule, we have
    \begin{equation*}
        \partial_s W = e^{\alpha}(\partial_s\bar{W})(s,z) + e_{\ell}\bigl(W + y\partial_yW\bigr) = e^{\alpha}(\partial_s\bar{W})(s,z) + e_{\ell}\partial_y(yW),
    \end{equation*}
    so that $e_{\ell}\partial_y(yW)$ cancels. For the other terms, we use $\partial_y = e^{\alpha}\partial_z$ and transform all the other terms so that we obtain
    \begin{equation}\label{eq:remainder-equation-dilation-transform}
        \partial_s \bar{W} = \biggl(1-\frac{1}{4-2n}\biggr) \bar{W} - \frac{1}{4-2n} z \partial_z \bar{W} - \partial_z^2\bigl(\bar{\mu} \partial_z^2 \bar{W} \bigr) +  \bar{G},
    \end{equation}
    where we denote
    \begin{equation*}
        G = - \partial_y^2(\chi_0(H^n-\mu_{\eps})\partial_y^3 \Phi_{\omega}) - e_m W  + \partial_y \bigl(\chi_0 (F_{\eps} - e_m\Phi_m - e_a\Phi_a - e_{\omega}\Phi_{\omega}) + F_{\loc}\bigr)
    \end{equation*}
     and $\bar{G}(s,z) = e^{-\alpha}G(s,e^{-\alpha}z)$ and similarly $\bar{g}$ below. Finally, we set
     \begin{equation*}
         \bar{\mu}(s,z) = e^{4\alpha} H^n(s,e^{-\alpha}z).
     \end{equation*}
    Note that the change of variables is small since by \Cref{cor:control-estimates-modulation}, we have
    \begin{equation*}
        \sup_{s\in [s_0,s_1]} |\alpha(s)| \leq \int_{s_0}^{s_1}|e_{\ell}|\dd \sigma \leq C\bigl(K_M\eps_1^{\beta} + \eps_1^{4-2n}\bigr) = o_{\eps}.
    \end{equation*}
     Since $\rho(e^{\alpha}y) = (1+\Ocal(|\alpha|)) \rho(y)$ by construction of $\rho$, we have for $\bar{w}(s,z) = e^{-\alpha}w(s,e^{-\alpha}z)$
     \begin{equation*}
         \|\bar{w}\|_{X}^2 = (1+o_{\eps}) \|w\|_{X}^2,
     \end{equation*}
     so in particular, we have for $g:=\chi_0(H^n-\mu_{\eps})\partial_y^3 \Phi_{\omega}$
     \begin{equation*}
         \int_0^{\infty} \frac{\bar{g}^2}{\mu_0} \rho \dd z = (1+o_{\eps}) \int_0^{\infty} \frac{g^2}{\mu_0}\rho \dd y.
     \end{equation*}
    Since $\partial_z^2\bar{W} = e^{-3\alpha}\partial_y^2 W$ and $\mu_0(z) =e^{2n\alpha}\mu_0(y)$, we have
    \begin{equation*}
        \bar{\mu}(z) - \mu_0(z) = e^{4\alpha} \bigl(H^n-\mu_0\bigr)(y) + \bigl(e^{(4-2n)\alpha} - 1 \bigr)\mu_0(z),
    \end{equation*}
    which allows us to estimate
    \begin{equation*}
    \begin{split}
        N_{\bar{\mu}}(\bar{W})^2 & \leq 2e^{(3-2n)\alpha} \int_0^{\infty} \frac{(H^n-\mu_0)^2}{\mu_0} |\partial_y^2 W|^2 \rho(e^{\alpha}y) \dd y + 2 \bigl(e^{(4-2n)\alpha}-1\bigr)^2 e^{(2n-5)\alpha} \int_0^{\infty} \mu_0|\partial_y^2W|^2 \rho(e^{\alpha}y) \dd y  \\
        & \leq CN_{H^n}(W)^2 + C\alpha^2\int_0^{\infty} \mu_0|\partial_y^2 W|^2 \rho \dd y \leq CN_{H^n}(W)^2  + C|\alpha|^2 D_{\eps}(W),
    \end{split}
    \end{equation*}
    where we bound $e^{\alpha} \leq C$ and $\bigl(e^{(4-2n)\alpha}-1\bigr)^2 \leq C|\alpha|^2$.

    We can now use the weak Duhamel formula \Cref{eq:weak-duhamel} with $W=\bar{W}$, $\mu = \bar{\mu}$, and $F = \bar{G}$. Moreover, $P_0\bar{W}(s_*) = P_0W(s_*) = 0$ by \Cref{eq:orthogonality-relations}. So for $\Theta_0\in X'$ with $\|\Theta_0\|_{X'} = 1$ and $\Theta(s) = T_0^{\dagger}(s) Q_0^{\dagger}\Theta_0$, it holds
    \begin{equation*}
    \begin{split}
        & (W(s_*),\Theta_0)_{L^2} \\
        & = (\bar{W}(s_0), \Theta(s_*-s_0))_{L^2} + \int_{s_0}^{s_*} (\bar{G}(\sigma),\Theta(s_*-\sigma))_{L^2} \dd \sigma - \int_{s_0}^{s_*} \int_0^{\infty} (\bar{\mu} - \mu_0) \partial_z^2 \bar{W} \partial_z^2 \Theta(s_*-\sigma) \dd z \dd \sigma \\
        & = (\bar{W}(s_0), \Theta(s_*-s_0))_{L^2} + \Ical_1 - \Ical_2,
    \end{split}
    \end{equation*}
    where
    \begin{equation*}
    \begin{split}
        \Ical_1 & = \int_{s_0}^{s_*} (\bigl(\bar{F}(\sigma) - e_m\bar{W}(\sigma)\bigr), \Theta(s_*-\sigma))_{L^2} \dd \sigma, \\
        \Ical_2 & = \int_{s_0}^{s_*} \int_0^{\infty} (\bar{g} + (\bar{\mu} - \mu_0)\partial_z^2 \bar{W})  \partial_z^2 \Theta(s_*-\sigma) \dd z \dd \sigma
    \end{split}
    \end{equation*}
    By \Cref{prop:decay}, we have for $\gamma \leq \gamma' < \frac{1}{2-n}$
    \begin{equation*}
        \|\Theta(s)\|_{X'} \leq C_{\gamma} e^{-\gamma s}, \quad \|\Theta(s)\|_{X'} \leq C_{\gamma'} e^{-\gamma' s}, \quad \int_0^{\infty} e^{2\gamma' s} D^{\dagger}(\Theta(s)) \dd s \leq C_{\gamma'}.
    \end{equation*}

    For $\Ical_1$, note that for a fixed $\sigma$, it holds
    \begin{equation*}
        |(\bar{F} - e_m\bar{W},\Theta)_{L^2}| \leq \bigl(\|\bar{F}\|_{X} + |e_m|\|\bar{W}\|_{X}\bigr) \|\Theta\|_{X'} \leq \bigl(C\eps^{\beta} + C|(e_m,e_a,e_{\omega})|\bigr)\|\Theta\|_{X'}.
    \end{equation*}
    For $\Ical_2$, we note that, by Cauchy–Schwarz with the weights $\rho^{1/2}\mu_0^{-1/2}$ and $\rho^{-1/2}\mu_0^{1/2}$,
    \begin{equation*}
    \begin{split}
        |\Ical_2| & \leq  \Bigl(\Bigl(\int_0^{\infty} \frac{\bar{g}^2}{\mu_0}\rho \dd z\Bigr)^{\frac{1}{2}} + N_{\bar{\mu}}(\bar{W})\Bigr) D^{\dagger}(\Theta)^{\frac{1}{2}} \leq \bigl(C\eps^{\beta} + CN_{H^n}(W) + o_{\eps}D_{\eps}(W)^{\frac{1}{2}}\bigr) D^{\dagger}(\Theta)^{\frac{1}{2}}.
    \end{split}
    \end{equation*}
    Furthermore, by \Cref{def:controlled} and \Cref{lem:control-N-H-n}, we obtain
    \begin{equation*}
    \begin{split}
        \int_{\sigma-1}^{\sigma} \eps(s)^{-2\beta}\bigl(\|\bar{F}(s)\|_{X} + |e_m|\|\bar{W}(s)\|_{X}\bigr)^2 \dd s & \leq C (1+K_M^2), \\
        \int_{\sigma-1}^{\sigma} \eps(s)^{-2\beta}\Bigl(\Bigl(\int_0^{\infty}\frac{\bar{g}^2}{\mu_0}\rho \dd z\Bigr)^{\frac{1}{2}} + N_{\bar{\mu}}(\bar{W})\Bigr)^2 \dd s &\leq C(1+\eta^2K_D^2) + o_{\eps}.
    \end{split}
    \end{equation*}
    Using $\eps(s)^{\beta} \leq 2 e^{\kappa(k+1)} \eps(s_*)^{\beta}$ on $[s_* - k -1,s_*-k]\cap [s_0,s_1]$, this implies
    \begin{equation*}
    \begin{split}
        \int_{[s_* - k -1,s_*-k]} \bigl(\|\bar{F}(s)\|_{X} + |e_m|\|\bar{W}(s)\|_{X}\bigr)^2 \dd s & \leq C (1+K_M^2) e^{2\kappa k} \eps(s_*)^{2\beta}, \\
        \int_{[s_* - k -1,s_*-k]} \Bigl(\Bigl(\int_0^{\infty}\frac{\bar{g}^2}{\mu_0}\rho \dd z\Bigr)^{\frac{1}{2}} + N_{\bar{\mu}}(\bar{W})\Bigr)^2 \dd s &\leq \bigl(C(1+\eta^2K_D^2) + o_{\eps}\bigl)e^{2\kappa k} \eps(s_*)^{2\beta}.
    \end{split}
    \end{equation*}
    Now, we can finally estimate
    \begin{equation*}
    \begin{split}
        |\Ical_1| & \leq \sum_{k} C_{\gamma'}e^{-\gamma' k} \Bigl(\int_{[s_* - k -1,s_*-k]} \bigl(\|\bar{F}(s)\|_{X} + |e_m|\|\bar{W}(s)\|_{X}\bigr)^2 \dd s\Bigr)^{\frac{1}{2}} \\
        &\leq C(1+K_M)\eps(s_*)^{\beta} \sum_{k} e^{-(\gamma'-\kappa)k} \leq C(1+K_M)\eps(s_*)^{\beta} \\
        |\Ical_2| & \leq \Bigl(\int_{s_0}^{s_*} e^{-2\gamma'(s_*-\sigma)}\Bigl(\Bigl(\int_0^{\infty}\frac{\bar{g}^2}{\mu_0}\rho \dd z\Bigr)^{\frac{1}{2}} + N_{\bar{\mu}}(\bar{W})\Bigr)^2 \dd s\Bigr)^{\frac{1}{2}} \Bigl( \int_0^\infty  e^{2\gamma' s} D^{\dagger}(\Theta(s)) \dd s\Bigr)^{\frac{1}{2}} \\
        & \leq C_{\gamma'} \Bigl(\sum_{k} e^{-2\gamma'k} \int_{[s_* - k -1,s_*-k]} \Bigl(\Bigl(\int_0^{\infty}\frac{\bar{g}^2}{\mu_0}\rho \dd z\Bigr)^{\frac{1}{2}} + N_{\bar{\mu}}(\bar{W})\Bigr)^2 \dd s \Bigr)^{\frac{1}{2}} \\
        & \leq \bigl(C(1+\eta K_D) + o_{\eps}\bigr) \eps(s_*)^{\beta}.
    \end{split}
    \end{equation*}

    Finally, we get
    \begin{equation*}
        |(\bar{W}(s_0), \Theta(s_*-s_0))_{L^2}| \leq \|\bar{W}(s_0)\|_{X} \|\Theta(s_*-s_0)\|_{X'} \leq C_{\gamma}(1+o_{\eps}) e^{-\gamma(s_*-s_0)}\|W(s_0)\|_{X}.
    \end{equation*}
    In total, we have proved that
    \begin{equation*}
        \|W(s_*)\|_{X} \leq (1+o_{\eps}) C_{\gamma} e^{-\gamma(s_*-s_0)}\|W(s_0)\|_{X} +
         \bigl(C(1+K_M + \eta K_D) + o_{\eps}\bigr)\eps(s_*)^{\beta},
    \end{equation*}
    which implies the result using that $\eps(s_*)^{\beta} \geq (1-o_{\eps}) e^{\kappa(s_0-s_*)} \eps(s_0)^{\beta}$. This completes the proof.
\end{proof}

\subsection{Proof of \Cref{prop:time-regularity}}

We now want to prove \Cref{prop:time-regularity} via Gronwall's inequality. In order to give the proof, we need some more bounds on the time regularity of the remainder and the mobility.

\begin{lemma}\label{lem:time-regularity-touchdown}
    For a controlled solution and any $s \in [s_0,s_1]$ it holds
    \begin{thmenum}
        \item\thmitemlabel{it:time-regularity-touchdown-1} $|\partial_s U(s,0)| \leq C\bigl(\|\chi^2 \partial_s W\|_{L^2} + (1+K_R)\eps(s)^{\beta} + D_{\eps}(W;s)^{1/2} + |(e_m,e_a,e_{\omega})|\bigr)$;
        \item\thmitemlabel{it:time-regularity-touchdown-2} for $y\in [0,5]$ it holds $|\partial_s \log \mu_{\eps}(y)|\leq C(1+|(e_m,e_a,e_{\omega})|) \frac{\eps^2}{y^2+\eps^2}$ and
        \begin{equation*}
            \big| \partial_s \log H^n(s,y) - \partial_s \log \mu_{\eps}(s,y) \big| \leq \frac{C\eps(s)^2}{y^2 + \eps(s)^2} \bigl((1+|(e_m,e_a,e_{\omega})|)(\Phi_{\omega} + |U(s,y)|) + |\partial_sU(s,y)|\bigr);
        \end{equation*}
        \item\thmitemlabel{it:time-regularity-touchdown-3} for $y\in [0,5]$ it holds $\chi(y)^2|\partial_s U(s,y) - \partial_s U(s,0)| \leq \sqrt{5}\|\chi^2\partial_s W\|_{L^2}$.
    \end{thmenum}
\end{lemma}

\begin{proof}
    \iref{it:time-regularity-touchdown-1}: Differentiating \Cref{eq:U-at-y-0}, we have
    \begin{equation*}
        \langle 1,\psi_m \rangle \partial_s U(s,0) = - \int_0^{\infty} \partial_s W \Theta_m \dd y = -\int_0^2 \partial_s W (1-\bar{\chi})\Theta_m \dd y + \int_0^{\infty} \partial_s W \bar{\chi}\Theta_m \dd y 
    \end{equation*}
    where $\bar{\chi}$ is a smooth cut-off with $\bar{\chi} \equiv 0$ on $[0,1]$ and $\bar{\chi} \equiv 1$ on $[2,\infty)$. Then, we may estimate
    \begin{equation*}
        \Big|\int_0^2 \partial_s W (1-\bar{\chi})\Theta_m \dd y\Big| \leq C\|\partial_sW\|_{L^2(0,2)} \leq \|\chi \partial_sW\|_{L^2}
    \end{equation*}
    and for the second term, we insert \Cref{eq:remainder-equation-sec5}, denoting again $g=\chi_0(H^n-\mu_{\eps})\partial_y^3 \Phi_{\omega}$ and integrate by parts:
    \begin{equation*}
    \begin{split}
        \int_0^{\infty} \partial_s W \bar{\chi}\Theta_m \dd y & = \int_0^{\infty} W\biggl(\biggl(1-\frac{1}{4-2n}\biggr)\bar{\chi} \Theta_m + \frac{1}{4-2n}  \partial_y(y\bar{\chi}\Theta_m) - e_m\bar{\chi}\Theta_m - e_{\ell}y\partial_y(\bar{\chi}\Theta_m)\biggr) \dd y \\
        & \quad - \int_0^{\infty}\bigl(H^n \partial_y^2 W + g \bigr) \partial_y^2(\bar{\chi}\Theta_m) \dd y + \int_0^{\infty} F \bar{\chi} \Theta_m \dd y.
    \end{split}
    \end{equation*}
    Since $\bar{\chi} \Theta_m$ and all its derivatives decay faster than any power, the first integral is bounded by $C(1+|(e_m,e_a,e_{\omega})|)\|W\|_{X} \leq C(1+|(e_m,e_a,e_{\omega})|)K_R\eps^{\beta}$. In the second, we use \Cref{lem:control-estimates-profile} to get $H^n\leq 2\mu_{\eps}$ on $\supp W$ and \Cref{lem:forcing-terms} to estimate
    \begin{equation*}
        \Big|\int_0^{\infty}\bigl(H^n \partial_y^2 W + g \bigr) \partial_y^2(\bar{\chi}\Theta_m) \dd y\Big| \leq CD_{\eps}(W)^{\frac{1}{2}} + C \Bigl(\int_0^{\infty} \frac{g^2}{\mu_0}\rho \dd y\Bigr)^{\frac{1}{2}} \leq CD_{\eps}(W)^{\frac{1}{2}} + C\eps^{\beta}.
    \end{equation*}
    The third term is bounded by $\|F\|_X \|\bar{\chi}\Theta_m\|_{X'} \leq C\eps^{\beta} + C|(e_m,e_a,e_{\omega})|$, see the proof of \Cref{prop:remainder}. If $K_R\eps_1^{\beta}\leq 1$, we may bound $|(e_m,e_a,e_{\omega})|K_R\eps^{\beta}\leq |(e_m,e_a,e_{\omega})|$ and \iref{it:time-regularity-touchdown-1} follows.

    \noindent\iref{it:time-regularity-touchdown-2}: Recalling $\mu_{\eps} = (y^2+\eps^2)^n$, we have
    \begin{equation*}
        |\partial_s \log \mu_{\eps}| = 2n \Big|\frac{\eps^2}{y^2 + \eps^2} \partial_s \log \eps \Big| \leq C(1+|(e_m,e_a,e_{\omega})|)\frac{\eps^2}{y^2 + \eps^2},
    \end{equation*}
    by \Cref{eq:RG-system}. For the second bound, we observe that since
    \begin{equation*}
        \frac{H}{y^2+\eps^2} - 1 = \frac{\eps^2(\Phi_{\omega} + U)}{y^2 + \eps^2} =: \zeta,
    \end{equation*}
    it holds
    \begin{equation*}
        \partial_s \log H^n - \partial_s \log \mu_{\eps} = \frac{n}{1+\zeta} \partial_s \zeta = \frac{n}{1+\zeta} \partial_s\log\eps \Big(\frac{2\eps^2 y^2}{(y^2+\eps^2)^2} (\Phi_{\omega} + U) + \frac{\eps^2}{y^2+\eps^2}\eps \partial_{\eps}\Phi_{\omega}\Big) + \frac{n}{1+\zeta}\frac{\eps^2}{y^2+\eps^2} \partial_s U.
    \end{equation*}
    Now, by \Cref{eq:def-corrector}, we have $|\eps \partial_{\eps}\Phi_{\omega}|\leq 2n\Phi_{\omega}$ recalling that $\partial_y^3\Phi_{\omega} = y/\mu_{\eps}$ and hence
    \begin{equation*}
        \eps\partial_{\eps}\partial_y^3\Phi_{\omega} = -2n \frac{\eps^2}{y^2 + \eps^2}y \mu_{\eps}^{-1}
    \end{equation*}
    and $\Phi_{\omega} = \partial_y\Phi_{\omega} = \partial_y^2\Phi_{\omega} = 0$ at $y=0$ for every $\eps$. This proves \iref{it:time-regularity-touchdown-2}.
    
    \noindent\iref{it:time-regularity-touchdown-3}: Finally, since $\chi$ is nonincreasing, we have
    \begin{equation*}
        \chi(y)^2|\partial_s U(s,y) - \partial_s U(s,0)| = \chi(y)^2 \Big|\int_0^y\partial_s W \dd y'\Big| \leq \int_0^y \chi(y')^2 |\partial_s W|\dd y' \leq \sqrt{5} \|\chi^2\partial_sW\|_{L^2}.
    \end{equation*}
    This completes the proof.
\end{proof}

\begin{proof}[Proof of \Cref{prop:time-regularity}]
    \textbf{Step 1.} Recall that $J = H^n\partial_y^2 W + (H^n-\mu_{\eps}) \partial_y^3 \Phi_{\omega}$. We multiply the remainder equation \Cref{eq:remainder-equation-sec5} by $\chi^4 \partial_s W$ and integrate over $(0,5)$. This gives the identity
    \begin{equation*}
        \|\chi^2\partial_s W\|_{L^2}^2 = \int_0^{5} \chi^4 V \partial_s W \dd y - \int_0^5 \chi^4 \partial_s W \partial_y^2 J \dd y
    \end{equation*}
    where
    \begin{equation*}
        V := \biggl(1-\frac{1}{4-2n}\biggr) W - \frac{1}{4-2n} y \partial_y W - e_m W + e_{\ell}\partial_y(yW) + F.
    \end{equation*}
    In the last integral, we integrate by parts twice, which we may do without boundary terms since $\partial_sW(0) = 0 = J(0)$, so that we obtain
    \begin{equation*}
        \int_0^5 \chi^4 \partial_s W \partial_y^2 J \dd y = \int_0^5 J \partial_y^2(\chi^4\partial_s W) \dd y = \int_0^5 \chi^4 J \partial_s \partial_y^2 W \dd y - I_4,
    \end{equation*}
    where $I_4$ collects all terms with derivatives on $\chi$, see below. Rearranging \Cref{eq:flux-rewritten} for $\partial_y^2 W$, we obtain
    \begin{equation*}
        \partial_y^2 W = \frac{J}{H^n} - \frac{y}{\mu_{\eps}} + \frac{y}{H^n},
    \end{equation*}
    which implies that
    \begin{equation*}
        J \partial_s \partial_y^2 W = \partial_s \Big(\frac{J^2}{2H^n}\Big) - \frac{J^2}{2H^n} \partial_s \log H^n - Jy\Big(\frac{\partial_s \log H^n}{H^n} - \frac{\partial_s \log\mu_{\eps}}{\mu_{\eps}}\Big),
    \end{equation*}
    so that, recalling the definition of $E_{\mathrm{flux}}$ in \Cref{eq:flux-energy}, we have
    \begin{equation*}
        \int_0^5 \chi^4 J \partial_s \partial_y^2 W \dd y = \frac{d}{ds}E_{\mathrm{flux}} - I_1 - I_2.
    \end{equation*}
    All together, we obtain    
    \begin{equation*}
        \frac{d}{ds} E_{\mathrm{flux}} + \|\chi^2\partial_s W\|_{L^2}^2 = I_1 + I_2 + I_3 + I_4,
    \end{equation*}
    with
    \begin{equation*}
    \begin{split}
        I_1 & = \frac{1}{2} \int_0^5 \chi^4 \frac{J^2}{2H^n} \partial_s \log H^n  \dd y, \\
        I_2 & = \int_0^5 \chi^4 Jy\Big(\frac{\partial_s \log H^n}{H^n} - \frac{\partial_s \log\mu_{\eps}}{\mu_{\eps}}\Big) \dd y, \\
        I_3 & = \int_0^5 \chi^4 V\partial_s W \dd y, \\
        I_4 & = \int_0^5 \bigl((\chi^4)'' J + 2(\chi^4)'\partial_y J\bigr)  \partial_sW \dd y. \\
    \end{split}
    \end{equation*}

    We also observe that by \Cref{lem:control-estimates-profile} and $(\eps^2 + K_R\eps^{\beta})^2 \leq 2 (1+K_R^2)\eps^{2\beta}$, we may bound
    \begin{equation}\label{eq:aux-bounds-E-flux}
        \int \frac{J^2}{H^n} \dd y\leq 4 D_{\eps}(W) + C(1+K_R^2)\eps^{2\beta},\quad E_{\mathrm{flux}} \leq 2 D_{\eps}(W) + C(1+K_R^2)\eps^{2\beta}.
    \end{equation}
    Before we do further estimates, we also recall that by \Cref{lem:time-regularity-touchdown}, we obtain
    \begin{equation}\label{eq:aux-bound-time-derivative-U}
        \chi(y)^2|\partial_s U(s,y)| \leq C\bigl( \|\chi^2\partial_s W\|_{L^2} + (1+K_R)\eps^{\beta} + D_{\eps}(W)^{\frac{1}{2}} + |(e_m,e_a,e_{\omega})|\bigr).
    \end{equation}

    \noindent\textbf{Step 2.} We now estimate $I_1$ to $I_4$. The goal is to obtain bounds of the form $|I_j| \leq \gamma_1 E_{\mathrm{flux}} + \Gamma + \delta \|\chi^2\partial_sW\|_{L^2}^2$, with constants
    \begin{equation*}
    \begin{split}
        \gamma_1 & = C\bigl(1 + |(e_m,e_a,e_{\omega})| + (1+K_R)\eps^{\beta} + D_{\eps}(W)^{\frac{1}{2}} + K_T^2 \eps^{2\beta}\bigr), \\
        \Gamma & = C(1+K_T^2\eps^{2\beta}) \bigl(D_{\eps}(W) + (1+K_R^2)\eps^{2\beta}\bigr) + C|(e_m,e_a,e_{\omega})|^2(1+(1+K_R^2)\eps^{2\beta})
    \end{split}
    \end{equation*}
    as this will suffice for applying Gronwall's inequality and improving the bounds since all $K_T$-terms have a factor $\eps^{2\beta}$.

    For $I_1$, we may use \Cref{lem:time-regularity-touchdown} and $\tfrac{\eps^2(\Phi_{\omega}+U)}{y^2 + \eps^2} \leq C$ on $[0,5]$ uniformly in $0<\eps\leq 1$ to obtain
    \begin{equation*}
        |\partial_s \log H^n| \leq C(1+|(e_m,e_a,e_{\omega})|) + C|\partial_s U| \leq C(1+|(e_m,e_a,e_{\omega})|) + C|\partial_s U(s,0)| +  C|\partial_s U(s,y) - \partial_s U(s,0)|.
    \end{equation*}
    In particular, by \Cref{lem:time-regularity-touchdown} and \Cref{eq:aux-bounds-E-flux} and since $E_{\mathrm{flux}}\leq K_T^2\eps^{2\beta}$ for a controlled solution, we get the estimate
    \begin{equation*}
    \begin{split}
        |I_1| & \leq C\bigl(1 + |(e_m,e_a,e_{\omega})| + \|\chi^2\partial_sW\|_{L^2} + (1+K_R)\eps^{\beta} + D_{\eps}(W)^{\frac{1}{2}} \bigr) E_{\mathrm{flux}} + C\|\chi^2 \partial_sW\|_{L^2} \int_0^5\chi^4 \frac{J^2}{H^n} \dd y \\
        & \leq \frac{1}{8} \|\chi^2\partial_sW\|_{L^2}^2 + C\bigl(1 + |(e_m,e_a,e_{\omega})| + (1+K_R)\eps^{\beta} + D_{\eps}(W)^{\frac{1}{2}} + K_T^2\eps^{2\beta} \bigr) E_{\mathrm{flux}} \\
        & \quad + CK_T^2 \eps^{2\beta} \bigl(D_{\eps}(W) + (1+K_R^2)\eps^{2\beta}\bigr) \\
        & \leq \gamma_1 E_{\mathrm{flux}} + \Gamma + \frac{1}{8} \|\chi^2\partial_s W\|_{L^2}^2.
    \end{split}
    \end{equation*}

    For the term $I_2$, we write
    \begin{equation*}
    \begin{split}
        \Big|\frac{\partial_s \log H^n}{H^n} - \frac{\partial_s \log\mu_{\eps}}{\mu_{\eps}}\Big| & = \Big|\frac{1}{H^n}\bigl(\partial_s \log H^n - \partial_s \log \mu_{\eps}\bigr) + \partial_s \log\mu_{\eps} \Big(\frac{1}{H^n} - \frac{1}{\mu_{\eps}}\Big)\Big| \\
        & \leq \frac{C}{H^n} \frac{\eps^2}{y^2+\eps^2}\bigl((1+|(e_m,e_a,e_{\omega})|)(\Phi_{\omega} + |U|) + |\partial_s U| \bigr),
    \end{split}
    \end{equation*}
    where we used \Cref{lem:time-regularity-touchdown} and $\big|\tfrac{1}{H^n} - \tfrac{1}{\mu_{\eps}}\big| \leq \tfrac{1}{H^n}\tfrac{\eps^2(\Phi_{\omega} + |U|)}{y^2 + \eps^2}$. Since $\Phi_{\omega} \leq Cy^2$ and $|U| \leq CK_R\eps^{\beta}$ on $[0,5]$, and by \Cref{eq:aux-bound-time-derivative-U}, we get the estimate
    \begin{equation*}
    \begin{split}
        |I_2| & \leq C\bigl(1+|(e_m,e_a,e_{\omega})|\Bigr) \eps^2 \int_0^5 \chi^2 \frac{|J|y}{H^n} \frac{y^2}{y^2 + \eps^2} \dd y \\
        & \quad + C\Bigl((1+|(e_m,e_a,e_{\omega})|)(1+K_R)\eps^{\beta} + \|\chi^2\partial_sW\|_{L^2} + D_{\eps}(W)^{\frac{1}{2}} + |(e_m,e_a,e_{\omega})| \Bigr) \int_0^5 \chi^2 \frac{|J|y}{H^n} \frac{\eps^2}{y^2 + \eps^2} \dd y.
    \end{split}
    \end{equation*}
    For the first term, we estimate $\tfrac{y^2}{y^2 + \eps^2} \leq 1$ uniformly in $\eps$. Using Cauchy--Schwarz, it then holds
    \begin{equation*}
    \begin{split}
        \int_0^5 \chi^2 \frac{|J|y}{H^n} \frac{y^2}{y^2 + \eps^2} \dd y & \leq \Bigl(\int_0^5 \frac{y^2}{H^n} \dd y\Bigr)^{\frac{1}{2}} E_{\mathrm{flux}}^{\frac{1}{2}} \leq C E_{\mathrm{flux}}^{\frac{1}{2}} \\
        \int_0^5 \chi^2 \frac{|J|y}{H^n} \frac{\eps^2}{y^2 + \eps^2} \dd y & \leq \Bigl(\int_0^5 \frac{y^2}{H^n} \frac{\eps^4}{(y^2 + \eps^2)^2} \dd y\Bigr)^{\frac{1}{2}} E_{\mathrm{flux}}^{\frac{1}{2}} \leq C \eps^{\frac{3-2n}{2}} E_{\mathrm{flux}}^{\frac{1}{2}},
    \end{split}
    \end{equation*}
    by a similar computation as in \Cref{eq:some-scaled-integral-we-need-again}. We conclude by Young's inequality with $\eps^4\leq \eps^{2\beta}$ and $\eps^{(3-2n)/2} \leq 1$ that
    \begin{equation*}
        |I_2| \leq \gamma_1 E_{\mathrm{flux}} + \Gamma + \frac{1}{8} \|\chi^2\partial_s W\|_{L^2}^2.
    \end{equation*}

    For $I_3$, we note that
    \begin{equation*}
        |I_3| \leq \|\chi^2\partial_s W\|_{L^2} \|\chi^2V\|_{L^2} \leq \frac{1}{4}\|\chi^2\partial_s W\|_{L^2}^2 + \|\chi^2V\|_{L^2}^2
    \end{equation*}
    and we discuss $\|\chi^2V\|_{L^2}^2$ below, since it also appears in $I_4$, for which we use $|(\chi^4)''| \leq C\chi^2$ and $|(\chi^4)'| \leq C\chi^2$ to estimate
    \begin{equation*}
        |I_4| \leq C\int_0^5 \bigl(\chi^2 |J| + \chi^3 |\partial_y J|\bigr) |\partial_s W| \dd y \leq \frac{1}{16} \|\chi^2\partial_sW\|_{L^2}^2 + C \int_0^5 J^2 \dd y + C\int_0^5 \chi^2 |\partial_y J|^2 \dd y. 
    \end{equation*}
    Since $H^n \leq C$ on $[0,5]$ and \Cref{eq:aux-bounds-E-flux}, we get
    \begin{equation*}
        \int_0^5 J^2 \dd y \leq C \int_0^5 \frac{J^2}{H^n} \dd y \leq C\bigl(D_{\eps}(W) + (1+K_R^2) \eps^{2\beta}\bigr).
    \end{equation*}
    For the second integral, we integrate by parts with $J(0) = 0$ and $\supp \chi \subset [0,5]$ to get
    \begin{equation*}
    \begin{split}
        \int_0^5 \chi^2 |\partial_y J|^2 \dd y & = - \int_0^5 \chi^2 J\partial_y^2 J \dd y - \int_0^5 (\chi^2)' J \partial_y J \dd y \\
        & \leq \delta \int_0^5 \chi^4 |\partial_y^2 J|^2 \dd y + \frac{1}{2} \int_0^5 \chi^2 |\partial_y J|^2 \dd y + C_{\delta} \int J^2 \dd y.
    \end{split}
    \end{equation*}
    Now we absorb the second term and use $\partial_y^2 J = V - \partial_sW$ to obtain
    \begin{equation*}
        \int_0^5 \chi^2 |\partial_y J|^2 \dd y \leq 4 \delta\bigl(\|\chi^2\partial_sW\|_{L^2}^2 + \|\chi^2V\|_{L^2}^2\bigr) + C_{\delta} \int J^2 \dd y.
    \end{equation*}
    Choosing $\delta \leq \frac{1}{64}$, we get
    \begin{equation*}
        |I_3| + |I_4| \leq \frac{3}{8} \|\chi^2\partial_s W\|_{L^2}^2 + C \|\chi^2V\|_{L^2}^2 + C\bigl(D_{\eps}(W) + (1+K_R^2) \eps^{2\beta}\bigr).
    \end{equation*}
    It remains to bound $\|\chi^2V\|_{L^2}^2$. For this, recall that by \Cref{eq:aux-bound-chi-V}, by \Cref{lem:flux-and-derivative-at-zero} and by \Cref{def:controlled}, we may bound
    \begin{equation*}
    \begin{split}
        \|\chi V\|_{L^2}^2 & \leq C(1+|(e_m,e_a,e_{\omega})|^2)\bigl(\|\chi^2 W\|_{L^2}^2 + \|\chi^2\partial_y W\|_{L^2}^2\bigr) + C\eps^{2\beta} + C |(e_m,e_a,e_{\omega})|^2 \\
        & \leq C(1+|(e_m,e_a,e_{\omega})|^2)\bigl( (1+K_R^2)\eps^{2\beta} + E_{\mathrm{flux}} \bigr) + C |(e_m,e_a,e_{\omega})|^2,
    \end{split}
    \end{equation*}
    which completes the bound
    \begin{equation*}
        |I_3| + |I_4| \leq \frac{3}{8} \|\chi^2\partial_s W\|_{L^2}^2 + \gamma_1 E_{\mathrm{flux}} + \Gamma.
    \end{equation*}

    \noindent\textbf{Step 3.} Collecting all the bounds, we obtain
    \begin{equation}\label{eq:diff-ineq-E-flux}
        \frac{d}{ds}E_{\mathrm{flux}} + \frac{1}{4} \|\chi^2\partial_s W\|_{L^2}^2 \leq \gamma_1 E_{\mathrm{flux}} + \Gamma.
    \end{equation}
    We multiply by $\eps^{-2\beta}$, enlarging the constant $\gamma_1$, to get
    \begin{equation*}
        \frac{d}{ds}\bigl(\eps^{-2\beta}E_{\mathrm{flux}}\bigr) + \frac{1}{4} \eps^{-2\beta} \|\chi^2\partial_s W\|_{L^2}^2 \leq \gamma_1 \eps^{-2\beta}E_{\mathrm{flux}} + \eps^{-2\beta}\Gamma.
    \end{equation*}
    Using the integral bounds for $|(e_m,e_a,e_{\omega})|^2$ and $D_{\eps}(W)$ of \Cref{def:controlled}, we get
    \begin{equation*}
        \int_{\sigma-1}^{\sigma} \gamma_1 \dd s \leq C + o_{\eps}, \qquad \int_{\sigma-1}^{\sigma} \eps^{-2\beta} \Gamma \dd s \leq C\bigl(K_D^2 + K_R^2 + K_M^2 + 1\bigr) + o_{\eps},
    \end{equation*}
    where we note that the $K_T$-parts all appear with a factor $\eps_1^{2\beta}\leq o_{\eps}$.

    Now we can apply Gronwall's inequality: let $s_0 \leq s' \leq s \leq s_1$ with $s-s' \leq 2$. Multiplying \Cref{eq:diff-ineq-E-flux} by $\exp\bigl(-\int_{s'}^{s}\gamma_1 \dd \sigma'\bigr)$ and integrating over $[s',s]$ gives, together with the integral bounds for $\Gamma$,
    \begin{equation*}
    \begin{split}
        \frac{E_{\mathrm{flux}}(s)}{\eps(s)^{2\beta}} + \frac{1}{4} \int_{s'}^{s} \eps^{-2\beta} \|\chi^2\partial_sW\|_{L^2}^2 \dd \sigma' & \leq \exp\bigl(\int_{s'}^{s}\gamma_1 \dd \sigma'\bigr) \Bigl(\frac{E_{\mathrm{flux}}(s')}{\eps(s')^{2\beta}} + \int_{s'}^s \eps^{-2\beta}\Gamma \dd \sigma' \Bigr) \\
        & \leq C \frac{E_{\mathrm{flux}}(s')}{\eps(s')^{2\beta}} + C\bigl(K_D^2 + K_R^2 + K_M^2 + 1\bigr) + o_{\eps}.
    \end{split}
    \end{equation*}
    It remains, for given $\sigma \in [s_0,s_1]$ to find $s' \leq \sigma-1$ with $s' \geq \max\{s_0,\sigma-1\}$ at which $\eps^{-2\beta} E_{\mathrm{flux}}$ is bounded independently of $K_T$. If $\sigma < s_0 +2$, we take $s' = s_0$ and use the assumption. If $\sigma \geq s_0+2$, then by \Cref{eq:aux-bounds-E-flux} and \Cref{def:controlled}, we get
    \begin{equation*}
        \int_{\sigma-2}^{\sigma-1} \frac{E_{\mathrm{flux}}}{\eps^{2\beta}} \dd s \leq 2 \Dcal(W;\sigma-1) + C(1+K_R^2) \leq 2 K_D^2 + C(1+K_R^2),
    \end{equation*}
    and since the interval has length one and we are integrating over a continuous function, there must be $s'\in [\sigma-2,\sigma-1]$ with
    \begin{equation*}
        \frac{E_{\mathrm{flux}}(s')}{\eps(s')^{2\beta}} \leq 2 K_D^2 + C(1+K_R^2).
    \end{equation*}
    In both cases, we obtain the bound of \Cref{prop:time-regularity}.
\end{proof}

\section{The exterior region}\label{sec:exterior}

In this section, we prove \Cref{prop:exterior-region} which concerns the behaviour of the film at distances $|x|\gg \ell$ far away from the touchdown region. For $y = x/\ell \gg 1$, the weight is small, so the estimates in $X$ are not sufficient. However, we may use that for $5\ell \leq |x|\leq \tfrac{r_0}{16}$ the film stays close to the parabola $a_0x^2$ and for $|x|\geq \tfrac{r_0}{32}$ it is positive and smooth.

Since the parabola $a_0x^2$ is a stationary solution of \Cref{eq:thin-film-equation}, the function $g=h-a_0x^2$ satisfies
\begin{equation*}
    \partial_t g + \partial_x\bigl(h^n \partial_x^3g\bigr) = 0.
\end{equation*}
We now consider $g$ on the interval $(r,2r)$ and assume that $h \sim a_0x^2$ there. Then $h^n\sim a_0^nr^{2n}$, so the equation changes $g$ at the rate $a_0^n r^{2n-4}$. So on time intervals shorter than $r^{4-2n}/a_0^n$, $g$ only changes little. We make this quantitative in \Cref{lem:annuli-compare}, where we show that the change of $g$ indeed is small on time intervals of size $r^{4-2n}/a_0^n$.

Now recall that $\tau = m/\omega$ is the time which remains until the touchdown and $\tau = \ell^{4-2n}/a^n$. In particular,
\begin{equation*}
    \tau \Big(\frac{r^{4-2n}}{a_0^n}\Big)^{-1} = \Big(\frac{a_0}{a}\Big)^n\Big(\frac{\ell}{r}\Big)^{4-2n},
\end{equation*}
which is small for $r \gg \ell$. So far outside the self-similar region, the film changes only very slowly.

In order to make this precise, let $Y_* \geq 10$ be a large number, which we will fix in the proof of \Cref{prop:exterior-region}. Then we fix $r \leq \tfrac{r_0}{32}$. As long as $r\leq Y_*\ell$, we can then use the remainder equation to show that $g$ is small. For $r\geq Y_* \ell$, we use that $g$ barely moves.

For $|x|\geq \tfrac{r_0}{32}$, the film is not close to the parabola, but it is positive and smooth at the initial time, and we show, using the standard regularity theory for parabolic equations \cite{amann1993FunctionSpacesDifferentialOperatorsandNonlinearAnalysis}, that it stays so because the whole time interval is short.

\subsection{Bounds on annuli}

In order to measure $g$ on the interval $(r,2r)$, we define
\begin{equation*}
    d_r(t) = \frac{1}{a_0} \sum_{k=0}^{4} r^{k-\frac{5}{2}} \|\partial_x^k g(t)\|_{L^2(r,2r)},
\end{equation*}
which is the object from \Cref{eq:annuli-bound-prop} and the corresponding bound reads $C_Sd_r\leq \eta$ for $5\ell \leq r \leq \tfrac{r_0}{32}$. To obtain quantitative bounds, we also introduce
\begin{equation*}
    \hat{d}_r(t) = \frac{1}{a_0} \sum_{k=0}^{4} r^{k-\frac{5}{2}} \|\partial_x^k g(t)\|_{L^2(r/2,4r)},
\end{equation*}
which satisfies $\hat{d}_r \leq C\bigl( d_{r/2} + d_r + d_{2r}\bigr)$. Note that both quantities are scale invariant, see \Cref{rem:control-to-parabola}. 

\begin{lemma}\label{lem:annuli-compare}
    There are constants $\delta_0 > 0$ and $C>0$, which depend only on $n$, such that for any smooth solution $h$ of \Cref{eq:thin-film-equation} which is positive on $[t_1,t_2]\times \Tbb$ the following holds: let $r>0$ be such that
    \begin{equation*}
        t_2-t_1 \leq \frac{r^{4-2n}}{a_0^n} \quad \text{and} \quad \sup_{t\in [t_1,t_2]} \hat{d}_r(t) \leq \delta_0.
    \end{equation*}
    Then
    \begin{equation*}
        \sup_{t\in [t_1,t_2]} d_r(t) \leq C\hat{d}_r(t_1) + C \Big(\frac{a_0^n(t_2-t_1)}{r^{4-2n}}\Big)^{\frac{1}{2}} \sup_{t\in [t_1,t_2]} \hat{d}_r(t).
    \end{equation*}
\end{lemma}

\begin{proof}
    We first rescale everything: let
    \begin{equation*}
        x = r\xi, \qquad t = t_1 + \frac{r^{4-2n}}{a_0^n}\tilde{t}, \quad h = a_0r^2 \tilde{h}, \quad g = a_0r^2 \tilde{g},
    \end{equation*}
    then $\tilde{h} = \tilde{g} + \xi^2$ and in these variables we have
    \begin{equation*}
        d_r = \sum_{k=0}^{4} \|\partial_{\xi}^k \tilde{g}\|_{L^2(1,2)}, \qquad \hat{d}_r  = \sum_{k=0}^{4} \|\partial_{\xi}^k \tilde{g}\|_{L^2(1/2,4)}.
    \end{equation*}
    We now drop the tildes. Then $g$ and $h = \xi^2 + g$ solve
    \begin{equation*}
        \partial_t g+ \partial_{\xi}\bigl(h^n\partial_{\xi}^3g\bigr) = 0, \qquad \partial_t h+ \partial_{\xi}\bigl(h^n\partial_{\xi}^3h\bigr) = 0
    \end{equation*}
    on $[0,\tilde{t}_2]$ with $\tilde{t}_2 = a_0^n(t_2-t_1)/r^{4-2n} \leq 1$. Let
    \begin{equation*}
        \delta = \sup_{t\in [0,\tilde{t}_2]} \sum_{k=0}^{4} \|\partial_{\xi}^k g(t)\|_{L^2(1/2,4)} \leq \delta_0.
    \end{equation*}

    By the Sobolev inequality, it holds $|\partial^k_{\xi}g(t,\xi)|\leq C\delta$ for $\xi \in (1/2,4)$ and $0\leq k \leq 3$. Since $\tfrac{1}{4}\leq \xi^2 \leq 16$, we may choose $\delta_0$ so small that
    \begin{equation*}
        \frac{1}{8} \leq h \leq 17, \quad |\partial^k_{\xi}h^n(t,\xi)| \leq C \text{ for } 0\leq k \leq 3,\quad \|\partial_{\xi}^4 h^n(t)\|_{L^2(1/2,4)} \leq C.
    \end{equation*}

    Now let $\bar{\chi} \in C^{\infty}_c\bigl((1/2,4)\bigr)$ be a cut-off with $\bar{\chi} \equiv 1$ on $[1,2]$. Then by standard interpolation techniques, we get for $q\in \{1,2\}$, $0\leq k\leq 4$ and $0<\lambda \leq 1$ that
    \begin{equation*}
        \|\bar{\chi}^q \partial^{k+1}_{\xi} g\|_{L^2(1/2,4)}^2 \leq \lambda \|\bar{\chi}^2 \partial^{k+2}_{\xi} g\|_{L^2(1/2,4)}^2 + C_{\lambda}\|\partial^k_{\xi} g\|^2_{L^2(1/2,4)}.
    \end{equation*}

    We want to use this in the local energy-dissipation identity for $\partial^k_{\xi} g$, which we obtain by multiplying the equation by $\bar{\chi}^4\partial^k_{\xi} g$ and integrating by parts:
    \begin{equation*}
        \frac{1}{2} \frac{d}{dt} \int \bar{\chi}^4 |\partial^k_{\xi} g|^2 \dd \xi = \int \partial_{\xi} \bigl(\bar{\chi}^4\partial^k_{\xi} g\bigr) \partial^k_{\xi} \bigl(h^n \partial^3_{\xi} g\bigr) \dd \xi = \sum_{i=0}^{k} \binom{k}{i} I_i,
    \end{equation*}
    with
    \begin{equation*}
        I_i = \int \bigl(\bar{\chi}^4 \partial^{k+1}_{\xi} g + 4\bar{\chi}^3\bar{\chi}' \partial^k_{\xi} g\bigr)\partial^k_{\xi} (h^n) \partial^{k+3-i}_{\xi} g \dd \xi.
    \end{equation*}
    We now estimate the terms one by one using the bounds above. For $I_0$, we integrate by parts:
    \begin{equation*}
    \begin{split}
        I_0 & = - \int \bar{\chi}^4 h^n|\partial^{k+2}_{\xi} g|^2 \dd \xi - \int \bigl(8\bar{\chi}^3\bar{\chi}'h^n + \bar{\chi}^4 \partial_{\xi} (h^n)\bigr) \partial^{k+1}_{\xi} g\partial^{k+2}_{\xi} g \dd \xi\\
        & \quad - \int \bigl((4\bar{\chi}^3\bar{\chi}')' h^n + 4 \bar{\chi}^3\bar{\chi} \partial_{\xi}(h^n)\bigr) \partial^k_{\xi} g \partial^{k+2}_{\xi} g \dd \xi \\
        & \leq - 8^{-n}\|\bar{\chi}^2 \partial^{k+2}_{\xi} g\|^2_{L^2(1/2,4)} + C\bigl(\|\bar{\chi}\partial^{k+1}_{\xi} g \|_{L^2(1/2,4)} + \|\partial^{k}_{\xi} g\|_{L^2(1/2,4)} \bigr)\|\bar{\chi}^2\partial^{k+2}_{\xi} g\|_{L^2(1/2,4)},
    \end{split}
    \end{equation*}
    where we have used $|(\bar{\chi}^3\bar{\chi}')'| \leq C \bar{\chi}^2$. Since $\partial^{i}_{\xi}(h^n)$ is bounded, we get for $1\leq i \leq 3$
    \begin{equation*}
        |I_i| \leq C\bigl(\|\bar{\chi}^2\partial^{k+1}_{\xi} g \|_{L^2(1/2,4)} + \|\partial^{k}_{\xi} g\|_{L^2(1/2,4)} \bigr)\bigl( \|\bar{\chi}^2\partial^{k+2}_{\xi} g \|_{L^2(1/2,4)}  + \|\bar{\chi}\partial^{k+1}_{\xi} g \|_{L^2(1/2,4)} + \|\partial^{k}_{\xi} g\|_{L^2(1/2,4)} \bigr).
    \end{equation*}
    Finally, $I_4$ only appears for $k=4$ and since $|\partial_{\xi}^3g|\leq C\delta$ and $\partial_{\xi}^4(h^n)$ is bounded in $L^2$, we get
    \begin{equation*}
        |I_4| \leq C\delta \bigl(\|\bar{\chi}^2\partial^{5}_{\xi} g \|_{L^2(1/2,4)} + \delta\bigr).
    \end{equation*}
    Using the interpolation inequality and $\|\partial^{k}_{\xi} g \|_{L^2(1/2,4)} \leq \delta$, we get
    \begin{equation*}
        \frac{d}{dt}\int \bar{\chi}^4 |\partial^k_{\xi} g|^2 \dd \xi + 8^{-n}\|\bar{\chi}^2 \partial^{k+2}_{\xi} g\|^2_{L^2(1/2,4)} \leq C\delta^2, \quad \text{for } 0\leq k \leq 4.
    \end{equation*}
    Integrating in time and summing over $k$, we get
    \begin{equation*}
        d_r(t)^2 \leq 5 \sum_{k=0}^4 \int \bar{\chi}^4 |\partial^k_{\xi} g(t)|^2 \dd \xi \leq 5 \sum_{k=0}^4 \int \bar{\chi}^4 |\partial^k_{\xi} g(0)|^2 \dd \xi + C\tilde{t}_2 \delta^2 \leq 5 \hat{d}_r(0)^2 + C\tilde{t}_2\delta^2,
    \end{equation*}
    which in the original variables is exactly the bound we wanted to prove.
\end{proof}

\subsection{The far-field regularity}

We also need bounds in the far-field region, where we no longer control the dynamics by the remainder equation, but the solution there is positive. There, we rely on standard parabolic regularity theory and we refer to \cite[Secs.~10-12]{amann1993FunctionSpacesDifferentialOperatorsandNonlinearAnalysis}. For convenience, we recall the most important ideas: if $h \geq c_1 >0$, the symbol of the principal part $h^n\partial_x^4$ satisfies $h^n\xi^4 \geq c_1^n \xi^4$, so that the principal part is normally elliptic. Hence the theory of quasilinear parabolic problems of \cite{amann1993FunctionSpacesDifferentialOperatorsandNonlinearAnalysis} applies: the solution is smooth for positive times and the regularity of the initial value is preserved. The higher-order estimates can be obtained via bootstrapping. We state the resulting regularity results in the local form in which we need them later.

\begin{lemma}\label{prop:local-regularity}
    Let $I= (x_0,x_1)$ be a bounded interval and $I' \subset (x_0+\varrho,x_1-\varrho)$ for some $\varrho > 0$. Let $k\geq 2$ be an integer, let $t_1 >0$ and let $h$ be a smooth solution of \Cref{eq:thin-film-equation} on $[0,t_1] \times I$ for $h_0\in C^{\infty}(I)$ with
    \begin{equation*}
        c_1 \leq h \leq C_1 \text{ on } [0,t_1] \times I.
    \end{equation*}
    \begin{thmenum}
        \item\thmitemlabel{it:reg-propagation} We have $\sup_{t\in[0,t_1]}\|h(t)\|_{H^k(I')}\leq C$, where $C$ depends only on $n$, $k$, $c_1$, $C_1$, $\varrho$, $|I|$, and $\|h(0)\|_{H^k(I)}$.
        \item\thmitemlabel{it:reg-smoothing} For every $t_0\in(0,t_1]$ we have $\sup_{t\in[t_0,t_1]}\|h(t)\|_{H^k(I')}\leq C$, where $C$ depends only on $n$, $k$, $c_1$, $C_1$, $\varrho$, $|I|$, and $t_0$.
    \end{thmenum}
\end{lemma}

We also need the following bounds, the first of which is \cite[Lem.~2.1]{bernis1990-01JournalofDifferentialEquations}.

\begin{lemma}\label{lem:aux-bounds-parabolic}
    Let $0< \varrho \leq \tfrac{1}{2}$, $c>0$ and $K\geq1$. There are constants $\bar{t}>0$ and $C>0$, which depend only on $n$, $\varrho$, $c$, and $K$ such that for any smooth positive solution $h$ of \Cref{eq:thin-film-equation} on $[0,t_1]$ with $t_1 \leq \bar{t}$ and
    \begin{equation*}
        \|h(0)\|_{H^1} \leq K, \quad h(0) \geq c, \quad \text{and} \quad \sum_{k=0}^{5} |\partial_x^kh(0,x)| \leq K, \quad \varrho\leq |x|\leq \pi,
    \end{equation*}
    it holds
    \begin{thmenum}
        \item $\|h(t) - h(0)\|_{L^{\infty}(\Tbb)} \leq Ct^{1/8}$;
        \item $h(t) \geq \tfrac{1}{2}c$ for $\varrho \leq |x| \leq \pi$ and $\|h(t)\|_{H^5(\{2\varrho \leq |x|\leq\pi\})} \leq C$;
        \item $\|h(t) - h(0)\|_{H^4(\{2\varrho \leq |x|\leq\pi\})} \leq Ct^{1/40}$.
    \end{thmenum}
\end{lemma}

\begin{proof}
    The second bound is an immediate consequence of the first bound for times $\bar{t}$ sufficiently small. The third bound then follows from the interpolation
    \begin{equation*}
        \|v\|_{H^4(I')} \leq C\|v\|^{1/5}_{L^2(I')}\|v\|_{H^5(I')}^{4/5} \leq Ct^{1/40}.
    \end{equation*}
    This completes the proof.
\end{proof}

\subsection{Proof of \Cref{prop:exterior-region}}

Before we prove \Cref{prop:exterior-region}, we need one more auxiliary lemma.

\begin{lemma}\label{lem:hat-d-oeps}
    Let the solution be controlled on $[s_0,s_1]$ and assume \iref{it:ass-1} and $K_0r_0^2 \leq \tfrac{1}{4}a_0$. Then for every $s\in [s_0,s_1]$ and $t=t(s)$ it holds
    \begin{equation*}
        \hat{d}_r(t) = o_{\eps} \quad \text{for every } \tfrac{5}{2}\ell(s) \leq r \leq Y_*\ell(s).
    \end{equation*}
\end{lemma}

\begin{proof}
    We fix $s_* \in [s_0,s_1]$ and $r = Y \ell(s_*)$ with $\tfrac{5}{2} \leq Y \leq Y_*$ and let $s_- = \max\{s_0,s_*-1\}$. Considering the solution for $s\in [s_-,s_*]$ and $x\in [r/8,16r]$ in the variables of the proof of \Cref{lem:annuli-compare} with $t_1 = t(s_-)$, we have $\xi \in I = [1/8,16]$ and $\tilde{t} \in [0,\tilde{t}_*]$. By \Cref{cor:control-estimates-modulation}, we have
    \begin{equation*}
        \log \frac{\ell(s)}{\ell(s_*)} = \frac{s_*-s}{4-2n} - \int_s^{s_*} e_{\ell} \dd \sigma \in [-o_{\eps},\tfrac{1}{2} + o_{\eps}],
    \end{equation*}
    which implies $\tfrac{1}{2} \leq \tfrac{\ell(s)}{\ell(s_*)} \leq 2$. In particular, for $x\in [r/8,16r]$, it holds
    \begin{equation*}
        y = \frac{x}{\ell(s)} \in [\tfrac{Y}{16},32Y] \subset [\tfrac{5}{32},32 Y_*], \qquad \frac{Y}{2} \leq \frac{r}{\ell(s)} \leq 2Y,
    \end{equation*}
    hence $y$ lies in the self-similar region away from the touchdown. For $\eps_1$ small, we have $32Y_*\ell \leq \tfrac{r_0}{32}$ so that $\chi_0\equiv 1$ there. Finally,
    \begin{equation*}
        \frac{d\tilde{t}}{ds} = \frac{a_0^n}{r^{4-2n}} \tau = \Big(\frac{a_0}{a}\Big)^n\Big(\frac{\ell(s)}{r}\Big)^{4-2n},
    \end{equation*}
    which, by the previous estimates, $Y \geq \tfrac{5}{2}$ and $\tfrac{a_0}{2} \leq a \leq 2a_0$ (see \Cref{def:controlled}), implies that
    \begin{equation*}
        \frac{1}{2}(2Y_*)^{-(4-2n)} \leq \frac{d\tilde{t}}{ds} \leq 2,
    \end{equation*}
    so that
    \begin{equation*}
        \tilde{t}_* \leq 2, \quad \text{and} \quad \tilde{t}_* \geq \frac{1}{2}(2Y_*)^{-(4-2n)} \quad \text{if }s_*-s_0 \geq 1.
    \end{equation*}

    We now show that
    \begin{equation}\label{eq:g-H1-bound-oeps}
        \delta^2 := \sup_{\tilde{t} \in [0,\tilde{t}_*]} \|\tilde{g}\|^2_{H^1(I)} + \int_0^{\tilde{t}_*} \|\tilde{g}\|^2_{H^3(I)} \dd \tilde{t} = o_{\eps}.
    \end{equation}

    For this, note that for $g=h-a_0x^2 = m + (a-a_0)x^2 + \Psi + mU$, we have
    \begin{equation*}
        \tilde{g} = \frac{m}{a_0r^2} + \Big(\frac{a}{a_0}-1\Big) \xi^2 + \frac{\Psi(r\xi;m,a,\omega)}{a_0r^2} + \frac{m}{a_0r^2}U(s,r\xi/\ell).
    \end{equation*}
    We now estimate the four terms on $I$ at a fixed time $s\in [s_-,s_*]$. We repeatedly use $\ell/r\leq 1$. For the first term, since $m=a\ell^2\eps^2$, we obtain
    \begin{equation*}
        \Big|\frac{m}{a_0r^2}\Big| \leq C\eps^2.
    \end{equation*}
    For the second term, by \Cref{cor:control-estimates-modulation}, we have
    \begin{equation*}
        \Big|\Big(\frac{a}{a_0}-1\Big) \xi^2\Big| \leq o_{\eps} \xi^2.
    \end{equation*}
    For the third term and $0\leq k\leq 5$, we use $\omega \ell^{2-2n} = a^{n+1}\eps^2$ to obtain
    \begin{equation*}
        \Big|\partial_{\xi}^k\frac{\Psi(r\xi;m,a,\omega)}{a_0r^2}\Big| = \frac{r^{k-2}}{a_0}|(\partial_x^k\Psi)(r\xi;m,a,\omega)| \leq C\frac{\omega}{a^{n+1}} r^{2-2n} = C \Big(\frac{r}{\ell}\Big)^{2-2n} \eps^2 \leq C Y_*^{2-2n}\eps^2.
    \end{equation*}
    Finally, for the last term $g_4 := \tfrac{m}{a_0r^2}U(s,r\xi/\ell)$ we have
    \begin{equation*}
        \partial_{\xi}\frac{m}{a_0r^2}U(s,r\xi/\ell) = \tfrac{m}{a_0r^2}\tfrac{r}{\ell} W(s,\tfrac{r\xi}{\ell}).
    \end{equation*}
    Substituting $y = \tfrac{r\xi}{\ell}\in [\tfrac{5}{32},32Y_*]$ and using $m = a\ell^2\eps^2$:
    \begin{equation*}
    \begin{split}
        \|g_4\|_{L^2(I)} & = \frac{m}{a_0r^2} \Bigl(\frac{\ell}{r}\Bigr)^{\frac{1}{2}} \|U\|_{L^2(\frac{r}{8\ell},\frac{16r}{\ell})} = \frac{a}{a_0} \Bigl(\frac{\ell}{r}\Bigr)^{\frac{5}{2}} \eps^2 \|U\|_{L^2(\frac{r}{8\ell},\frac{16r}{\ell})} \leq 2 \eps^2 \|U\|_{L^2(\frac{5}{32},32Y_*)}, \\
        \|\partial_{\xi}g_4\|_{L^2(I)} & = \frac{m}{a_0r^2} \Bigl(\frac{r}{\ell}\Bigr)^{\frac{1}{2}} \|W\|_{L^2(\frac{r}{8\ell},\frac{16r}{\ell})} = \frac{a}{a_0} \Bigl(\frac{\ell}{r}\Bigr)^{\frac{3}{2}} \eps^2 \|W\|_{L^2(\frac{r}{8\ell},\frac{16r}{\ell})} \leq 2 \eps^2 \|W\|_{L^2(\frac{5}{32},32Y_*)}.
    \end{split}
    \end{equation*}
    On $[0,32Y_*]$, we have $|U|\leq CK_R\eps^{\beta}$ by \Cref{lem:control-estimates-profile}. Moreover, the weight $\rho$ is bounded below on $[\tfrac{5}{32},32Y_*]$, so that $\|W\|_{L^2(\frac{5}{32},32Y_*)}\leq C\|W\|_X\leq CK_R\eps^{\beta}$ by \Cref{def:controlled}. Hence
    \begin{equation*}
        \|g_4\|_{H^1(I)} \leq CK_R\eps^{2+\beta} .
    \end{equation*}
    Summing these bounds, we get $\delta = o_{\eps}$. In particular, for $\eps_1$ small, we have
    \begin{equation*}
        0 < c_1 \leq \tilde{h} = \xi^2 + \tilde{g} \leq C_1
    \end{equation*}
    on $[0,\tilde{t}_*] \times I$. We may thus apply \Cref{prop:local-regularity} with $I' = [1/2,4]\subset I$ to obtain $\|\tilde{h}(\tilde{t}_*)\|_{H^5(I')}\leq C$. Note that $\|\tilde{h}_0\|_{H^5(I)} \leq C$ by \iref{it:ass-1}. Therefore also $\|\tilde{g}\|_{H^5(I')} \leq C$. By interpolation and \Cref{eq:g-H1-bound-oeps}, we have
    \begin{equation*}
        \hat{d}_r(t(s_*)) \leq C \|\tilde{g}(\tilde{t}_*)\|_{H^4(I')} \leq C \|\tilde{g}(\tilde{t}_*)\|_{L^2(I')}^{1/5}\|\tilde{g}(\tilde{t}_*)\|_{H^5(I')}^{4/5} \leq C \delta^{1/5} = o_{\eps},
    \end{equation*}    
    which concludes the proof.
\end{proof}

\begin{proof}[Proof of \Cref{prop:exterior-region}]
    Let the solution be controlled on $[s_0,s_1]$, and let $t_1 = t(s_1)$.
    
    Let $0\leq t'\leq t\leq t_1$. Recall that, with $\tau = m/\omega$, we have $\tfrac{d}{dt} \tau = -1+e_m-e_{\omega}$. Since $\tau(t)>0$, and by \Cref{cor:control-estimates-modulation},
    \begin{equation*}
        t-t' = \tau(t') - \tau(t) + \int_{s(t')}^{s(t)}(e_m-e_{\omega}) \tau \dd s \leq \tau(t') + C\tau(t') \int_{s(t')}^{s(t)}|(e_m,e_a,e_{\omega})|\dd s \leq (1+o_{\eps}) \tau(t').
    \end{equation*}
    Moreover, $\tau = \ell^{4-2n}/a^n$ and $\tfrac{1}{2}a_0\leq a\leq 2a_0$. So if $r\geq Y_*\ell(t')$, then
    \begin{equation}\label{eq:ext-sigma}
        \frac{a_0^n (t-t')}{r^{4-2n}} \leq (1+o_{\eps}) \Bigl(\frac{a_0}{a(t')}\Bigr)^n\Bigl(\frac{\ell(t')}{r}\Bigr)^{4-2n} \leq 4 Y_*^{-(4-2n)} .
    \end{equation}
    In the same way as in the proof of \Cref{lem:hat-d-oeps} we get
    \begin{equation}\label{eq:ext-ell-later}
        \ell(t) \leq 2\,\ell(t') \qquad\text{for } 0\leq t'\leq t\leq t_1 .
    \end{equation}

    Let now $Y_*\ell(0) \leq r \leq \tfrac{r_0}{8}$. On $x\in (\tfrac{r}{2},4r)$ we have $g(0,x) = m_0 + \Psi(x;m_0,a_0,\omega_0) + R_0(x)$. By the corresponding bounds in the proof of \Cref{lem:hat-d-oeps}, we have in the rescaled variables of the proof of \Cref{lem:annuli-compare} and for $0\leq k\leq 4$
    \begin{equation*}
        \frac{m_0}{a_0r^2} \leq C \eps_0^2, \qquad \Bigl|\partial_{\xi}^k \frac{\Psi(r\xi)}{a_0r^2}\Bigr| \leq C \frac{\omega_0}{a_0^{n+1}} r^{2-2n}, \qquad \Bigl|\partial_{\xi}^k\frac{R_0(r\xi)}{a_0r^2}\Bigr| \leq C\frac{K_0r^2}{a_0}.
    \end{equation*}
    Hence, there is a constant $C_1$ depending only on $n$, $a_0$, and $\omega_0$ such that
    \begin{equation}\label{eq:ext-delta1}
        \hat{d}_r(0) \leq \delta_1 + o_{\eps} \quad\text{for } Y_*\ell(0)\leq r\leq\tfrac{r_0}{8},
    \end{equation}
    where $\delta_1 := C_1\bigl(r_0^{2-2n} + K_0r_0^2\bigr)$.

    We want to apply \Cref{lem:aux-bounds-parabolic} with $\varrho = \tfrac{r_0}{64}$. By \iref{it:ass-1}, $\Psi\geq 0$, and $K_0r_0^2\leq\tfrac{1}{4}a_0$, we have for $\tfrac{r_0}{64}\leq|x|\leq r_0$ 
    \begin{equation*}
        h_0 \geq m_0 + a_0x^2 - K_0x^4 \geq \tfrac{3}{4} a_0x^2 \geq 2^{-13}a_0r_0^2.
    \end{equation*}
    The derivatives of $h_0$ up to order five are bounded by \iref{it:ass-1} and the bounds for $\Psi$, uniformly in $m_0\leq 1$. For $|x|\geq\tfrac{r_0}{2}$ we use \iref{it:ass-2}. In particular, $h_0$ is bounded in $H^1(\Tbb)$. So we can apply \Cref{lem:aux-bounds-parabolic}  with $c = \min\{c_0,2^{-13}a_0r_0^2\}$ and a constant $K$ that depends only on $n$, $a_0$, $\omega_0$, $K_0$, $r_0$ and $K_{\mathrm{ext}}$. Moreover, $t_1\leq 2\tau(0)\leq\tfrac{4m_0}{\omega_0} < \bar{t}$, with $\bar{t}$ from \Cref{lem:aux-bounds-parabolic}, if $m_0 \leq m_1$ and $m_1$ is sufficiently small. Hence, for $t\in[0,t_1]$,
    \begin{equation*}
        h(t) \geq c_0 - Ct_1^{1/8} \geq \tfrac{1}{2}c_0 \quad \text{for } |x|\geq\tfrac{r_0}{2}
    \end{equation*}
    and 
    \begin{equation*}
        h(t) \geq \tfrac{1}{2}c \quad \text{and} \quad \sum_{k=0}^{4}|\partial_x^kh(t,x)| \leq C \quad \text{for} |x|\geq\tfrac{r_0}{32},
    \end{equation*}
    where we used the Sobolev inequality. This is \iref{it:exterior-region-1} with $c_E = \tfrac{1}{2}c$ and $C_E = C$. Moreover, by \Cref{lem:aux-bounds-parabolic} and \Cref{eq:ext-delta1},
    \begin{equation}\label{eq:ext-farbound}
        d_r(t) \leq d_r(0) + C(r_0)\|h(t)-h_0\|_{H^4(\{|x|\geq\frac{r_0}{32}\})} \leq \delta_1 + o_{\eps} \qquad\text{for } \tfrac{r_0}{32}\leq r\leq\tfrac{r_0}{8}.
    \end{equation}

    Together with \Cref{lem:hat-d-oeps}, it remains to control $d_r$ on $Y_*\ell(t)\leq r\leq\tfrac{r_0}{32}$. Let
    \begin{equation*}
        \bar{d} = \sup\bigl\{d_r(t)\,:\, t\in[0,t_1],\ Y_*\ell(t)\leq r\leq\tfrac{r_0}{32}\bigr\}.
    \end{equation*}
    We fix $t\in[0,t_1]$ and $r$ with $Y_*\ell(t)\leq r\leq\tfrac{r_0}{32}$. If $r\geq Y_*\ell(0)$, let $t_r = 0$. Otherwise, there is a time $t_r\in(0,t]$ with $Y_*\ell(t_r) = r$, because $\ell$ is continuous. We now want to apply \Cref{lem:annuli-compare} on $[t_r,t]$. For this, we check the assumptions.

    If $t_r>0$, then $r = Y_*\ell(t_r)$ and $\hat{d}_r(t_r) = o_{\eps}$ by \Cref{lem:hat-d-oeps}. If $t_r = 0$, then $\hat{d}_r(0)\leq\delta_1+o_{\eps}$ by \Cref{eq:ext-delta1}.

    Next, we need to check that the difference of the times is sufficiently small. Using \Cref{eq:ext-sigma} with $t' = t_r$, we have
    \begin{equation*}
        a_0^n(t-t_r)/r^{4-2n}\leq 4Y_*^{-(4-2n)}\leq 1.
    \end{equation*}

    Finally, let $t'\in[t_r,t]$ and $r'\in\{\tfrac{r}{2},r,2r\}$. We need to get a bound on $d_{r'}(t')$. By \Cref{eq:ext-ell-later} and $Y_*\geq 10$ we have $\ell(t')\leq 2\ell(t_r)\leq\tfrac{2r}{Y_*}\leq\tfrac{r}{5}$. So there are three cases:
    \begin{equation*}
        d_{r'}(t') \leq
        \begin{cases}
            \delta_1 + o_{\eps} & \text{if } r'\geq\tfrac{r_0}{32}, \text{ by \Cref{eq:ext-farbound},} \\
            \bar{d} & \text{if } Y_*\ell(t')\leq r'<\tfrac{r_0}{32}, \text{ by the definition of } \bar{d}, \\
            o_{\eps} & \text{if } \tfrac{5}{2}\ell(t')\leq r'<Y_*\ell(t'), \text{ by \Cref{lem:hat-d-oeps}.}
        \end{cases}
    \end{equation*}
    In particular, we obtain
    \begin{equation}\label{eq:ext-nb}
        \sup_{t'\in[t_r,t]}\widehat{d}_r(t') \leq C\bigl(\bar{d} + \delta_1 + o_{\eps}\bigr) .
    \end{equation}
    We have $\bar{d}\leq\eta/C_S\leq\eta_1$ and, by \Cref{def:controlled}, $\delta_1\leq C_{\eta}(r_0^{2-2n}+K_0r_0^2)\leq\eta_1$ with the constant $C_{\eta}\geq C_1$. We choose $\eta_1$ so small that the right-hand side of \Cref{eq:ext-nb} is at most $\tfrac{1}{2}\delta_0$.
    
    Then \Cref{lem:annuli-compare} gives
    \begin{equation*}
        d_r(t) \leq C(\delta_1+o_{\eps}) + CY_*^{-(2-n)} \bigl(\bar{d} + \delta_1 + o_{\eps}\bigr),
    \end{equation*}
    with a constant $C$ that depends only on $n$. We take the supremum over $t$ and $r$ and fix $Y_*\geq 10$ so large that $CY_*^{-(2-n)}\leq\tfrac{1}{2}$. Then
    \begin{equation}\label{eq:ext-dbar}
        \bar{d} \leq C(\delta_1 + o_{\eps}) .
    \end{equation}

    Let $t\in[0,t_1]$ and $5\ell(t)\leq r\leq\tfrac{r_0}{32}$. If $r\geq Y_*\ell(t)$, then $d_r(t)\leq\bar{d}$ and \Cref{eq:ext-dbar} applies. If $r<Y_*\ell(t)$, then $d_r(t)\leq\hat{d}_r(t) = o_{\eps}$ by \Cref{lem:hat-d-oeps}. In both cases
    \begin{equation*}
        C_Sd_r(t) \leq C_SCC_1\bigl(r_0^{2-2n}+K_0r_0^2\bigr) + o_{\eps},
    \end{equation*}
    which is \iref{it:exterior-region-2} with $C_{\eta} = C_SCC_1$.
\end{proof}

\begin{corollary}\label{cor:profile-at-T}
    Let the solution be controlled on $[0,t]$ for every $t< T$, let $a_{\infty} = \lim_{t\to T} a(t)$ and $\alpha = \tfrac{2}{5}(1-n)$. Then there is a constant $C$ independent of $m_0$ such hat for $0 < r \leq \frac{r_0}{32}$ and all $0\leq t<T$ with $Y_* \ell(t) \leq r$ it holds
    \begin{equation*}
        \sup_{x\in (r,2r)} r^{k-2} \big|\partial_x^k \bigl(h(t) - a_{\infty}x^2\bigr)\big| \leq C r^{\alpha}, \quad \text{for } 0 \leq k \leq 3
    \end{equation*}
\end{corollary}

\begin{proof}
    Let $g=h-a_{\infty}x^2$, which solves $\partial_t g + \partial_x\bigl(h^n\partial_x^3g\bigr)=0$. Replacing $a_0$ by $a_{\infty}$ in $d_r$ and $\hat{d}_r$, \Cref{lem:annuli-compare} still holds.

    By \Cref{def:controlled} and \Cref{cor:control-estimates-modulation}, we have
    \begin{equation}\label{eq:cor-a-infty-bound}
        \Bigl|\log\frac{a_{\infty}}{a(s)}\Bigr| = \Bigl|\int_s^{S}\bigl(-\tfrac{1}{4}\eps^{4-2n} + \eps^2e_a\bigr)\dd\sigma\Bigr| \leq C\eps(s)^{4-2n} + CK_M\eps(s)^{2+\beta} \leq C\eps(s)^2,
    \end{equation}
    so that we can repeat the proof of \Cref{lem:hat-d-oeps} and obtain \Cref{eq:g-H1-bound-oeps} with $\delta \leq C\eps(s_*)^2$ since $\eps(s)\leq C\eps(s_*)$. Then following the proof of \Cref{lem:hat-d-oeps} gives
    \begin{equation*}
        \hat{d}_r(t) \leq C\eps(t)^{\frac{2}{5}} \leq Cr^{\alpha}, \quad \text{for } \frac{5}{2} \ell(t) \leq r \leq Y_*\ell(t).
    \end{equation*}

    Let now $Y_*\ell(0) \leq r \leq \tfrac{r_0}{8}$. Since $\big|\frac{a_0}{a_{\infty}}-1\big|\leq C\eps_0^2$ by \Cref{eq:cor-a-infty-bound} and \Cref{prop:existence-of-parameters} ,and $\eps_0^2 \leq C\ell(0)^{2-2n} \leq Cr^{2-2n}$, we obtain as in the proof of \Cref{prop:exterior-region}
    \begin{equation*}
        \hat{d}_r(0) \leq C \bigl(r^{2-2n} + K_0r^2\bigr) \leq Cr^{\alpha}.
    \end{equation*}

    Finally, the bound for $d_{r'}(t')$, $r'\in\{\tfrac{r}{2},r,2r\}$ follows as in the proof of \Cref{prop:exterior-region}, since $a_{\infty}\leq 2a_0$. In particular, we get $\sup_{[t_r,t]} \hat{d}_r \leq Cr^{\alpha}$ and \Cref{lem:annuli-compare} then implies
    \begin{equation*}
        d_r(t) \leq Cr^{\alpha} + CY_*^{-(2-n)} r^{\alpha},
    \end{equation*}
    and we may assume that $Y_*$ was fixed so large that $CY_*^{-(2-n)}\leq\tfrac{1}{2}$ for this constant as well. We divide by $r^{\alpha}$ and take the supremum over $t$ and $r$. This gives $d_r(t)\leq Cr^{\alpha}$ for all $t\in[0,T)$ and $Y_*\ell(t)\leq r\leq\tfrac{r_0}{32}$. By the Sobolev inequality in the variable $\xi = x/r$, we have
    \begin{equation*}
        \sup_{(r,2r)}r^{k-2}|\partial_x^k g|\leq C_S\,a_{\infty}d_r
    \end{equation*}
    for $0\leq k\leq 3$. 
\end{proof}

\section{The modulation equations}\label{sec:modulation}

In this section, we prove \Cref{prop:existence-of-parameters}, which defines the parameters $(m,a,\omega)$, and \Cref{prop:modulation}, which improves the bound on the modulation errors.

\subsection{Proof of \Cref{prop:existence-of-parameters}}

Recall that we have defined
\begin{equation*}
    U[m,a,\omega](y) := \frac{\chi_{r_{0}}(\ell y) \biggl(h(\ell y) - \bigl(m+a(\ell y)^2 + \Psi(\ell y;m,a,\omega)\bigr)\biggr)}{m}.
\end{equation*}
Then, by definition of $\Phi_m$, $\Phi_a$, and $\Phi_{\omega}$, it holds
\begin{equation}\label{eq:mod-profile-derivatives}
\begin{split}
    m \partial_m U[m,a,\omega] & = - \chi_0 \Phi_m - U[m,a,\omega] + \frac{1}{4-2n}y\partial_y U[m,a,\omega], \\
    \eps^2 a \partial_a U[m,a,\omega] & = - \chi_0 \Phi_a + \frac{n}{4-2n} \eps^2 y \partial_y U[m,a,\omega], \\
    \omega \partial_{\omega}U[m,a,\omega] & = -\chi_0 \Phi_{\omega} - \frac{1}{4-2n}y\partial_y U[m,a,\omega],
\end{split}
\end{equation}
where we point out that the last terms come from $\ell^{4-2n} = a^nm/\omega$.

\begin{lemma}\label{lem:A0-pairings}
    The matrix
    \begin{equation*}
        A_0 = (\langle \phi_i,\psi_j \rangle)_{i,j \in \{m,a,\omega\}} = \begin{pmatrix}
            \langle 1,\psi_m \rangle & 0 & 0 \\
            0 & \langle y^2,\psi_a \rangle & 0 \\
            -\langle 1,\psi_m \rangle & 0 & (4-2n)\langle 1,\psi_m \rangle
        \end{pmatrix}
    \end{equation*}
    is invertible and for every $(m,a,\omega)$ with $\eps\leq 1$ and all $i,j\in \{m,a,\omega\}$ it holds
    \begin{equation*}
        |\langle \chi_0 \Phi_i, \psi_j\rangle - (A_0)_{ij}| \leq C \eps^{2-2n} + C \Bigl(\frac{\ell}{r_0}\Bigr)^2,
    \end{equation*}
    where $C>0$ depends only on $n$.
\end{lemma}

\begin{proof}
    The form of $A_0$ follows from \Cref{eq:relevant-pairings}. Then, recall from \Cref{eq:def-phi} that $\phi_i = \Phi_i|_{\eps=0}$ and we may estimate
    \begin{equation*}
        |\langle \chi_0 \Phi_i, \psi_j\rangle - (A_0)_{ij}| \leq |\langle \Phi_i - \phi_i, \psi_j\rangle| + |\langle (1 - \chi_0 )\Phi_i, \psi_j\rangle|.
    \end{equation*}
    By \Cref{eq:estimates-Phi-phi}, we get
    \begin{equation*}
        |\Phi_i - \phi_i| \leq C\eps^{2-2n}(1+|y|)^{4-2n}, \quad |\Phi_i| \leq C(1+|y|)^{4-2n}.
    \end{equation*}
    Furthermore, by \Cref{prop:adjoint-eigenvalues}, $\psi_j$ decays faster than any polynomial; in particular, $|\psi_j| \leq C(1+|y|)^{-7+2n}$ and since $1-\chi_0$ vanishes for $y\leq \frac{r_0}{32\ell}$, we get the estimates
    \begin{equation*}
    \begin{split}
        |\langle \Phi_i - \phi_i, \psi_j\rangle| & \leq C \eps^{2-2n}, \\
        |\langle (1 - \chi_0 )\Phi_i, \psi_j\rangle| & \leq C \int_{r_0/(32\ell)}^{\infty} (1+|y|)^{-3} \dd y \leq C \Bigl(\frac{\ell}{r_0}\Bigr)^2,
    \end{split}
    \end{equation*}
    which completes the proof.
\end{proof}

\begin{proof}[Proof of \Cref{prop:existence-of-parameters}]
    \textbf{Setup.} We look for new parameters $(m,a,\omega)$ which are of the form
    \begin{equation*}
        m(p_m) = \bar{m}(1+\bar{\eps}^{\beta} p_m), \quad a(p_a) = \bar{a}(1+\bar{\eps}^{2+\beta} p_a), \quad \omega(p_{\omega}) = \bar{\omega}(1+\bar{\eps}^{\beta} p_{\omega}),
    \end{equation*}
    where $(p_m,p_a,p_{\omega}) \in \R^3$ and we introduce the functions
    \begin{equation*}
        G_j(p_m,p_a,p_{\omega}) = \bar{\eps}^{-\beta} \langle U[m(p_m),a(p_a),\omega(p_{\omega})] , \psi_j\rangle,\quad j=m,a,\omega. 
    \end{equation*}
    So we need to prove that $G$ has exactly one zero in $B_r(0) \subset \R^3$ with $r=C_*K$ and $C_*$ independent of $K$. The proof now relies on the implicit function theorem; however, we need explicit control over the size of the neighbourhood, so we need explicit bounds.

    Choose $\eps_*>0$ so small that $r\bar{\eps}^{\beta}\leq \tfrac{1}{4}$. Then for $|(p_m,p_a,p_{\omega})| \leq r$, we have
    \begin{equation*}
        \frac{3}{4} \leq \frac{m}{\bar{m}}, \frac{a}{\bar{a}}, \frac{\omega}{\bar{\omega}} \leq \frac{5}{4}, \qquad \frac{1}{2} \leq \frac{\ell}{\bar{\ell}} \leq 2, \quad \Big|\frac{\ell}{\bar{\ell}}-1\Big|  +  \Big|\frac{\eps}{\bar{\eps}}-1\Big| \leq Cr \bar{\eps}^{\beta}.
    \end{equation*}

    \noindent\textbf{Step 1.} We now show that there is $C_2>0$ such that for $|(p_m,p_a,p_{\omega})| \leq r$ it holds
    \begin{equation}\label{eq:existence-mod-proof-a-priori}
        \|W[m,a,\omega]\|_{X} + |U[m,a,\omega](0)| \leq C_2(K+|(p_m,p_a,p_{\omega})|)\bar{\eps}^{\beta}.
    \end{equation}
    For this, observe that
    \begin{equation*}
        U[m,a,\omega](y) = \frac{\bar{m}}{m} U[\bar{m},\bar{a},\bar{\omega}]\biggl(\frac{\ell y}{\bar{\ell}}\biggr) - \chi_0(y) \frac{Q(\ell y) - \bar{Q}(\ell y)}{m},
    \end{equation*}
    where we have denoted
    \begin{equation*}
        Q(x) = m + ax^2 + \Psi(x;m,a,\omega), \qquad \bar{Q}(x) = \bar{m} + \bar{a}x^2 + \Psi(x;\bar{m},\bar{a},\bar{\omega}).
    \end{equation*}
    Then, we get
    \begin{equation*}
        \Big|\frac{\bar{m}}{m} U[\bar{m},\bar{a},\bar{\omega}](0)\Big| \leq \frac{4}{3}K\bar{\eps}^{\beta},
    \end{equation*}
    by assumption. For the derivative of the first term, with $z = \ell y /\bar{\ell}$, we have $\rho(\bar{\ell}z/\ell) \leq C \rho(z)$ and we get
    \begin{equation*}
    \begin{split}
        \bigg\| \partial_y\Big(\frac{\bar{m}}{m} U[\bar{m},\bar{a},\bar{\omega}]\biggl(\frac{\ell y}{\bar{\ell}}\biggr)\Big) \bigg\|_X^2 & = \Big(\frac{\bar{m}\ell}{m\bar{\ell}}\Big)^2 \int_0^{\infty} \rho(y) \Big|W[\bar{m},\bar{a},\bar{\omega}]\Big(\frac{\ell y}{\bar{\ell}}\Big)\Big|^2 \dd y \\
        & = \Big(\frac{\bar{m}}{m}\Big)^2 \frac{\ell}{\bar{\ell}} \int_0^{\infty} \rho\Big(\frac{\bar{\ell}z}{\ell}\Big)|W\Big(\frac{\bar{m}\ell}{m\bar{\ell}}\Big)^2 |W[\bar{m},\bar{a},\bar{\omega}](z)|^2 \dd z \\
        & \leq C\|W[\bar{m},\bar{a},\bar{\omega}]\|_{X}^2 \leq CK^2\bar{\eps}^{2\beta}. 
    \end{split}
    \end{equation*}
    For the second term, we write $(m_{\lambda},a_{\lambda},\omega_{\lambda}) = (1-\lambda)(\bar{m},\bar{a},\bar{\omega}) + \lambda (m,a,\omega)$ and set $\ell_{\lambda}$ and $\eps_{\lambda}$ accordingly, and write
    \begin{equation*}
        \frac{Q(\ell y) - \bar{Q}(\ell y)}{m} = \int_0^1 \biggl(\frac{m-\bar{m}}{m} \Phi_{m_{\lambda}} +  \frac{a-\bar{a}}{a_{\lambda}} \frac{m_{\lambda}}{m\eps_{\lambda}^2} \Phi_{a_{\lambda}} + \frac{\omega-\bar{\omega}}{\omega_{\lambda}} \frac{m_{\lambda}}{m} \Phi_{\omega_{\lambda}} \biggr) \Big(\frac{\ell y}{\ell_{\lambda}}\Big) \dd \lambda.
    \end{equation*}
    Then, we get the estimates
    \begin{equation*}
        \Big|\frac{m-\bar{m}}{m}\Big| \leq 2 \bar{\eps}^{\beta}|p_m|, \quad \Big|\frac{a-\bar{a}}{a_{\lambda}} \frac{m_{\lambda}}{m\eps_{\lambda}^2} \Big| \leq C \bar{\eps}^{\beta}|p_a|, \quad\Big|\frac{\omega-\bar{\omega}}{\omega_{\lambda}} \frac{m_{\lambda}}{m}\Big| \leq C \bar{\eps}^{\beta}|p_{\omega}|.
    \end{equation*}
    Since $|\Phi_j|\leq C(1+|y|)^{4-2n}$ and $|\partial_y \Phi_j|\leq C(1+|y|)^{3-2n}$ and $|\partial_y \chi_0|\leq C/y$, we may conclude
    \begin{equation*}
        \Big|\partial_y \Big(\chi_0(y) \frac{Q(\ell y) - \bar{Q}(\ell y)}{m}\Big)\Big| \leq C|(p_m,p_a,p_{\omega})|\bar{\eps}^{\beta} (1+|y|)^{3-2n}, \qquad \Big|\frac{Q(0) - \bar{Q}(0)}{m}\Big| \leq C\bar{\eps}^{\beta}|(p_m,p_a,p_{\omega})|.
    \end{equation*}
    Since $(1+|y|)^{3-2n}\in X$, we get \Cref{eq:existence-mod-proof-a-priori}.

    \noindent\textbf{Step 2.} Next, we show that for $|(p_m,p_a,p_{\omega})|\leq r$ and all $i,j\in\{m,a,\omega\}$
    \begin{equation}\label{eq:estimate-dG-A0}
        \Bigl|\frac{\partial G_j}{\partial p_i} + (A_0)_{ij}\Bigr| \leq C\Bigl(\bar{\eps}^{2-2n} + \Bigl(\frac{\bar{\ell}}{r_0}\Bigr)^2 + (K+r)\bar\eps^{\beta}\Bigr).
    \end{equation}
    By the definition of $p$ and $G$, it is
    \begin{equation*}
    \begin{split}
        \frac{\partial G_j}{\partial p_m} & = \frac{\bar {m}}{m}\langle m\partial_m U[m,a,\omega],\psi_j\rangle, \qquad \frac{\partial G_j}{\partial p_a} = \frac{\bar{a}}{a}\frac{\bar{\eps}^{2}}{\eps^2}\langle\eps^2 a\partial_a U[m,a,\omega],\psi_j\rangle, \\
        \frac{\partial G_j}{\partial p_{\omega}} & = \frac{\bar\omega}{\omega} \langle\omega\partial_{\omega}U[m,a,\omega],\psi_j\rangle.
    \end{split}
    \end{equation*}
    We insert \Cref{eq:mod-profile-derivatives} and integrate by parts in the terms with $y\partial_y U[m,a,\omega]$:
    \begin{align*}
        \langle m\partial_m U,\psi_j\rangle & = -\langle\chi_0\Phi_m,\psi_j\rangle - \langle U,\psi_j\rangle - \frac{1}{4-2n}\langle U,\partial_y(y\psi_j)\rangle, \\
        \langle\eps^2 a\partial_a U,\psi_j\rangle & = -\langle\chi_0\Phi_a,\psi_j\rangle - \frac{n}{4-2n}\eps^2\,\langle U,\partial_y(y\psi_j)\rangle, \\
        \langle\omega\partial_{\omega}U,\psi_j\rangle & = -\langle\chi_0\Phi_{\omega},\psi_j\rangle + \frac{1}{4-2n}\langle U,\partial_y(y\psi_j)\rangle .
    \end{align*}
    Since $\psi_j$ and $\partial_y(y\psi_j)$ are bounded and decay faster than any power, we obtain
    \begin{equation}\label{eq:par-Upair}
        |\langle U,\psi_j\rangle| = \Bigl|U(0)\int_0^{\infty}\psi_j\dd y + \int_0^{\infty}W(y)\int_y^{\infty}\psi_j\dd y'\dd y\Bigr| \leq C\bigl(|U(0)| + \|W\|_X\bigr) \leq C\,(K+r)\,\bar\eps^{\,\beta}
    \end{equation}
    and the same bound holds for $|\langle U,\partial_y(y\psi_j)\rangle|$. For the pairings $\langle\chi_0\Phi_m,\psi_j\rangle$, $\langle\chi_0\Phi_a,\psi_j\rangle$, and $\langle\chi_0\Phi_{\omega},\psi_j\rangle$, we use \Cref{lem:A0-pairings}; combining these bounds, we obtain \Cref{eq:estimate-dG-A0}.

    \noindent\textbf{Step 3.} By \Cref{eq:par-Upair}, there is $C_1>0$ such that $|G(0)| \leq C_1 K$. Now, denoting $C_A=\|(A_0^T)^{-1}\|$, we choose
    \begin{equation*}
        C_* = \max\{4C_A C_1, C_2(1+2C_AC_1)\}
    \end{equation*}
    and let
    \begin{equation*}
        g(p_m,p_a,p_{\omega}) = (p_m,p_a,p_{\omega}) + (A_0^T)^{-1}G(p_m,p_a,p_{\omega}).
    \end{equation*}
    Then $Dg = (A_0^T)^{-1} (A_0^T + DG)$ and by \Cref{eq:estimate-dG-A0} and $\bar{\ell} \leq C\bar{\eps}^{1/(1-n)}$ we can choose $\eps_* = \eps_*(K)>0$ depending on $K$ and $r_0$ so small that for $\bar{\eps} \leq \eps_*$ and $|(p_m,p_a,p_{\omega})|,|(p_m',p_a',p_{\omega}')| \leq r$, it holds
    \begin{equation*}
    \begin{split}
        |Dg(p_m,p_a,p_{\omega})| & \leq C_A C\biggl(\bar{\eps}^{2-2n} + \Big(\frac{\bar{\ell}}{r_0}\Big)^2 + (K+r)\bar{\eps}^{\beta}\biggr),\\
        |g(p_m,p_a,p_{\omega}) - g(p_m',p_a',p_{\omega}')| & \leq \frac{1}{2}|(p_m,p_a,p_{\omega})-(p_m',p_a',p_{\omega}')|.
    \end{split}
    \end{equation*}
    Since $|g(0)| \leq C_AC_1K \leq \tfrac{r}{4}$, we have $|g(p_m,p_a,p_{\omega})| \leq \frac{3}{4}r$ and hence $g$ maps $B_r(0)$ into itself and is a contraction. Hence, it has a unique fixed point in $B_r(0)$, which proves that $G$ has a unique zero $(p_m,p_a,p_{\omega})$ in $B_r(0)$. Since $|(p_m,p_a,p_{\omega})| \leq 2C_AC_1K$, it holds
    \begin{equation*}
        \|W[p_m,p_a,p_{\omega}]\|_X \leq C_2(1+2C_AC_1) K\bar{\eps}^{\beta} \leq C_*K\bar{\eps}^{\beta},
    \end{equation*}
    by \Cref{eq:existence-mod-proof-a-priori}.

    If $h$ depends smoothly on $t$ and $(\bar{m},\bar{a},\bar{\omega})$ is continuously differentiable in $t$, then $G$ is continuously differentiable in $(t,p_{m},p_a,p_{\omega})$ and the implicit function theorem gives a continuously differentiable curve of zeros. This completes the proof.
\end{proof}

\subsection{Proof of \Cref{prop:modulation}}

For the rest of this section, we assume that the solution is controlled on $[s_0,s_1]$. We differentiate \Cref{eq:orthogonality-relations} in $s$ and insert the equation for $U$ from \Cref{lem:localised-remainder-equation}. This gives a linear system for the modulation errors.

\begin{lemma}\label{lem:modulation-errors-weak}
    For a controlled solution on $[s_0,s_1]$, any $s\in [s_0,s_1]$ and any $j\in \{m,a,\omega\}$, it holds
    \begin{equation}\label{eq:modulation-weak-form}
    \begin{split}
        \sum_{i\in \{m,a,\omega\}} e_i \langle \chi_0\Phi_i, \psi_j \rangle &= \langle \chi_0 F_{\eps},\psi_j \rangle + \int_0^{\infty} \chi_0\bigl(H^n-\mu_{\eps}\bigr)\partial_y^3\Phi_{\omega} \partial_y \psi_j \dd y\\
        & \quad + \int_0^{\infty} \bigl(H^n-\mu_{0}\bigr)\partial_y^2 W \partial_y \psi_j \dd y - e_{\ell} \langle U,\partial_y(y\psi_j) \rangle + \langle F_{\loc},\psi_j\rangle
    \end{split}
    \end{equation}
    and the right-hand side is bounded in absolute value by
    \begin{equation*}
        C\eps^{\beta} + CN_{H^n}(W) + CK_R\eps^{\beta}|(e_m,e_a,e_{\omega})| + o_{\eps}\eps^{\beta}.
    \end{equation*}
\end{lemma}

\begin{proof}
    Taking the derivative in $s$ in the orthogonality relations \Cref{eq:orthogonality-relations},  we have $\langle \partial_s U,\psi_j\rangle = 0$. Now we use the equation for $U$
    \begin{equation*}
        \partial_s U = \Lcal_{\eps}U + \chi_0 \bigl(F_{\eps} - e_m \Phi_m - e_a\Phi_a - e_{\omega}\Phi_{\omega} \bigr) + \Scal(U) - \partial_y \bigl((H^n - \mu_{\eps}) (\chi_0 \partial_y^3\Phi_{\omega} + \partial_y^3 U\bigr) + F_{\loc},
    \end{equation*}
    and note that we may replace $\mu_{\eps}$ by $\mu_0$ since
    \begin{equation*}
        \Lcal_{\eps} U - \partial_y\bigl((H^n-\mu_{\eps})\partial_y^3 U\bigr) = U - \frac{1}{4-2n} y \partial_y U -\partial_y\bigl(H^n\partial_y^3U\bigr) = \Lcal_{0} U - \partial_y\bigl((H^n-\mu_{0})\partial_y^3 U\bigr)
    \end{equation*}
    and we have $\langle \Lcal_0 U,\psi_j\rangle = 0$.

    In the other terms, we integrate by parts and, as usual, there are no boundary terms, so that we have
    \begin{equation*}
    \begin{split}
        \langle-\partial_y\bigl((H^n-\mu_0) \partial_y^3 U\bigr) , \psi_j\rangle & = \int_0^{\infty} (H^n-\mu_0) \partial_y^2 W \partial_y \psi_j \dd y, \\
        \langle -\partial_y\bigl(\chi_0(H^n-\mu_{\eps}) \partial_y^3 \Phi_{\omega}\bigr), \psi_j\rangle & = \int_0^{\infty} \chi_0 (H^n-\mu_{\eps}) \partial_y^3\Phi_{\omega}\partial_y \psi_j \dd y, \\
        \langle \Scal(U), \psi_j\rangle & = -e_m\langle U,\psi_j\rangle + e_{\ell} \langle y\partial_y U, \psi_j \rangle = -e_{\ell} \langle U, \partial_y(y\psi_j) \rangle.
    \end{split}
    \end{equation*}
    The three other terms are exactly the terms in \Cref{eq:modulation-weak-form}, so we only have to bound the right-hand side.

    For the bounds, we denote
    \begin{equation*}
    \begin{split}
        \langle \chi_0 F,\psi_j \rangle &+ \int_0^{\infty} \chi_0\bigl(H^n-\mu_{\eps}\bigr)\partial_y^3\Phi_{\omega} \partial_y \psi_j \dd y\\
        & \quad + \int_0^{\infty} \bigl(H^n-\mu_{0}\bigr)\partial_y^2 W \partial_y \psi_j \dd y - e_{\ell} \langle U,\partial_y(y\psi_j) \rangle + \langle F_{\loc},\psi_j\rangle = I_1 + I_2 + I_3 + I_4 + I_5
    \end{split}
    \end{equation*}
    and estimate the five integrals, where we recall that $\psi_j$ and $\partial_y(y\psi_j)$ are bounded and decay faster than any polynomial, and $|\partial_y \psi_j|\leq Cy^{1-2n}$, for $0\leq y \leq 1$.

    Then $I_1$ is estimated by \Cref{eq:pointwise-bounds-F-eps} via
    \begin{equation*}
        |I_1|\leq C\eps^{\beta} \int_0^{\infty} (1+|y|)^{4-2n}|\psi_j|\dd y \leq C \eps^{\beta}.
    \end{equation*}
    For $I_2$, we may use for $y\leq \frac{r_0}{32\ell}$ that $\Phi_{\omega} \leq y^{4-2n}/C_n$ and $\tfrac{\eps^2y}{y^2 + \eps^2} \leq \min\{\tfrac{\eps^2}{y},\tfrac{\eps}{2}\}$ and obtain
    \begin{equation*}
        |(H^n-\mu_{\eps})\partial_y^3\Phi_{\omega}| \leq \frac{2\eps^2(\Phi_{\omega} + |U|)y}{y^2 + \eps^2} \leq C\eps^2 y^{3-2n} + \eps|U|.
    \end{equation*}
    For $y > \frac{r_0}{32\ell}$ with $y \in \supp \chi_0$, we have $|H^n-\mu_{\eps}|\leq \mu_{\eps}$ by \Cref{lem:control-estimates-profile}, hence
    \begin{equation*}
        |(H^n-\mu_{\eps})\partial_y^3\Phi_{\omega}| \leq y.
    \end{equation*}
    Using that $|U(y)| \leq CK_R\eps^{\beta}(1+|y|)^{b+\tfrac{1}{2}}$ by \Cref{lem:control-estimates-profile}, we obtain
    \begin{equation*}
    \begin{split}
        |I_2| & \leq C\eps^2 \int_0^{\infty}y^{3-2n} |\partial_y \psi_j| \dd y + CK_R\eps^{1+\beta} \int_0^{\infty} (1+|y|)^{b+\frac{1}{2}} |\partial_y \psi_j|\dd y + \int_{r_0/32\ell} y|\partial_y\psi_j|\dd y \\
        & \leq C\eps^2 + CK_R \eps^{1+\beta} + C\Big(\frac{\ell}{r_0}\Big)^2 \leq C\eps^{\beta} + o_{\eps} \eps^{\beta}.
    \end{split}
    \end{equation*}
    For $I_3$, we obtain
    \begin{equation*}
        |I_3| \leq \Big(\int_0^{\infty} \frac{(H^n-\mu_0)^2}{\mu_0}|\partial_y^2 W|^2\rho \dd y\Big)^{\tfrac{1}{2}}\Big(\int_0^{\infty} \mu_0|\partial_y \psi_j|^2\rho^{-1} \dd y\Big)^{\tfrac{1}{2}} \leq CN_{H^n}(W),
    \end{equation*}
    where we used that $\mu_0|\partial_y\psi_j|^2 \leq Cy^{2-2n}$ for $y <1$.

    For the terms $I_4$ and $I_5$, we use that $|e_{\ell}| \leq C\bigl(|(e_m,e_a,e_{\omega})| + \eps^{4-2n}\bigr)$ and $|\langle U,\partial_y(y\psi_j)\rangle|\leq CK_R\eps^{\beta}$. Finally, with \Cref{lem:localised-remainder-equation}, we get
    \begin{equation*}
        |I_4| + |I_5| \leq CK_R\eps^{\beta}\bigl(|(e_m,e_a,e_{\omega})| + \eps^{4-2n}\bigr) + o_{\eps}\eps^{\beta} = CK_R\eps^{\beta}|(e_m,e_a,e_{\omega})| + o_{\eps}\eps^{\beta}.
    \end{equation*}
    This gives the bound.
\end{proof}

Observe that the left-hand side of \Cref{eq:modulation-weak-form} is given by $A_{ij}^T(e_m,e_a,e_{\omega})^T$ with $A_{ij} = \langle \chi_0\Phi_i, \psi_j \rangle$, and, by \Cref{lem:A0-pairings}, $A^T$ is $o_{\eps}$-close to $A_0^T$. 

\begin{proof}[Proof of \Cref{prop:modulation}]
    The matrix $A$ is invertible for $\eps_1$ sufficiently small since $A_0$ is invertible, and the norm of its inverse is at most $2C_A$. By \Cref{lem:modulation-errors-weak}, we then have
    \begin{equation*}
        |(e_m,e_a,e_{\omega})| \leq C\eps^{\beta} + CN_{H^n}(W) + CK_R\eps^{\beta} |(e_m,e_a,e_{\omega})| + o_{\eps}\eps^{\beta}
    \end{equation*}
    and choosing $\eps_1$ small enough so that $CK_R\eps_1^{\beta}\leq \tfrac{1}{2}$, we may absorb the term into the left-hand side. Taking the $L^2$-norm over the window $[\sigma-1,\sigma]\cap [s_0,s_1]$ and using \Cref{lem:control-N-H-n}, we obtain
    \begin{equation*}
    \begin{split}
        M(e_m,e_a,e_{\omega};\sigma) & \leq C + C\bigl(\int_{\sigma-1}^{\sigma} \eps^{-2\beta} N_{H^n}(W)^2 \dd s\bigr)^{\frac{1}{2}} + o_{\eps}\\
        & \leq C + C(C\eta^2\Dcal(W;\sigma) + o_{\eps})^{\frac{1}{2}} + o_{\eps} \\
        & \leq C_M \bigl(1+\eta\Dcal(W;\sigma)^{\frac{1}{2}}\bigr) + o_{\eps},
    \end{split}
    \end{equation*}
    which concludes the proof.
\end{proof}

\section{Proof of \Cref{thm:main-result}}\label{sec:main-theorem}

We have now shown that the solution is controlled as long as it exists. It remains to combine this to prove \Cref{thm:main-result}, which is formulated in the original variables. We have to make sure that indeed the renormalisation group flow extends to $S=\infty$, so that the control holds up to the touchdown. Then the original time is bounded and the film converges away from the origin.

\begin{proof}[Proof of \Cref{thm:main-result}]
    Let $h_0$ satisfy \iref{it:ass-1}, \iref{it:ass-2}, and \iref{it:ass-3}. Then by \cite{amann1993FunctionSpacesDifferentialOperatorsandNonlinearAnalysis} there exists a unique smooth solution to \Cref{eq:thin-film-equation} on the maximal time interval $[0,T)$. By \Cref{prop:bootstrap}, there exist functions $m,a,\omega \colon [0,T) \to (0,\infty)$ such that the solution is controlled on $[s_0,s_1]$ for every $s_1 < S$, where $S \leq \infty$ the maximal time from \Cref{prop:bootstrap}.

    Let $\tau = m/\omega$ be the remaining time. Then
    \begin{equation*}
        \partial_s \log \tau = \partial_s \log m - \partial_s \log \omega = - 1 + e_m - e_{\omega}
    \end{equation*}
    and applying \Cref{cor:control-estimates-modulation}, we obtain
    \begin{equation}\label{eq:tau-explicit}
        \tau(s') = \tau(s) \exp\bigl(\int_s^{s'} - 1 + e_m - e_{\omega} \dd r\bigr) = \tau(s) e^{-(s'-s)} e^{\theta(s,s')}
    \end{equation}
    where $|\theta(s,s')| \leq C \eps(s)^{\beta}$. Since $\frac{dt}{ds} = \tau$, we obtain by integration
    \begin{equation}\label{eq:t-explicit}
        t(s') - t(s) = \int_{s}^{s'} \tau \dd \sigma = \tau(s)\bigl(1 - e^{-(s'-s)}\bigr)\bigl(1 + \Ocal(\eps(s)^{\beta})\bigr).
    \end{equation}
    In particular, $t\leq 2\tau(s_0)$ on $[s_0,S)$ and so $T\leq 2\tau(s_0) < \infty$.

    With this, we can also prove that $S=\infty$ by continuation. Assume that $S < \infty$. Then, in particular, \Cref{eq:tau-explicit} yields $\tau \geq \tfrac{1}{2}\tau(s_0)e^{-(S-s_0)}$. By \Cref{def:controlled}, we also know that $\omega(s) \geq \tfrac{1}{2}\omega_0$ for $s < S$. In particular, $m = \omega \tau$ is bounded below by a positive constant. We can use this to show that $h$ is bounded below by a positive number close to $S$ by applying \Cref{lem:control-estimates-profile}: we obtain that
    \begin{equation*}
        h \geq \frac{1}{2}\bigl(m+ax^2\bigr) \quad \text{for } |x| \leq \frac{r_0}{16},
    \end{equation*}
    and $h\geq \tfrac{1}{2}c_E>0$ for $|x|\geq \tfrac{r_0}{32}$ by \Cref{it:controlled-5}. Since $h$ is bounded below by a positive constant on $[0,T) \times \Tbb$, by the usual continuation argument for the thin-film equation \Cref{eq:thin-film-equation} it can be extended to a solution beyond $T$, so $T$ was not maximal, which is a contradiction and proves $S=+\infty$.

    \noindent\iref{it:main-thm-time}: We can now characterise the touchdown time. By \Cref{eq:t-explicit} and sending $s' \to \infty$, we have
    \begin{equation*}
        T-t(s) = \tau(s)\bigl(1+\Ocal(\eps(s)^{\beta})\bigr), \quad s\in [s_0,\infty).
    \end{equation*}
    Recalling that $\eps^{2(2-n)} = \tfrac{\omega m^{1-n}}{a^2} = \tfrac{\omega^{2-n} \tau^{1-n}}{a^2}$ and $\kappa = \beta \frac{1-n}{2(2-n)}$, we get
    \begin{equation}\label{eq:eps-beta-main-thm}
        \eps^{\beta} = \Bigl(\frac{\omega}{a^2}\Bigr)^{\frac{\beta}{2(2-n)}}m^{\kappa} = \Bigl(\frac{\omega^{2-n}}{a^2}\Bigr)^{\frac{\beta}{2(2-n)}}\tau^{\kappa},
    \end{equation}
    where the second equality implies $\eps(s)^{\beta}\leq C\tau(s)^{\kappa} \leq C(T-t)^{\kappa}$, since $a \geq \tfrac{1}{2}a_0$ and $\omega(s) \leq 2\omega_0$ as the solution is controlled. The first equality implies that $\eps_0^{\beta}\leq C m_0^{\kappa}$, so by \Cref{prop:bootstrap} we obtain
    \begin{equation*}
        T = \frac{m(0)}{\omega(0)}\bigl(1 + \Ocal(\eps(s_0)^{\beta})\bigr) = \frac{m_0}{\omega_0}\bigl(1 + \Ocal(m_0^{\kappa})\bigr).
    \end{equation*}

    \noindent\iref{it:main-thm-min}: Since $\partial_s \log \omega = e_{\omega}$ and $\int_s^{\infty} |e_{\omega}|\dd \sigma \leq C \eps(s)^{\beta}$ as the solution is controlled up to $S=+\infty$, we know that $\omega(s) \to \omega_{\infty} \in \big[\tfrac{1}{2}\omega_0,2\omega_0\big]$. Furthermore, we know $|\omega/\omega_{\infty}-1| \leq C\eps(s)^{\beta}$ by \Cref{cor:control-estimates-modulation}. Combining this with \Cref{prop:bootstrap}, we get $|\omega_{\infty}- \omega_0| \leq C\omega_0 m_0^{\kappa}$. Since at $x=0$, $\Psi(0;m,a,\omega) = 0$, we have
    \begin{equation}\label{eq:h-at-zero-main-thm}
        h(t,0) = m(t) + R(t,0) = m\bigl(1 + U(s,0)\bigr), \qquad |U(s,0)| \leq CK_R\eps(s)^{\beta},
    \end{equation}
    which gives with $m=\omega \tau$ that
    \begin{equation*}
        h(t,0) = \omega \tau \bigl(1 + \Ocal(\eps^{\beta})\bigr) = \omega_{\infty}(T-t)\bigl(1 + \Ocal(\eps^{\beta})\bigr) = \omega_{\infty}(T-t)\bigl(1 + \Ocal((T-t)^{\kappa})\bigr).
    \end{equation*}
    In particular, $h(t,0) \to 0$ as $t\to T$.

    \noindent\iref{it:main-thm-curvature} The flow for the curvature was given by $\partial_s \log a = \eps^2 e_a - \tfrac{1}{4}\eps^{4-2n}$. Observe that by combining \Cref{eq:eps-beta-main-thm} with the bounds for $a(s)$, $\omega(s)$, and \Cref{eq:tau-explicit}, we get for $s_0\leq s\leq s'$
    \begin{equation*}
        \eps(s') \leq C\eps(s) e^{-\frac{1-n}{2(2-n)}(s'-s)}.
    \end{equation*}
    This and \Cref{cor:control-estimates-modulation} then give that $\eps^2 e_a - \tfrac{1}{4}\eps^{4-2n}$ is integrable in $s$ with
    \begin{equation*}
        \int_{s}^{\infty}\eps(\sigma)^2|e_a(\sigma)| \dd \sigma \leq C\eps(s)^{2+\beta}, \qquad \int_{s}^{\infty} \eps(\sigma)^{4-2n} \dd \sigma \leq C \eps(s)^{4-2n}.
    \end{equation*}
    So $a$ converges to a limit $a_{\infty} \geq \frac{a_0}{2}>0$ and
    \begin{equation*}
        \Big|\frac{a(s)}{a_{\infty}}-1\Big| \leq C\bigl(\eps(s)^{2+\beta} + \eps(s)^{4-2n}\bigr) \leq C\eps(s)^2
    \end{equation*}
    By \Cref{prop:bootstrap}, we then get $|a_{\infty}/a_0-1|\leq C\eps_0^2$. Since $\partial_x^2 \Psi(0) = 0$ and $m/\ell^2 = a \eps^2$, we have
    \begin{equation*}
        \frac{1}{2} \partial_x^2 h(t,0) = a + \frac{1}{2} \partial_x^2 R(t,0) = a\bigl(1 + \frac{1}{2} \eps^2 \partial_y W(s,0) \bigr).
    \end{equation*}
    To bound $\partial_y W(s,0)$, recall that by \Cref{it:derivative-at-zero},
    \begin{equation*}
        \eps(s)^2|\partial_y W(s,0)| \leq C \eps(s)^{2+\beta} \bigl(1 + \eps(s)^{\tfrac{1}{2}-n} + |\log \eps(s)|^{\tfrac{1}{2}}\bigr) \leq C \eps(s)^{1+\beta},
    \end{equation*}
    so that we obtain
    \begin{equation*}
        \frac{1}{2} \partial_x^2 h(t,0) = a\bigl(1 + \Ocal(\eps^{1+\beta}) \bigr) \longrightarrow a_{\infty}.
    \end{equation*}
    
    \noindent\iref{it:main-thm-profile} We can apply \Cref{lem:control-estimates-profile}, together with \Cref{eq:h-at-zero-main-thm} noting that the right-hand side can be bounded by $\tfrac{3}{2}m$ from above, and $a(s)\geq a_0/2$, to obtain
    \begin{equation*}
        h(t,x) \geq \frac{1}{2}\bigl(m + ax^2\bigr) \geq \frac{1}{2}\Bigl(\frac{2}{3}h(t,0) + \frac{1}{2}a_0x^2\Bigr) \geq \frac{1}{4}\bigl(h(t,0) + a_0x^2\bigr), \quad \text{for } |x| \leq \frac{r_0}{16},
    \end{equation*}
    and $h\geq \tfrac{1}{2}c_E$ for $|x| \geq \tfrac{r_0}{16}$, since the solution is controlled. In particular, the solution is positive on $[0,T) \times \Tbb$ with $\min_{x\in \Tbb} h(t,x) \to 0$ as $t\to T$. Furthermore, for every $x\neq 0$, $\min_{0\leq t < T} h(t,x) > 0$.

    \noindent\iref{it:main-thm-convergence} This allows us to study the limiting profile as $t \nearrow T$. Let $0 < \delta < \frac{r_0}{32}$ and $K_{\delta} = \{x\in \Tbb\,:\, |x|\geq \delta\}$. Then, since $\ell \to 0$, which follows from $\ell^{4-2n}(s) = \tfrac{a^n(s) m(s)}{\omega(s)}$, there is $t_{\delta} < T$ with $5\ell \leq \delta$ for $t_{\delta}\leq t < T$.

    For $|x| \geq \tfrac{r_0}{32}$, \Cref{def:controlled} gives us complete control in the sense that $h\geq \tfrac{1}{2}c_E$ and we have pointwise bounds $|\partial_x^kh(t,x)|\leq 2C_E$ for $0\leq k \leq 4$. On the rest of $K_{\delta}$, that is on $K_{\delta}\cap \{|x|\leq \tfrac{r_0}{16}\}$, the previous step gives the lower bound
    \begin{equation*}
        h(t,x) \geq \frac{1}{4}a_0\delta^2.
    \end{equation*}
    Hence, on $K_{\delta}$, $h$ solves \Cref{eq:thin-film-equation} and is strictly positive, i.e., the fourth-order operator is uniformly elliptic and by standard parabolic regularity theory, see also \Cref{prop:local-regularity}, there is a constant $C_{\delta,k} >0$ such that
    \begin{equation*}
        \|h(t)\|_{H^k(K_{\delta})} \leq C_{\delta,k}, \quad \text{for } t\in [t_{\delta},T).
    \end{equation*}
    Using the interpolation inequality $\|f\|_{C^k} \leq \|f\|_{L^2}^{\theta} \|f\|_{H^{k+1}}^{1-\theta}$ for $\theta = \tfrac{1}{2k+2}$ gives
    \begin{equation*}
        \|h(t') - h(t)\|_{C^k(K_{\delta})} \leq C_{\delta,k+1}|t-t'|^{\theta},
    \end{equation*}
    where we have used $\|h(t') - h(t)\|_{L^2} \leq \|\partial_t h(\sigma)\|_{L^2(K_{\delta})} |t-t'| \leq C_{\delta,4}|t-t'|$ by \Cref{eq:thin-film-equation}. Since $\delta>0$ was arbitrary, $h$ converges to some positive $h_* \in C^{\infty}_{\loc}(\Tbb\setminus\{0\})$. Finally, $h_*(x) = a_{\infty}x^2\bigl(1+\Ocal(|x|^{\alpha})\bigr)$ with $\alpha = \tfrac{2}{5}(1-n)$ follows immediately from \Cref{cor:profile-at-T}. This completes the proof.
\end{proof}

\section*{Declarations}

\paragraph{Data availability statement} No datasets or numerical code were used in this project. All results are derived analytically and are fully contained in the article.

\paragraph{Use of generative AI} Generative AI tools (Claude Fable 5.2, Opus 5.5) were used during the preparation of this manuscript, specifically for brainstorming ideas, additional literature review, and draft editing. All mathematical results and final formulations are the authors' own work.

\emergencystretch=3em
\printbibliography

\authordetails

\end{document}